\documentclass[11pt]{amsart}

\usepackage[a4paper,margin=2.5cm]{geometry}
\usepackage{amsmath,amssymb,amsthm,mathtools,amscd}
\usepackage{enumerate}
\usepackage{lmodern}
\usepackage{microtype}
\usepackage{xcolor}
\usepackage{hyperref}
\hypersetup{pdftitle={The P = C Conjecture for Del Pezzo Surfaces},pdfauthor={Lutian Zhao}}

\definecolor{primary}{RGB}{20,56,112}
\hypersetup{
  colorlinks=true,
  linkcolor=primary,
  citecolor=primary,
  urlcolor=primary
}

\numberwithin{equation}{section}

\theoremstyle{plain}
\newtheorem{thm}{Theorem}[section]
\newtheorem{cor}[thm]{Corollary}
\newtheorem{prop}[thm]{Proposition}
\newtheorem{lem}[thm]{Lemma}

\theoremstyle{definition}
\newtheorem{defn}[thm]{Definition}
\newtheorem{example}[thm]{Example}

\DeclareMathOperator{\Pic}{Pic}
\DeclareMathOperator{\Fitt}{Fitt}
\DeclareMathOperator{\Bl}{Bl}
\DeclareMathOperator{\Quot}{Quot}
\DeclareMathOperator{\Bun}{Bun}
\DeclareMathOperator{\Coh}{Coh}

\DeclareMathOperator{\GL}{GL}
\DeclareMathOperator{\Ann}{Ann}
\DeclareMathOperator{\Tor}{Tor}
\DeclareMathOperator{\End}{End}
\DeclareMathOperator{\Stab}{Stab}
\DeclareMathOperator{\Res}{Res}
\DeclareMathOperator{\ord}{ord}
\DeclareMathOperator{\mult}{mult}
\DeclareMathOperator{\length}{length}
\DeclareMathOperator{\coker}{coker}
\DeclareMathOperator{\ch}{ch}
\DeclareMathOperator{\td}{td}
\DeclareMathOperator{\Gr}{Gr}
\DeclareMathOperator{\Ext}{Ext}
\DeclareMathOperator{\Hom}{Hom}
\DeclareMathOperator{\Perv}{Perv}
\DeclareMathOperator{\im}{im}
\DeclareMathOperator{\rk}{rk}
\DeclareMathOperator{\codim}{codim}
\DeclareMathOperator{\pr}{pr}
\DeclareMathOperator{\id}{id}
\DeclareMathOperator{\Supp}{Supp}

\newcommand{\cHom}{\mathcal{H}\!\mathit{om}}
\newcommand{\RHom}{\mathsf{R}\cHom}
\newcommand{\pt}{\mathsf{pt}}

\title{The $P = C$ Conjecture for Del Pezzo Surfaces}
\author{Lutian Zhao}
\address{Kavli Institute for the Physics and Mathematics of the Universe, University of Tokyo, Kashiwa, Chiba 277-8583, Japan}
\email{lutian.zhao@ipmu.jp}
\date{December 26, 2026}

\begin{document}

\begin{abstract}
Given a smooth complex del Pezzo surface $S$, we consider the moduli space $M$ of $H$-stable pure one-dimensional sheaves on $S$ with first Chern class $\beta$ and Euler characteristic $\chi$. Here $H$ and $\beta$ are ample integral divisor classes and $\chi$ is coprime to $H\cdot\beta$. In this paper we prove that the perverse filtration $P$ associated to the Hilbert--Chow morphism coincides with the Chern filtration $C$ on $H^*(M,\mathbb Q)$. We prove $C\subseteq P$ by considering quotients of length one of the universal sheaf. For the other inclusion we deduce from a divisibility result for Quot schemes on an elliptic curve that the class of the diagonal of $M$ has Chern degree at most $2p_a(\beta)$.
\end{abstract}

\maketitle

\section{Introduction}

Let $S$ be a smooth complex del Pezzo surface and let $\beta$ be an ample integral divisor class on $S$. Given a smooth curve $C\in|\beta|$ and a line bundle on $C$, by taking the direct image we get a pure one-dimensional sheaf on $S$ with Fitting support $C$. Conversely any such sheaf is obtained in this way. If we fix the Euler characteristic $\chi$ and let $C$ vary, we get a family of Picard varieties over the open subset of $|\beta|$ parametrizing smooth curves. To include the singular curves we consider the moduli space of stable sheaves and the Hilbert--Chow morphism sending a sheaf to its Fitting support.

In Gopakumar--Vafa theory the dimensions of the graded pieces of the perverse filtration $P_\bullet$ associated to the Hilbert--Chow morphism give the refined BPS invariants of the total space of the canonical bundle of $S$ \cite{KPS,PSSZ}. On the other hand we have a filtration $C_\bullet$ on the same cohomology defined using the Chern character of a universal sheaf. The $P=C$ conjecture says that these two filtrations coincide. We recall both filtrations in Definition~\ref{defn:filtrations}.

For plane curves of degree $d\ge3$ with polarization $\mathcal O(1)$, Kononov, Pi and Shen \cite[Conjecture~0.3]{KPS} conjectured $P=C$ up to cohomological degree $2d-4$. In this range Pi and Shen \cite[Theorem~0.2]{PS} showed that there are no relations among their $3d-7$ generators and Maulik, Shen and Yin \cite[Theorem~0.6]{MSY} proved $C_\bullet\subseteq P_\bullet$. For $d\ge4$ Yuan \cite[Theorem~1.3]{YPC} proved the equality up to cohomological degree four. Kononov, Lim, Moreira and Pi \cite[Conjecture~6.6 and Theorem~6.8]{KLMP} formulated the conjecture in all cohomological degrees and verified it for $d\le5$.

For a general del Pezzo surface the conjecture was formulated by Si and Zhang \cite[Conjectures~1.7 and~5.8]{SZ}. Pi, Shen, Si and Zhang \cite[Theorems~0.3 and~0.6]{PSSZ} proved the conjecture in a range of degrees which tends to infinity along any ample ray. In particular, for $\mathbb P^2$ they proved the equality up to degree $2d-4$.

For Higgs bundles of coprime rank and degree, by $P=W$ \cite{HMMS,MSPW} we can read off the perverse filtration of the Hitchin fibration from the weights on the cohomology of the character variety. In our case we do not know what should play the role of the character variety. Moreover, the multiplicative splitting studied for Hitchin systems and Lagrangian fibrations \cite{MSY2,She} already fails for plane cubics \cite{KLMP}. For integral curves we can use Arinkin's Fourier--Mukai transform \cite{Ari} as in \cite{MSY,She}. We would like to include reducible and nonreduced curves as well.

In higher cohomological degrees there are relations among the tautological classes \cite{KLMP,PSSZ}. Thus a product of Chern degree greater than $k$ may still belong to $C_k$. Given a class in $P_k$, how do we write it as a sum of products of Chern degree at most $k$?

In this paper we prove $P=C$ for del Pezzo surfaces. We first use length-one quotients of the universal sheaf to show that $C_k\subseteq P_k$. For the other inclusion we will see that it suffices to write the class of the diagonal in Chern degree at most twice the arithmetic genus of a member of $|\beta|$.

We fix an ample integral divisor class $H$ on $S$ and an integer $\chi$ relatively prime to $H\cdot\beta$. Throughout the paper we take cohomology with rational coefficients. We write
\[
  L=-K_S,\qquad q=L^2,\qquad r=L\cdot\beta,\qquad d=H\cdot\beta.
\]
We denote by $M=M^H_{\beta,\chi}$ the moduli space of $H$-Gieseker stable pure one-dimensional sheaves $F$ on $S$ with $c_1(F)=\beta$ and $\chi(F)=\chi$. It is a smooth projective variety as we will recall in \S\ref{subsec:univ}.

Let $\mathcal F$ be a universal sheaf on $S\times M$. The Fitting support of $F$ is the curve defined by its zeroth Fitting ideal $\Fitt_0 F$. Thus we have the Hilbert--Chow morphism
\[
  h\colon M\longrightarrow B=|\beta|,\qquad F\longmapsto V(\Fitt_0 F).
\]
We denote by $g$ the arithmetic genus of a member of $B$. Then
\begin{equation}\label{eq:num-inv}
  b = \dim B = \frac{\beta^2 + r}{2}, \qquad
  g = p_a(\beta) = 1 + \frac{\beta^2 - r}{2}, \qquad
  N = \dim M = b + g = \beta^2 + 1,
\end{equation}
and for a smooth $C\in B$ we have $h^{-1}(C)=\Pic^{\chi+g-1}(C)$. We will use the projections $p_S,p_M$ of $S\times M$ onto the two factors. Since $\mathcal F$ is determined only up to tensoring by $p_M^*\mathcal N$ for a line bundle $\mathcal N$ on $M$, we use the normalized Chern character
\[
 \ch^\alpha(\mathcal F)=e^\alpha\ch(\mathcal F),\qquad
 \alpha=p_S^*\alpha_S+p_M^*\alpha_M,
\]
where $\alpha_S\in\mathbb Q\beta$ and $\alpha_M\in H^2(M,\mathbb Q)$ are given by \eqref{eq:alpha-norm}. We will omit the pullbacks when there is no confusion.

\begin{defn}\label{defn:filtrations}
Let $f\colon X\to T$ be proper with $T$ smooth of dimension $t$. Write $ {}^p\tau_{\le l}$ for perverse truncation in degrees at most $l$. We define the perverse filtration on $H^m(X) = H^m(X,\mathbb{Q})$ by
\[
  P^f_k H^m(X) := \im\Bigl\{ \mathbb{H}^m\bigl(T, {}^{p}\tau_{\le t+k} \mathsf R f_*\mathbb{Q}_X\bigr) \longrightarrow H^m(X) \Bigr\},
\]
and write $P_\bullet=P^h_\bullet$. Over the open subset of $B$ parametrizing smooth curves, the perverse cohomology sheaf $ {}^p\mathcal H^{b+k}(\mathsf R h_*\mathbb Q_M)$ is $(\mathsf R^k h_*\mathbb Q_M)[b]$. This explains the shift by the dimension of the base.

Given $\gamma\in H^{2j}(S)$ and $s\ge0$, we define
\begin{equation}\label{eq:chern-gen}
  c_s(\gamma) := p_{M*}\bigl(\gamma \ch^\alpha_{s+1}(\mathcal{F})\bigr) \in H^{2(s+j-1)}(M).
\end{equation}
We assign Chern degree $s$ to $c_s(\gamma)$. Thus the Chern degree of a monomial $\prod_\nu c_{s_\nu}(\gamma_\nu)$ is $\sum_\nu s_\nu$. We denote by $C_k H^m(M)$ the span of all such monomials of cohomological degree $m$ and Chern degree at most $k$. The empty product is $1$ and $C_k=0$ for $k<0$.
\end{defn}

As in \cite[\S1.1]{PSSZ}, if we use $\mathrm{IC}_M=\mathbb Q_M[N]$, then $ {}^p\mathcal H^{b+k}(\mathsf R h_*\mathbb Q_M)={}^p\mathcal H^{k-g}(\mathsf R h_*\mathrm{IC}_M)$ since $N=b+g$.
The class $c_k(\gamma)$ is denoted by $c_k^\beta(\gamma)$ in \cite[\S1.2]{PSSZ}. If $V$ is a vector bundle or a complex, we still use $c_k(V)$ for its ordinary $k$th Chern class. For $S=\mathbb P^2$ and $H_0$ the class of a line, the notation $c_k(j)$ in \cite{KPS,KLMP} corresponds to $c_k(H_0^j)$, where $H_0^0=1_S$.

For example, let $\pt\in H^4(S)$ be the class of a point. Since $\ch_1(\mathcal F)=\beta+h^*c_1(\mathcal O_B(1))$ as we will see in \S\ref{subsec:univ}, we have
\[
 c_0(\pt)=p_{M*}\bigl(\pt\,\ch_1(\mathcal F)\bigr)=h^*c_1(\mathcal O_B(1)).
\]
Thus $c_0(\pt)\in C_0$ by definition and $c_0(\pt)\in P_0$ since it is a pullback from $B$. In fact $\mathbb Q_B[b]$ is perverse, so the map $\mathbb Q_B\to\mathsf R h_*\mathbb Q_M$ factors through $ {}^p\tau_{\le b}\mathsf R h_*\mathbb Q_M$.

The following theorem gives the equality in all degrees.

\begin{thm}\label{thm:main}
For any smooth complex del Pezzo surface $S$, ample integral divisor classes $H, \beta$, and integer $\chi$ satisfying $\gcd(H \cdot \beta, \chi) = 1$, one has
\[
  P_k H^m(M^H_{\beta,\chi}) = C_k H^m(M^H_{\beta,\chi}) \qquad (k, m \in \mathbb{Z}).
\]
\end{thm}

We write $\Gr_i^C=C_i/C_{i-1}$ and similarly for $P_\bullet$. By Theorem~\ref{thm:main} and the degeneration of the perverse Leray spectral sequence we have
\[
 \Gr_i^C H^{i+j}(M)\simeq
 \mathbb H^{j-b}\bigl(B,{}^p\mathcal H^{b+i}(\mathsf R h_*\mathbb Q_M)\bigr).
\]
Here cup product with the hyperplane class of $B$ increases $j$ by two and the relative Lefschetz operator increases $i$ by two. Thus we obtain the two Lefschetz actions on the associated graded of the Chern filtration.

\begin{cor}\label{cor:lefschetz}
With $\eta := h^* c_1(\mathcal{O}_B(1))$ and $\theta$ equal to the first Chern class of any $h$-ample line bundle on $M$, cup product induces hard Lefschetz isomorphisms on the associated graded of the Chern filtration,
\begin{align*}
  \eta^{b-j} \colon \Gr^C_i H^{i+j}(M) &\xrightarrow{\;\sim\;} \Gr^C_i H^{i+2b-j}(M) && (j \le b), \\
  \theta^{g-i} \colon \Gr^C_i H^{i+j}(M) &\xrightarrow{\;\sim\;} \Gr^C_{2g-i} H^{2g-i+j}(M) && (i \le g).
\end{align*}
\end{cor}

\goodbreak
\medskip
\noindent\textbf{Contraction with the diagonal.}
Let us see how to obtain an expression for a class in $P_k$ from one for the diagonal. Assume for the moment that $C_k\subseteq P_k$ for all $k$. Let $p_1,p_2\colon M^2=M\times M\to M$ be the projections and let $\iota\colon M\hookrightarrow M^2$ be the diagonal embedding with image $\Delta_M$. On $M^2$ we use the product filtration
\[
 C_n H^*(M^2)=\sum_{a+l\le n} C_a H^*(M)\otimes C_l H^*(M).
\]
Suppose $[\Delta_M]\in C_n H^{2N}(M^2)$. We may write $[\Delta_M]=\sum_\nu u_\nu\otimes v_\nu$ with $u_\nu\in C_{a_\nu}$ and $v_\nu\in C_{n-a_\nu}$ homogeneous. For $\gamma\in P_kH^m(M)$, the integral $\int_M\gamma\cup u_\nu$ is zero unless $\deg u_\nu=2N-m$. By Verdier duality for $\mathsf R h_*\mathbb Q_M[N]$ (see \eqref{eq:perv-orth}) we have
\[
 C_{2g-k-1}H^{2N-m}(M)\subseteq P_{2g-k-1}H^{2N-m}(M)
 =\bigl(P_kH^m(M)\bigr)^\perp .
\]
Here the orthogonal complement is taken with respect to the Poincar\'e pairing. Hence the integral is zero for $a_\nu<2g-k$. Since $p_2\circ\iota=\id_M$, by the projection formula we get
\[
 \gamma=(p_2)_*\iota_*\gamma
 =(p_2)_*\bigl(p_1^*\gamma\cup[\Delta_M]\bigr)
 =\sum_{a_\nu\ge 2g-k}\left(\int_M\gamma\cup u_\nu\right)v_\nu .
\]
For each remaining term $v_\nu\in C_{n-a_\nu}\subseteq C_{k+n-2g}$. Hence
\[
 [\Delta_M]\in C_n H^{2N}(M^2)
 \quad\Longrightarrow\quad
 P_kH^m(M)\subseteq C_{k+n-2g}H^m(M).
\]
In particular, to prove $P_k\subseteq C_k$ for all $k$ it suffices to prove $[\Delta_M]\in C_{2g}$. We cannot take $n<2g$ since we would get $1\in P_0\subseteq C_{n-2g}=0$.

\subsection{The normalized Chern character and the diagonal}\label{subsec:univ}
Given two points $[F],[G]\in M$, by stability we have $\Hom_S(F,G)\ne0$ if and only if $[F]=[G]$. This gives us a way to describe the diagonal. In order to do the calculation in families we first recall the construction of $\mathcal F$ and the choice of $\alpha$.

Let $F,G\in M$. For a pure one-dimensional sheaf $I$ put $\mu_H(I)=\chi(I)/(H\cdot c_1(I))$ and let $\mu=\mu_H(F)=\mu_H(G)=\chi/d$. If $G\to F(-L)$ has nonzero image $I$, then $I$ is a quotient of $G$ and $I(L)$ is a subsheaf of $F$. By stability we have
\[
 \mu\le\mu_H(I)<\mu_H(I(L))\le\mu,
\]
where the strict inequality follows from $L\cdot c_1(I)>0$. Thus $\Ext^2_S(F,G)=\Hom_S(G,F(-L))^\vee=0$. By Riemann--Roch the Euler pairing is $\chi(F,G)=-\beta^2$. Taking $F=G$ and using $\Hom_S(F,F)=\mathbb C$ we see that $M$ is smooth of dimension $1+\beta^2=N$.

Since $d$ and $\chi$ are relatively prime, there are no strictly semistable sheaves with these invariants. Hence $M$ is projective. Moreover, $\chi(F(H))=\chi+d$ and $\chi(F)=\chi$ are relatively prime. By \cite[Theorem~4.6.5]{HL} we have a universal sheaf $\mathcal F$ on $S\times M$. We choose a vector bundle $V$ mapping onto $\mathcal F$ and denote the kernel by $A$. Then we have an exact sequence
\[
  0\longrightarrow A\xrightarrow{\varphi} V\longrightarrow\mathcal F\longrightarrow0
\]
where $A$ is flat over $M$. For each $[F]\in M$ the sheaf $F$ has projective dimension one at every point of its support by purity and the Auslander--Buchsbaum formula \cite[Tag~090U]{Stacks}. Thus $A|_{S\times\{[F]\}}$ is locally free. By the fiberwise criterion \cite[Tag~00MH]{Stacks}, $A$ is a vector bundle of the same rank as $V$. The zero divisor of the section $\det\varphi$ of $\det V\otimes(\det A)^{-1}$ is the pullback by $\id_S\times h$ of the universal curve $W=\{(x,C)\in S\times B\mid x\in C\}$. In particular $\ch_1(\mathcal F)=\beta+\eta$.

The universal sheaf is determined up to tensoring with the pullback of a line bundle from $M$. This does not change $\ch_1(\mathcal F)$, but the higher Chern characters may depend on this choice. Following \cite[Definition~1.2]{PSSZ}, we take $\alpha=\alpha_S+\alpha_M$ with $\alpha_S\in\mathbb Q\beta$ such that
\[
  p_{M*} \ch^\alpha_2(\mathcal{F}) = 0, \qquad p_{M*}\bigl(\beta \ch^\alpha_2(\mathcal{F})\bigr) = 0.
\]
By Riemann--Roch we have $p_{M*}\ch_2(\mathcal F)=\chi-r/2$. Since $\mathcal F$ has rank zero we have $\ch_2^\alpha(\mathcal F)=\ch_2(\mathcal F)+\alpha(\beta+\eta)$. Solving the two equations we obtain
\begin{equation}\label{eq:alpha-norm}
  \alpha_S = \frac{r/2 - \chi}{\beta^2}\,\beta, \qquad
  \alpha_M = -\frac{p_{M*}\bigl(\beta \ch_2(\mathcal{F})\bigr) + (\beta \cdot \alpha_S)\eta}{\beta^2}.
\end{equation}
For a line bundle $\mathcal N$ on $M$, replacing $\mathcal F$ by $\mathcal F\otimes p_M^*\mathcal N$ changes $\alpha_M$ to $\alpha_M-c_1(\mathcal N)$. Thus $\ch^\alpha(\mathcal F)$ is independent of the choice of the universal sheaf.

We can also choose a divisor $D$ with $D\cdot\beta\ne0$, take $\alpha_S\in\mathbb Q D$ and require $c_1(1_S)=c_1(D)=0$. By \cite[Proposition~1.4]{PSSZ} the resulting Chern filtration is independent of $D$. In our case $D=\beta$, so $c_1(1_S)=c_1(\beta)=0$.

Since $S$ is rational we have $H^{\mathrm{odd}}(S)=0$. Choosing homogeneous bases $(\gamma_a)$ and $(\gamma^a)$ of $H^*(S)$ dual to each other under the intersection pairing, we can rewrite \eqref{eq:chern-gen} as
\[
  \ch^\alpha_{s+1}(\mathcal{F}) = \sum_a \gamma_a \otimes c_s(\gamma^a) \qquad (s \ge 0).
\]

For a virtual class $\mathcal W_0$ on $X$ and $v\in H^2(X,\mathbb Q)$ we write $\mathcal W_0\langle v\rangle$ for the formal twist by $v$. More precisely, we let
\[
 \ch(\mathcal W_0\langle v\rangle):=e^v\ch(\mathcal W_0),\qquad
 c(\mathcal W_0;u):=\sum_{j\ge0}c_j(\mathcal W_0)u^j,
\]
and use Newton's identities to get the Chern classes of $\mathcal W_0\langle v\rangle$. Thus we add $v$ to each Chern root. If $v=c_1(\mathcal N)$ for a line bundle $\mathcal N$ we get the classes of $\mathcal W_0\otimes\mathcal N$.

Now let us calculate the class of the diagonal. For a smooth projective variety $X$ and two perfect complexes $A_1,A_2$ on $X\times T$ we write
\[
 \RHom_X(A_1,A_2)=\mathsf R\pi_{T*}\mathsf R\cHom_{X\times T}(A_1,A_2),
 \qquad \pi_T\colon X\times T\to T .
\]
On $S\times M^2$ we take $\mathcal F_i=(\id_S\times p_i)^*\mathcal F$ and on $M^2$ we let $\alpha_i=p_i^*\alpha_M$ for $i=1,2$. We write $(F_1,F_2)$ for a point of $M^2$. We consider the virtual class
\[
 \mathcal E_{12}=\bigl(-\RHom_S(\mathcal F_1,\mathcal F_2)\bigr)\langle\alpha_2-\alpha_1\rangle
\]
of rank $N-1$. The sign comes from the fact that away from the diagonal only $\Ext^1_S(F_1,F_2)$ can be nonzero. Indeed, by stability $\Hom_S(F_1,F_2)\ne0$ if and only if $F_1\simeq F_2$. By the Thom--Porteous formula and Grothendieck--Riemann--Roch (see \cite{Bea} and Lemma~\ref{lem:tp}) we have
\[
 [\Delta_M]=c_N(\mathcal E_{12}),\qquad
 \ch(\mathcal E_{12})=-\int_S\ch^\alpha(\mathcal F_1)^\vee\ch^\alpha(\mathcal F_2)\td(S).
\]
Here $\int_S$ denotes the pushforward to $M^2$, $\td(S)$ is the Todd class of $S$ and $(-)^\vee$ acts by $(-1)^j$ in codimension $j$. The two factors involving $\alpha_S$ cancel. A term in $\ch_m(\mathcal E_{12})$ coming from $\ch^\alpha_{u+1}(\mathcal F_1)$, $\ch^\alpha_{v+1}(\mathcal F_2)$ and $\td_l(S)$ satisfies $u+v+l=m$. By the K\"unneth decomposition of the normalized Chern character its Chern degree is at most $u+v\le m$. By Newton's identities we get $c_m(\mathcal E_{12})\in C_m$. In particular
\[
 [\Delta_M]\in C_N\quad\Longrightarrow\quad P_k\subseteq C_{k+N-2g}=C_{k+r-1}.
\]
This gives $P_k\subseteq C_k$ for $r=1$. For $r>1$ we still have to lower the bound by $r-1=b-g$, the difference between the dimensions of the base and the general fiber of $h$.

\subsection{The diagonal and Quot schemes on an elliptic curve}\label{subsec:quot-diag}
Assume $r>1$. To get a second expression for the diagonal, we tensor the second argument of $\RHom_S(\mathcal F_1,\mathcal F_2)$ by $\omega_S$. By Serre duality
\[
 \RHom_S(\mathcal F_1,\mathcal F_2\otimes\omega_S)
 \simeq\RHom_S(\mathcal F_2,\mathcal F_1)^\vee[-2].
\]
Let $\mathcal E_{21}$ be obtained from $\mathcal E_{12}$ by interchanging the factors of $M^2$. The shift by $-2$ does not change the class in $K$-theory. Hence
\[
 c_N\bigl((-\RHom_S(\mathcal F_1,\mathcal F_2\otimes\omega_S))\langle\alpha_2-\alpha_1\rangle\bigr)
 =c_N(\mathcal E_{21}^\vee)=(-1)^N[\Delta_M].
\]

Take a smooth anticanonical curve $E\in|-K_S|$ (see \S\ref{sec:mult}) and let $i\colon E\hookrightarrow S$ be its inclusion. Since $E$ is ample it is connected. By the exact sequence for $\mathcal O_E$ and Riemann--Roch on $S$ we have
\[
 1-g(E)=\chi(\mathcal O_E)
 =\chi(\mathcal O_S)-\chi(\mathcal O_S(-E))
 =-\frac{E\cdot(E+K_S)}2=0.
\]
Thus $E$ is an elliptic curve after choosing an origin. Let $C$ be the Fitting support of $F_2$. Since $F_2\otimes\omega_S\simeq F_2(-E)$, it is natural to ask what we get if we impose vanishing at only some of the points of $C\cap E$.

Suppose first that $C$ is smooth and $C\cap E$ consists of $r$ distinct points. We identify a sheaf on $C$ with its direct image on $S$. Thus $F_2$ is a line bundle on $C$. Let $Z$ be a subset of $r-k$ of these points, $0\le k\le r$. Regarding $Z$ as a divisor on $C$ we get $F_2(-E)\subseteq K:=F_2(-Z)\subseteq F_2$ by taking the kernel of the composition
\[
 F_2\twoheadrightarrow F_2|_E\simeq\bigoplus_{p\in C\cap E}k_p
 \twoheadrightarrow\bigoplus_{p\in Z}k_p,
\]
where $k_p$ denotes the skyscraper sheaf at $p$. For $0<k<r$ the sheaves $K,F_1,K(E)$ are stable with the same leading coefficient $d$ of their Hilbert polynomials and
\[
 \chi(K)=\chi-r+k<\chi(F_1)=\chi<\chi(K(E))=\chi+k.
\]
Hence $\Hom_S(F_1,K)=\Hom_S(K(E),F_1)=0$. By Serre duality $\Ext^2_S(F_1,K)=0$ also. Thus as $F_1,F_2,Z$ vary, the groups $\Ext^1_S(F_1,K)$ form a vector bundle of rank $\beta^2=N-1$ and its $N$th Chern class is zero.

\medskip
\noindent\textbf{The choice of $Z$.}
If $C$ contains $E$, we can no longer choose the points in this way. Let $\widehat E=\Pic^0(E)$ and let us take the Fourier--Mukai transform from $E$ to $\widehat E$. In our example the $r$ skyscraper sheaves give $r$ pairwise nonisomorphic line bundles of degree zero. Choosing $Z$ amounts to projecting onto $r-k$ of the summands. These are precisely the quotients of rank $r-k$ and degree zero (see the example following \eqref{eq:octa-tri}).

If $E$ is a component of the support of $F\in M$, we may have $\mathcal H^{-1}(\mathsf L i^*F)\ne0$. Take a line bundle $L_\lambda$ on $E$ of degree $\lambda=\lceil(H\cdot E)\chi/d\rceil-1$. We denote by $\Phi$ the composition of tensoring by $L_\lambda^{-1}$ with the Fourier--Mukai transform from $E$ to $\widehat E$, and by $\Psi$ its inverse. With this choice of $\lambda$, for any $F\in M$ we have a vector bundle $\mathcal V_F:=\Phi(\mathsf L i^*F)$ of rank $r$ and degree zero even when $E$ occurs with multiplicity in the support of $F$ (Lemma~\ref{lem:FM-bundle}).

Applying $\Psi$ to a quotient $\mathcal V_{F_2}\twoheadrightarrow\mathcal Q$ of rank $r-k$ and degree zero we get $\mathsf L i^*F_2\to\Psi(\mathcal Q)$. By adjunction this gives a morphism $F_2\to i_*\Psi(\mathcal Q)$. We define the Hecke modification $K$ by the distinguished triangle
\[
 K\longrightarrow F_2\longrightarrow i_*\Psi(\mathcal Q)\longrightarrow K[1].
\]
For the quotient corresponding to $Z$ we recover $K=F_2(-Z)$. In \S\ref{sec:anticanonical} we show that for $0<k<r$ we have $\Hom_S(F_1,K)=\Ext^2_S(F_1,K)=0$ without assuming stability of $K$ (Proposition~\ref{prop:mod-vanish}). Applying $\mathsf R\Hom_S(F_1,-)$ to the triangle we have
\[
 \mathsf R\Hom_S(F_1,i_*\Psi(\mathcal Q))
 \simeq\mathsf R\Hom_E(\mathsf L i^*F_1,\Psi(\mathcal Q))
 \simeq\mathsf R\Hom_{\widehat E}(\mathcal V_{F_1},\mathcal Q).
\]
In $K$-theory we thus add the last term to $-\mathsf R\Hom_S(F_1,F_2)$ to obtain $-\mathsf R\Hom_S(F_1,K)$. We use the same calculation in families in \eqref{eq:K0-quot}.

\medskip
\noindent\textbf{Summing over the quotients.}
For a fixed $F_2$ the scheme of quotients of $\mathcal V_{F_2}$ may have positive dimension. To define the sum over these quotients we let $\mathcal V_{F_2}$ and $\mathcal V_{F_1}$ vary independently. Put $\mathfrak B=\Bun_{r,0}(\widehat E)^2$, the stack of pairs of vector bundles of rank $r$ and degree zero on $\widehat E$. Let $\mathcal V,\mathcal W$ be the two universal bundles on $\widehat E\times\mathfrak B$ in this order. For $0\le k\le r$ let $q_k\colon\mathfrak Q_k\to\mathfrak B$ be the relative Quot scheme of quotients $\mathcal V\twoheadrightarrow\mathcal Q_k$ of rank $r-k$ and degree zero, possibly with torsion.

Over each open substack of finite type, $q_k$ is projective between smooth stacks of equal dimension. Hence we have a pushforward $(q_k)_*$ preserving degree. By proper base change the trace defining this pushforward gives a map for the family over $M^2$ (Lemma~\ref{lem:framed-trace}). In the example above this amounts to summing over the choices of $Z$.

Let $T$ be a formal variable. We give a quotient of rank $r-k$ the weight $(1+T)^{r-k}$ and take the alternating sum
\[
 \mathcal B_k=(q_k)_*c\bigl(\RHom_{\widehat E}(\mathcal W,\mathcal Q_k)\bigr),\qquad
 \mathcal D(T)=\sum_{k=0}^r(-1)^k(1+T)^{r-k}\mathcal B_k
             =\sum_{j=0}^r\mathcal D_jT^j .
\]
Here $c$ denotes the total Chern class. We take the pushforward in each degree separately, so that $\mathcal B_k\in\prod_{s\ge0}H^{2s}(\mathfrak B,\mathbb Q)$. For such a class $u$ we denote its component in $H^{2s}$ by $\{u\}_s$.

\medskip
\noindent\textbf{The classes on $\mathfrak B$.}
Let $\pi\colon\widehat E\times\mathfrak B\to\mathfrak B$ be the projection. Fix $\widehat e\in\widehat E$. For $\mathcal U=\mathcal V$ or $\mathcal W$ put
\[
 A_a(\mathcal U)=\ch_a(\mathcal U|_{\{\widehat e\}\times\mathfrak B}),\qquad
 B_a(\mathcal U)=\pi_*\ch_{a+1}(\mathcal U)
               =\int_{\widehat E}\ch_{a+1}(\mathcal U).
\]
Since $\pi_*$ lowers cohomological degree by two, both $A_a(\mathcal U)$ and $B_a(\mathcal U)$ belong to $H^{2a}(\mathfrak B,\mathbb Q)$. In particular $B_0(\mathcal U)$ is the degree of the bundle on $\widehat E$, which is zero.

Let $\mathcal J_{\mathrm{odd}}$ be the ideal in $H^*(\mathfrak B,\mathbb Q)$ generated by the classes $\pi_*(\delta\,\ch_j(\mathcal U))$ for $\delta\in H^1(\widehat E,\mathbb Q)$, $j\ge1$ and $\mathcal U=\mathcal V,\mathcal W$. By \cite{AB} and Lemma~\ref{lem:split-criterion} the quotient ring
\[
 R=H^*(\mathfrak B,\mathbb Q)/\mathcal J_{\mathrm{odd}}
\]
is a polynomial ring in the images of $A_1,\ldots,A_r,B_1,\ldots,B_{r-1}$ for the two bundles. We use the same notation for these images. Let $\mathcal I$ be the ideal of $R$ generated by the $B_a$'s, i.e.
\[
 \mathcal I=\sum_{a=1}^{r-1}\bigl(R\,B_a(\mathcal V)+R\,B_a(\mathcal W)\bigr).
\]
Now for each $0\le j\le r$ we consider the terms of $\mathcal D_j$ one codimension at a time. By Theorem~\ref{thm:elliptic-quot} the image of $\{\mathcal D_j\}_s$ in $R$ belongs to $\mathcal I^{r-j}$ for every $s\ge0$. In other words, each monomial occurring in this polynomial contains at least $r-j$ factors of the form $B_a(\mathcal V)$ or $B_a(\mathcal W)$, counted with multiplicity.

We prove this in \S\ref{sec:elliptic-quot} by taking direct sums of line bundles and letting a torus act on the summands. In equivariant cohomology $A_a$ is independent of the degrees of the line bundles and $B_a$ is linear in these degrees. By Lemma~\ref{lem:split-criterion} it suffices to prove vanishing to order at least $r-j$ in the degrees. The number $r-j$ comes from the size of the minors contributing to the coefficient of $T^j$ in the determinant in \eqref{eq:DT-det}.

\medskip
\noindent\textbf{The Chern degree of the diagonal.}
Let $\mathcal V_M$ be the family of bundles $\mathcal V_F$ on $\widehat E\times M$ and let $\mathcal V_i=(\id_{\widehat E}\times p_i)^*\mathcal V_M$. By \eqref{eq:ch-V} the $H^1(\widehat E)$ component of $\ch(\mathcal V_M)$ is zero. Thus the classes generating $\mathcal J_{\mathrm{odd}}$ vanish on substituting $\mathcal V_2,\mathcal V_1$ for $\mathcal V,\mathcal W$. To get $\mathcal D^\alpha(T)$ we make the substitution
\[
  (\mathcal V,\mathcal W)\longmapsto
  \bigl(\mathcal V_2\langle\alpha_2\rangle,\mathcal V_1\langle\alpha_1\rangle\bigr)
\]
in the polynomials in $A_a,B_a$ giving the images of $\{\mathcal D_j\}_s$ in $R$. Here we use $\ch(\mathcal V_i\langle\alpha_i\rangle)=e^{\alpha_i}\ch(\mathcal V_i)$.

For $0<k<r$ the $N$th Chern class after modification is zero by Proposition~\ref{prop:quot-cN}. For $k=0$ and $r$ the modifications are $F_2(-E)$ and $F_2$ respectively. Hence applying the trace and summing with the above weights we obtain in \S\ref{sec:diagonal}
\[
 \begin{aligned}
 \bigl\{c(\mathcal E_{12})\,\mathcal D^\alpha(T)\bigr\}_N
 &=\bigl((-1)^N(1+T)^r+(-1)^r\bigr)[\Delta_M]\\
 &=(-1)^N\bigl((1+T)^r-1\bigr)[\Delta_M],
 \end{aligned}
\]
since $N-r=2g-1$ is odd. To justify the use of the trace with rational twists we first use $t\alpha_i$ for integers $t$ divisible by a common denominator so that both twists come from line bundles. In each codimension the equality is polynomial in $t$, so it holds for $t=1$.

The two terms on the right cancel at $T=0$. Denote the coefficients of $T$ in $\mathcal D(T)$ and $\mathcal D^\alpha(T)$ by $\mathcal B=\mathcal D_1$ and $\mathcal B^\alpha$ respectively. Thus
\[
 r(-1)^N[\Delta_M]=\sum_{s=0}^N c_{N-s}(\mathcal E_{12})\{\mathcal B^\alpha\}_s.
\]
Let us calculate the Chern degree of each summand. By \eqref{eq:ch-V} for $a\ge1$ we have
\[
 \begin{aligned}
 A_a(\mathcal V_M\langle\alpha_M\rangle)
 &=c_a(L)-(L\cdot\alpha_S+\lambda)c_{a-1}(\pt)\in C_a,\\
 B_a(\mathcal V_M\langle\alpha_M\rangle)
 &=-c_{a-1}(\pt)\in C_{a-1}.
 \end{aligned}
\]
For example $B_1(\mathcal V_M\langle\alpha_M\rangle)=-c_0(\pt)=-\eta$. In general each $B_a$ after substitution has codimension $a$ and Chern degree at most $a-1$. Since each monomial of $\{\mathcal B\}_s$ modulo $\mathcal J_{\mathrm{odd}}$ contains at least $r-1$ such factors, we get
\[
 c_{N-s}(\mathcal E_{12})\{\mathcal B^\alpha\}_s
 \in C_{N-s}\cdot C_{s-(r-1)}\subseteq C_{N-r+1}=C_{2g}.
\]
Dividing by $r(-1)^N$ gives the assertion of Theorem~\ref{thm:diagonal},
\begin{equation}\label{eq:diag-bound}
 [\Delta_M]\in C_{2g} H^{2N}(M^2).
\end{equation}

\subsection{The perverse degrees of the tautological classes}\label{subsec:overview}
We still need the inclusion $C_k\subseteq P_k$ used in the calculation with the diagonal. By Definition~\ref{defn:filtrations} it suffices to prove
\[
 c_s(\gamma)\in P_s,\qquad P_a\cup P_{a'}\subseteq P_{a+a'}.
\]
Assume $g\ge1$ and $r>1$. For $g=0$ or $r=1$ see Proposition~\ref{prop:C-in-P}.

In \S\ref{sec:mult} we calculate $\ch^\alpha_{s+1}(\mathcal F)$ using the space $Y=\mathbb P_{S\times M}(\mathcal F)$ of length-one quotients of $\mathcal F$. The support $x$ of the quotient lies on $h(F)$. Thus we have two morphisms
\[
 \begin{aligned}
 j\colon Y&\longrightarrow S\times M,& (F\twoheadrightarrow k_x)&\longmapsto(x,F),\\
 f\colon Y&\longrightarrow W,&(F\twoheadrightarrow k_x)&\longmapsto(x,h(F)),
 \end{aligned}
\]
where $W$ is the universal curve. For the tautological quotient line bundle $\mathcal O_Y(1)$ put $\xi=c_1(\mathcal O_Y(1))+j^*\alpha$. Using the resolution of $\mathcal F$ in \S\ref{subsec:univ} we realize $Y$ as the zero locus of a section on $\mathbb P(V)$. By the projective bundle formula we obtain \eqref{eq:segre}. Taking the logarithm gives
\[
 \log\Bigl(1+\sum_{a\ge0}(j_*\xi^a)z^{a+1}\Bigr)
 =\sum_{s\ge0}s!\,\ch^\alpha_{s+1}(\mathcal F)z^{s+1}.
\]
Here $z$ is a formal variable and $j_*\colon H^m(Y)\to H^{m+2}(S\times M)$ is the Gysin map. Thus we are led to study the perverse filtration for $f$ as well as that for $h$.

\medskip
\noindent\textbf{Multiplicativity.}
Let $u\colon X\to T$ be either $h$ or $f$, and put $t=\dim T$ and $K=\mathsf R u_*\mathbb Q_X$. By Definition~\ref{defn:filtrations}, classes in $P_a^u$ and $P_{a'}^u$ come from the hypercohomology of $ {}^p\tau_{\le t+a}K$ and $ {}^p\tau_{\le t+a'}K$ respectively. Since the external product is perverse exact, the product of these classes on $X^2$ comes from $ {}^p\tau_{\le 2t+a+a'}(K\boxtimes K)$. To show that the cup product belongs to $P_{a+a'}^u$, we prove that for the diagonal $\delta\colon T\hookrightarrow T^2$ the cup product map factors as
\[
 \delta^*{}^p\tau_{\le 2t+a+a'}(K\boxtimes K)
 \longrightarrow {}^p\tau_{\le t+a+a'}K\longrightarrow K .
\]
In Appendix~\ref{app:diagonal} we give a proof of this factorization following the argument of Wang, Wang and Yu \cite[\S3]{WWY}. Here $t=b$ for $h$ and $t=b+1$ for $f$.

To apply Proposition~\ref{prop:app-diag} we use the action on $h^{-1}(C)$ and $f^{-1}(x,C)$ given by tensoring with line bundles of degree zero on each irreducible component of $C$ (Proposition~\ref{prop:mult}). We also need to show that all fibers of $f$ have pure dimension $g$. Given $(x,C)\in W$, let $M_{C,x,\ell}$ be the locus of $F\in h^{-1}(C)$ with $\dim(F\otimes k_x)=\ell$. For such an $F$ the quotients $F\twoheadrightarrow k_x$ form a $\mathbb P^{\ell-1}$. Applying Yuan's estimate \cite{Y} to $S$ and its blowup at $x$ we get for any closed point $y\in f^{-1}(x,C)$ (Proposition~\ref{prop:pure-fibers})
\[
 g=\dim Y-\dim W\le\dim_y f^{-1}(x,C)
 \le\max_\ell\{\dim M_{C,x,\ell}+\ell-1\}\le g .
\]

\medskip
\noindent\textbf{The class $\xi$.}
For $C$ smooth let $J^a=f^{-1}(x,C)\simeq\Pic^a(C)$ with $a=\chi+g-1$. The restriction of $\mathcal O_Y(1)$ to this fiber is the restriction of the universal line bundle on $C\times J^a$ to $\{x\}\times J^a$. By the calculation in Lemma~\ref{lem:gysin-perv},
\[
 \beta^2\,\xi|_{J^a}=c_1(\beta)|_{J^a}=0.
\]
Thus $\xi|_{J^a}=0$ since $\beta^2>0$. The same lemma gives $\xi\in P^f_1$ and $j_*P^f_l\subseteq P_l^{\id_S\times h}=H^*(S)\otimes P_l$.
Hence by multiplicativity $j_*\xi^a\in H^*(S)\otimes P_a$. In the coefficient of $z^{s+1}$ in the logarithm above, a product of $p\ge1$ factors $j_*\xi^{a_\nu}$ satisfies
\[
 \sum_{\nu=1}^p(a_\nu+1)=s+1,\qquad \sum_{\nu=1}^p a_\nu=s+1-p\le s.
\]
Thus $\ch^\alpha_{s+1}(\mathcal F)\in H^*(S)\otimes P_s$. By \eqref{eq:chern-gen} we have $c_s(\gamma)\in P_s$ and hence $C_k\subseteq P_k$. Now by \eqref{eq:diag-bound} we can take $n=2g$ in the calculation with the diagonal and get $P_k\subseteq C_k$.

\medskip
\noindent\textbf{Chern symmetry and $\chi$-independence.}
Lim, Moreira and Pi studied Chern symmetry for moduli spaces of vector bundles on a curve \cite[Theorem~0.2 and Corollary~1.10]{LMP} and predicted a similar symmetry for $M$ \cite[Remark~1.11]{LMP}. Indeed, by Theorem~\ref{thm:main} and perverse duality we have a perfect pairing
\[
  \Gr^C_k H^m(M) \otimes \Gr^C_{2g-k} H^{2N-m}(M) \longrightarrow \mathbb{Q},
  \qquad (u, v) \longmapsto \int_M u \cup v,
\]
where we take representatives in $C_k$ and $C_{2g-k}$ respectively. Since $1$ pairs with the point class, the top Chern degree is $2g$.

So far we have fixed $\chi$. Recall that tensoring by $\mathcal O_S(H)$ preserves stability and $\chi(F(H))=\chi+d$. Thus we have an isomorphism $M^H_{\beta,\chi}\simeq M^H_{\beta,\chi+d}$ over $|\beta|$. What happens if the difference of the two Euler characteristics is not divisible by $d$?

Let $\chi$ and $\chi'$ be any two integers relatively prime to $d=H\cdot\beta$. By Maulik and Shen \cite[Theorem~0.1]{MS} for toric del Pezzo surfaces and Yuan \cite[Theorem~1.4]{Y} for general del Pezzo surfaces, we have an isomorphism of graded vector spaces
\[
 H^*(M^H_{\beta,\chi})\simeq H^*(M^H_{\beta,\chi'})
\]
preserving the perverse filtration. For arbitrary Euler characteristics their theorems compare the intersection cohomology groups. In our case these are the ordinary cohomology groups since both moduli spaces are smooth. Applying Theorem~\ref{thm:main} to both sides, we see that this isomorphism preserves the Chern filtration as well. In particular
\[
 \dim\Gr_k^C H^m(M^H_{\beta,\chi})=\dim\Gr_k^C H^m(M^H_{\beta,\chi'}).
\]
For example, take $S=\mathbb P^2$, $H$ the class of a line and $\beta=5H$. For $\chi=1$ and $\chi'=2$ we get the same dimensions for all $k,m$. On the other hand, since $1\not\equiv\pm2\bmod 5$, the two cohomology rings are not isomorphic as graded algebras by Lim, Moreira and Pi \cite[Theorem~1.2]{LMPring}. Lim, Moreira and Pi have also studied the Chern filtration using parabolic sheaves. See the talks of Moreira and Pi \cite{Mor,Pi}.

\medskip
\noindent\textbf{Acknowledgements.}
I am grateful to Weite Pi for introducing me to the $P=C$ conjecture and to Woonam Lim and Feinuo Zhang for helpful discussions. This work was supported by JSPS KAKENHI Grant Number JP25K17226 and by World Premier
International Research Center Initiative (WPI), MEXT, Japan.

\smallskip
\noindent\textbf{Use of AI.}
The author used ChatGPT to assist with drafting and revising the exposition and organizing parts of the manuscript. It was also used to discuss mathematical arguments and suggest points for further verification. The author takes full responsibility for the final text,
including the mathematical arguments and references.

\section{Multiplicativity and the inclusion \texorpdfstring{$C_\bullet \subseteq P_\bullet$}{C <= P}}\label{sec:mult}

Let us first consider the product $c_s(\gamma)c_{s'}(\gamma')$. Once we know that $c_s(\gamma)\in P_s$ and $c_{s'}(\gamma')\in P_{s'}$, we would like to conclude that their product is in $P_{s+s'}$. Thus we first consider the multiplicativity of the perverse filtration. To calculate $c_s(\gamma)$ we use the powers of $\xi$ as in \S\ref{subsec:overview}. For this reason we need multiplicativity for $f\colon Y\to W$ as well as for $h$.

\subsection{The relative Picard scheme and multiplicativity}
For a smooth curve $C\in B$ we know that $\Pic^0(C)$ acts on $h^{-1}(C)=\Pic^{\chi+g-1}(C)$ by tensor product. In order to apply Proposition~\ref{prop:app-diag} we need to consider this action also over singular curves. First of all we check that all the fibers of $h$ have dimension $g$.

Let us consider $B=|\beta|$. By Kodaira vanishing applied to $\beta+L$, we have $H^{>0}(S,\mathcal O_S(\beta))=0$. The formula for $b$ in \eqref{eq:num-inv} follows from Riemann--Roch. For $r\ge2$ we have
\[
  (\beta + L)^2 = \beta^2 + 2r + q \ge 6, \qquad
  (\beta+L)\cdot A\ge2 \quad\text{for every nonzero effective }A,
\]
since both $\beta$ and $L$ are ample. By Reider's theorem \cite{Rei}, $|\beta|$ is base-point free. Thus the universal curve $W\subset S\times B$ is a $\mathbb P^{b-1}$-bundle over $S$ and in particular is smooth. By Bertini's theorem a general member of $|\beta|$ is smooth and connected.

If $r=1$, by the Hodge index theorem and the rationality of $S$ we have
\[
  1 = (L \cdot \beta)^2 \ge L^2 \beta^2 = q\beta^2 \;\Longrightarrow\; q = \beta^2 = 1,\quad \beta = L.
\]
In this case $|\beta|$ is a pencil of integral curves since $L\cdot\beta=1$. Two distinct members meet in a single point with multiplicity one. Thus the base point is simple and a general member is smooth. In particular taking $\beta=L$ in the two cases gives a smooth anticanonical curve for any $1\le q\le9$, of genus one by adjunction.

Let $B^{\mathrm{sm}}\subset B$ parametrize the smooth curves. For $C\in B^{\mathrm{sm}}$ the direct images of line bundles of degree $\chi+g-1$ on $C$ give precisely the stable sheaves in $h^{-1}(C)$. This works also in families since $\mathcal F$ is flat over $M$ and hence is invertible on its Fitting divisor over $B^{\mathrm{sm}}$ by the fiberwise criterion \cite[Tag~00MH]{Stacks}. Taking line bundles up to twists from the base we identify $h^{-1}(B^{\mathrm{sm}})$ with the relative $\Pic^{\chi+g-1}$. Hence $h$ is surjective by properness.

For any $C\in B$ we have $K_S\cdot T<0$ for each component $T$ of $C$. Thus by \cite[Corollary~1.3]{Y} the stack of stable sheaves over $C$ has dimension at most $g-1$. This stack is a $\mathbb G_m$-gerbe over $h^{-1}(C)$, which is locally cut out by $b$ equations in $M$. For each irreducible component $Z$ of the fiber we thus have $g=N-b\le\dim Z\le\dim h^{-1}(C)\le(g-1)+1=g$, giving a local complete intersection of pure dimension $g$. In particular every component of $M$ dominates $B$. The irreducibility of $M$ now follows from that of the general fiber.

As $R^{>2g}h_*\mathbb Q_M=0$ and $\dim B=b$, the perverse cohomology of $\mathsf R h_*\mathbb Q_M$ vanishes in degrees greater than $b+2g$ and hence, by duality, in degrees less than $b$. By the decomposition theorem \cite{BBD} we have
\[
  \mathsf R h_*\mathbb{Q}_M \simeq \bigoplus_{i=0}^{2g} \mathcal{K}_i[-b-i], \qquad
  \mathcal{K}_i := {}^{p}\mathcal{H}^{b+i}(\mathsf R h_*\mathbb{Q}_M).
\]
For $g=0$ the morphism $h$ is finite with general fiber one reduced point. By normality of $B$ we have $h \colon M \xrightarrow{\sim} B$ and $P_0 H^*(M) = H^*(M) = \mathbb{Q}[\eta]/(\eta^{b+1}) = C_0 H^*(M)$.

Now we assume $g\ge1$. For example, let $C=C_1\cup C_2$ be a reduced curve with two irreducible components. Take smooth points $x_i\in C_i$ away from $C_1\cap C_2$. Then $N_0=\mathcal O_C(x_1-x_2)$ has degree zero on $C$ and degree one on $C_1$. In this case $\chi(F\otimes N_0)=\chi(F)$ for $F\in h^{-1}(C)$, whereas for a subsheaf $G$ with cycle $C_1$ we have $\chi(G\otimes N_0)=\chi(G)+1$. Thus in order to preserve the slopes of all subsheaves we consider line bundles of degree zero on each irreducible component.

\begin{lem}\label{lem:pic-group}
For $g \ge 1$ the group scheme $J \to B$ of line bundles of multidegree zero on $W/B$ is smooth, separated, and quasi-projective, with connected fibers of dimension $g$. It acts on $M$ over $B$ with affine stabilizers.
\end{lem}

\begin{proof}
We denote by $\pi \colon W \to B$ the universal family of curves. By the ampleness of $\beta$ and Kodaira vanishing, we have
\[
  H^0\bigl(S, \mathcal{O}_S(-\beta)\bigr) = H^1\bigl(S, \mathcal{O}_S(-\beta)\bigr) = 0
  \;\Longrightarrow\; \pi_*\mathcal{O}_W = \mathcal{O}_B \text{ universally},
\]
and hence $\Pic_{W/B}$ exists and is smooth over $B$ \cite[Tags~0D2C and~0DPK]{Stacks}. For $N_0\in\Pic(C)$ on $C=\sum_i n_iT_i$ with $T_i$ distinct integral curves, the total degree is $\deg_C N_0=\sum_i n_i\deg(N_0|_{T_i})$ \cite[Tag~0AYW]{Stacks}, while $N_0\in J_C$ if and only if all $\deg(N_0|_{T_i})$ vanish. Let $\deg\colon\Pic_{W/B}\to\underline{\mathbb Z}_B$ be the total degree map. For a subcurve $A=\sum_i a_iT_i$ we write $\deg_A N_0=\deg(N_0|_A)=\sum_i a_i\deg(N_0|_{T_i})$. Thus
\[
  \ker(\deg) \setminus J
  = \bigcup_{\substack{\beta = A + A' \\ A, A' > 0}}
    \im\Bigl( \bigl(\ker(\deg) \times_B (|A| \times |A'|)\bigr)_{\deg_A \neq 0} \longrightarrow \ker(\deg) \Bigr).
\]
There are only finitely many such decompositions since cycles of $H$-degree at most $d$ form a bounded family and $\Pic^0(S)=0$. Each image is closed in $\ker(\deg)$ since $\deg_A$ is locally constant and the addition map $|A|\times |A'|\to B$ is proper.

We denote by $\widetilde T_i$ the normalization of $T_i$ and by $g_i$ its genus. Let $\mathcal N$ be the nilradical of $\mathcal O_C$. We write $J_C^{\mathrm{aff}}$ for the largest connected affine subgroup of the identity component of $J_C$ and similarly for $C_{\mathrm{red}}$. To calculate $J_C$ we first restrict line bundles to $C_{\mathrm{red}}$ and then pull back to the $\widetilde T_i$. We have two exact sequences
\begin{equation}\label{eq:pic-devissage}
  1 \longrightarrow J_C^{\mathrm{aff}} \longrightarrow J_C \longrightarrow \prod_i \Pic^0(\widetilde{T}_i) \longrightarrow 1,
\end{equation}
\[
  0\longrightarrow H^1(C,\mathcal N)\xrightarrow{\;\exp\;}J_C^{\mathrm{aff}}
  \longrightarrow J_{C_{\mathrm{red}}}^{\mathrm{aff}}\longrightarrow1 .
\]
In fact the kernel of $\mathcal O_C^\times\to\mathcal O_{C_{\mathrm{red}}}^\times$ is $1+\mathcal N$. As the constant units lift to $C$ and $H^2(C,\mathcal N)=0$, restriction to $C_{\mathrm{red}}$ is surjective on Picard groups with kernel $H^1(C,\mathcal N)$ via the exponential map. By the normalization sequence for units, $J_{C_{\mathrm{red}}}^{\mathrm{aff}}$ is a quotient of connected affine groups of units modulo the conductor. It follows that $J_C$ is connected, and by smoothness its dimension is $h^1(C,\mathcal O_C)=g$.

To prove separatedness and quasi-projectivity we find a single polarization making all the line bundles in $J$ stable. Let $A_0=\beta+K_S$. By Kodaira vanishing and Riemann--Roch we have $h^0(S,\mathcal O_S(A_0))=g\ge1$. If $A_0\cdot T<0$ for some integral curve $T$, then $T^2<0$ since $A_0$ is effective. By adjunction $(T^2,L\cdot T)=(-1,1)$, contradicting $\beta\cdot T\ge1$. Hence $A_0$ is nef.

For $N_0\in J_C$ we consider a subsheaf $G\subset N_0$ of cycle $0<A<C$. We let $C'=C-A$. We claim that $G\subseteq N_0|_A(-C')$. Indeed, let $a_i$ be the multiplicity of $T_i$ in $A$ and $z_i$ a uniformizer at the generic point $\eta_i$ of $T_i$. The unique submodule of length $a_i$ of $\mathcal O_{S,\eta_i}/(z_i^{n_i})$ is $(z_i^{n_i-a_i})$. Thus the map $G\to N_0|_{C'}$ is generically zero and hence zero by purity. This proves the claim. Since the two sheaves in the inclusion have the same cycle, $\chi(G)\le\chi(N_0|_A(-C'))$.

We also have $A\cdot C'>0$. Otherwise both $A^2$ and $(C')^2$ would be positive, and both $A$ and $C'$ intersect $\beta$ positively, contradicting the Hodge index theorem. Now for $H_\varepsilon=A_0+\varepsilon H$ we have
\begin{align*}
  2\chi\bigl(N_0|_A(-C')\bigr)&=-A_0\cdot A-A\cdot C', \qquad 2\chi(N_0)=-A_0\cdot\beta=2-2g,\\
  2\bigl(\chi(N_0) H_\varepsilon\cdot A-\chi(N_0|_A(-C'))H_\varepsilon\cdot\beta\bigr)
    &=(2g-2)A\cdot C'+O(\varepsilon).
\end{align*}
For $g>1$ the last expression is positive for sufficiently small rational $\varepsilon>0$, which we can choose uniformly since there are only finitely many decompositions of $\beta$. For $g=1$ we have $A_0\cdot\beta=0$, so $A_0=0$ by effectivity and $\chi(N_0|_A(-C'))<0=\chi(N_0)$. A proper subsheaf with cycle $C$ has strictly smaller Euler characteristic. Thus $N_0$ is $H_\varepsilon$-stable in both cases.

After clearing the denominators of $H_\varepsilon$, we denote by $M^\circ$ the locus of $H_\varepsilon$-stable sheaves of class $(\beta,1-g)$ which are invertible on their Fitting divisors. By the fiberwise criterion for local freeness \cite[Tag~00MH]{Stacks} and properness, this is an open locus.

Recall that in the construction of the moduli space we choose a basis of the space of sections of a sufficiently large twist. If this space has dimension $l$, the corresponding open set of the Quot scheme over $M^\circ$ is a principal $\mathrm{PGL}_l$-bundle \cite[Theorem~4.3.4 and Corollary~4.3.5]{HL}. Since the scalar matrices act trivially, the quotient stack by $\GL_l$ is a $\mathbb G_m$-gerbe. Hence $M^\circ$ represents the fppf sheafification of the isomorphism classes of these sheaves. Thus we may identify $M^\circ$ with the open subspace of $\ker(\deg)$ parametrizing stable line bundles. In particular, $J$ is an open subscheme of $M^\circ$, and hence is separated and quasi-projective.

We now consider $F\in h^{-1}(C)$. Tensoring $F$ by $N_0$ does not change its Fitting divisor. For any subsheaf $G\subseteq F$, by filtering $G$ by the ideals of the components $T_i$ we have
\[
  \chi(G \otimes N_0) - \chi(G) = \sum_i \length_{\mathcal{O}_{S,\eta_i}}(G_{\eta_i})\, \deg(N_0|_{T_i}) = 0.
\]
Thus tensoring by $N_0$ preserves stability. Since tensoring by a line bundle from the base acts trivially on the moduli space, we obtain an action $J\times_B M\to M$.

It remains to show that the stabilizer of $F$ is affine. We pull back $F$ to each $\widetilde T_i$ and take the determinant after dividing out the torsion. Then
\[
  F \otimes N_0 \simeq F \;\Longrightarrow\; (N_0|_{\widetilde{T}_i})^{e_i} \simeq \mathcal{O}_{\widetilde{T}_i}, \qquad
  e_i := \rk\bigl(F|_{\widetilde{T}_i}/\mathrm{tors}\bigr) > 0,
\]
where the positivity of $e_i$ follows from Nakayama's lemma. Hence the image of the stabilizer in $\prod_i\Pic^0(\widetilde T_i)$ is finite. By \eqref{eq:pic-devissage} the stabilizer is closed in a finite union of translates of $J_C^{\mathrm{aff}}$, and is therefore affine.
\end{proof}

Recall that for a length-one quotient $F\twoheadrightarrow k_x$ we have to specify the point $x$ on the curve $C$. Thus the base for the family of quotients is $W$ instead of $B$. We will use the same group $J_C$ over $(x,C)$. For this reason we state the following proposition for both bases.

\begin{prop}\label{prop:mult}
The perverse filtration $P^h_\bullet$ for $h$ is multiplicative. For $g \ge 1$ and $r > 1$, the same holds for any projective morphism $u \colon X \to W$ with $X$ smooth of pure dimension $N+1$ and all fibers pure of dimension $g$, provided $J_W:=J\times_B W$ acts on $X$ over $W$ with affine stabilizers.
\end{prop}

\begin{proof}
For $g=0$ this follows from $M\simeq B$. For $g\ge1$ we see from \eqref{eq:pic-devissage} that the abelian quotient of $J_C$ has dimension $\sum_i g_i$. Thus by \eqref{eq:app-rank} we need to show that the locus of these curves has codimension at least $g-\sum_i g_i$ in $B$.

We stratify $B$ according to the classes, multiplicities and geometric genera of the irreducible components of $C=\sum_{i=1}^s n_iT_i$. Constructibility of the geometric genus follows by spreading out the normalization of the generic integral curve and using Noetherian induction. Let $T$ be one such stratum and let $r_i=L\cdot T_i$. Since the addition map for divisors is finite, by applying \cite[Corollary~4.2]{MS} to the family of each integral component we have
\[
  \dim T \le \sum_{i=1}^s \bigl(\dim |T_i| - p_a(T_i) + g_i\bigr) = \sum_{i=1}^s (r_i - 1 + g_i),
\]
where the last equality follows from $\dim|T_i|-p_a(T_i)=r_i-1$. Indeed, for $T_i$ nef this is given by Kodaira vanishing and Riemann--Roch. Otherwise $T_i$ is a $(-1)$-curve by adjunction and the equality follows directly. Since $b-g=r-1$ and $r=\sum_i n_ir_i$, we obtain
\begin{equation}\label{eq:stratum-bound}
  b - g + \sum_{i=1}^s g_i - \dim T \ge s - 1 + \sum_{i=1}^s (n_i - 1)r_i \ge 0.
\end{equation}

Let $u_0\colon X_0\to T_0$ denote either $h$ or $u$ and let $t=\dim T_0=b+\epsilon$, where $\epsilon=0$ or $1$ respectively. By Lemma~\ref{lem:pic-group} or by assumption, $G=J\times_B T_0$ acts with affine stabilizers on $X_0$. For $y\in T_0$ over $C\in T$, by \eqref{eq:pic-devissage} and \eqref{eq:stratum-bound} we have
\[
 \dim(T_0\times_B T)\le\dim T+\epsilon
 \le t-g+\sum_i g_i=t-g+\dim(G_y/G_y^{\mathrm{aff}}).
\]
After refining the inverse images into smooth strata, we have \eqref{eq:app-rank}. Since the fibers of $u_0$ are of pure dimension $g$, both assertions follow from Proposition~\ref{prop:app-diag}.
\end{proof}

\subsection{The space of length-one quotients}
Now we take $X$ in Proposition~\ref{prop:mult} to be the space $Y$ of length-one quotients $F\twoheadrightarrow k_x$. Since the Fitting ideal of $\mathcal F$ annihilates $\mathcal F$, the morphism from $Y$ to $S\times B$ factors through the universal curve $W$. For $r>1$ we have the following commutative diagram
\begin{equation}\label{eq:quot1-diag}
  \begin{CD}
    Y := \mathbb{P}_{S \times M}(\mathcal{F}) @>{j}>> S \times M \\
    @V{f}VV @VV{h_S := \id_S \times h}V \\
    W @>{\iota}>> S \times B.
  \end{CD}
\end{equation}

For a smooth $C$ and $x\in C$, $F$ is a line bundle on $C$ and the quotient at $x$ is unique up to isomorphism. Thus $f^{-1}(x,C)\simeq h^{-1}(C)$. At a singular point of $C$ there may be more than one choice of the quotient. We first check that $Y$ is smooth.

\begin{lem}\label{lem:Y-smooth}
For $r > 1$ the variety $Y$ is smooth of dimension $N + 1$.
\end{lem}

\begin{proof}
Let $(x,[F],[p\colon F\twoheadrightarrow k_x])\in Y$ and let $F'=\ker p$. Suppose we have a nonzero map $F'\to F(-L)$ with image $I$ and kernel $K_0$. We write $D=c_1(I)$. Since $\chi(F')=\chi(F)-1$, by applying stability to $K_0$ when it is nonzero and to $I(L)\subseteq F$, we have
\[
  \begin{cases}
    K_0 \neq 0 \;\Longrightarrow\; \mu\, H \cdot D - 1 < \chi(I) \le \mu\, H \cdot D - L \cdot D & (\text{contradicting } L \cdot D \ge 1), \\
    K_0 = 0 \;\Longrightarrow\; D = \beta \text{ and } \mu d - 1 \le \mu d - r & (\text{contradicting } r > 1).
  \end{cases}
\]
Thus by Serre duality $\Ext^2_S(F,F')=\Hom_S(F',F(-L))^\vee=0$.

We recall the presentation $\varphi\colon A\to V$ of $\mathcal F$ in \S\ref{subsec:univ}. Then $Y$ is the zero locus in $\mathbb P(V)$ of the composition $A\to V\to\mathcal O_{\mathbb P(V)}(1)$. Let $\widetilde p\colon V_{x,F}\to k_x$ be the quotient corresponding to $p$. In the direction of the projective fiber the differential is the map on $V_{x,F}^\vee/\langle\widetilde p\rangle$ induced by the first arrow in the exact sequence
\[
 V_{x,F}^\vee \xrightarrow{\varphi^\vee} A_{x,F}^\vee \longrightarrow \Ext^1_S(F,k_x)\longrightarrow0 .
\]
We now fix $x$ and deform $F$. For a first-order deformation $\varphi+\epsilon\dot\varphi$, the obstruction to lifting $p$ is $[\widetilde p\,\dot\varphi]\in\Ext^1_S(F,k_x)$, the pushout by $p$ of the corresponding extension of $F$ by itself. Thus modulo $\im\varphi^\vee$ the differential along $M$ is, up to sign, the first map in the exact sequence
\[
 \Ext^1_S(F,F)\xrightarrow{p_*}\Ext^1_S(F,k_x)\longrightarrow\Ext^2_S(F,F')=0 .
\]
Hence $p_*$ is surjective, so the section is transverse to the zero section and $\dim Y=N+2+\rk V-1-\rk A=N+1$.
\end{proof}

We fix $(x,C)\in W$ and write $C=\sum_i n_iT_i$. Let $M_{C,x,\ell}=\{[F]\in h^{-1}(C)\mid\dim(F\otimes k_x)=\ell\}$. For example if $\ell=2$, the quotients at $x$ form a $\mathbb P^1$. Thus we need $\dim M_{C,x,2}\le g-1$. In general the quotients at $x$ form a $\mathbb P^{\ell-1}$. It suffices to show that $\codim_{h^{-1}(C)}M_{C,x,\ell}\ge\ell-1$. In fact we have the following estimate.

\begin{prop}\label{prop:pure-fibers}
For $g \ge 1$, $r > 1$, and every $(x, C) \in W$, one has
\[
  \dim M_{C,x,\ell} \le g - \left\lceil \frac{\ell(\ell - 1)}{4} \right\rceil \le g + 1 - \ell \qquad (\ell \ge 1).
\]
Every fiber of $f \colon Y \to W$ is pure of dimension $g$.
\end{prop}

\begin{proof}
We apply Yuan's dimension estimate first on $S$ and then on $\Bl_x S$. The integer $\ell$ will occur in the multiplicity of the exceptional divisor in the cycle of the transformed sheaf.

Let $G$ be a pure one-dimensional sheaf of cycle $D=\sum_i n_i T_i$ on a smooth projective surface $X$. We choose a uniformizer $z_i$ at the generic point $\eta_{T_i}$ of $T_i$. For the partition of $n_i$ associated to $G$ we write
\[
  a_{ij} := \dim_{\mathbb{C}(T_i)}(z_i^{j-1} G / z_i^j G)_{\eta_{T_i}}, \qquad
  \sum_j a_{ij} = n_i, \qquad
  \delta_i := \sum_j a_{ij}(a_{ij} - 1) = \sum_j a_{ij}^2 - n_i.
\]
Let $\mathfrak M_X(D,\chi;\mathbf a)$ be the stack of pure sheaves of fixed cycle $D$, Euler characteristic $\chi$ and partitions $\mathbf a=(a_{ij})$. Taking the dimension to be the supremum over bounded locally closed strata, we have
\begin{equation}\label{eq:yuan-stack}
  2 \dim \mathfrak{M}_X(D,\chi;\mathbf{a}) \le D \cdot (D + K_X) + \sum_i (K_X \cdot T_i) \delta_i.
\end{equation}
Indeed, for $D=n_1T_1$ the upper filtration of Yuan is given at the generic point by the images of powers of $z_1$ \cite[Proposition~2.1]{Y}. Thus the ranks in this filtration are the nonzero $a_{1j}$ in reverse order, and \eqref{eq:yuan-stack} follows from \cite[Theorem~4.1]{Y} for either sign of $K_X\cdot T_1$.

In general we separate one component at a time. Multiplication by the defining section of $n_1T_1$ gives
\[
 0\longrightarrow G_1:=\ker(G\to G(n_1T_1))\longrightarrow G\longrightarrow G'\longrightarrow0
\]
where $G_1$ and $G'$ have cycles $n_1T_1$ and $D-n_1T_1$ respectively, with the induced partitions. In fact this can be checked at the generic points, and both sheaves are pure since $G_1\subset G$ and $G'\subset G(n_1T_1)$. As the two cycles have no common component, by purity, Serre duality and Riemann--Roch we have
\[
  \Hom_X(G', G_1) = \Ext^2_X(G', G_1) = 0 \;\Longrightarrow\; \dim \Ext^1_X(G', G_1) = -\chi_X(G', G_1) = n_1 T_1 \cdot (D - n_1 T_1).
\]
For a bounded family take the flattening stratification for $\coker(G(-jT_i)\to G)$, $1\le j\le n_i$. The leading coefficients of the Hilbert polynomials for a polarization $H_X$ are $(H_X\cdot T_i)\sum_{h\le j}a_{ih}$. Taking $i=1$, $j=n_1$ and twisting by $n_1T_1$, we see that $G_1,G'$ are flat on each stratum and their formation commutes with base change. Any isomorphism of middle terms preserves $G_1$, giving a monomorphism into the stack of extensions. The relative dimension of the stratum is bounded by that of the full extension stack over the two factors, namely $\dim\Ext^1-\dim\Hom=n_1T_1\cdot(D-n_1T_1)$, the cross term in $D^2/2$. Thus \eqref{eq:yuan-stack} follows by induction.

Going back to $M_{C,x,\ell}$, take a smooth dense open subset $U$ of an irreducible component of $(M_{C,x,\ell})_{\mathrm{red}}$ with constant partitions and set $\mathcal F_U=\mathcal F|_{S\times U}$. Applying \eqref{eq:yuan-stack} on $S$ to the $\mathbb G_m$-gerbe over $U$, of dimension $\dim U-1$, we get
\begin{equation}\label{eq:bound-S}
  2(g - \dim U) \ge \sum_i r_i \delta_i,
\end{equation}
where $r_i=L\cdot T_i$. So far we have not used $\ell$. Let $m_i=\mult_x T_i$ and let $\sigma\colon\widehat S=\Bl_x S\to S$ be the blowup at $x$ with exceptional divisor $R=(e_R=0)$. We set
\[
 \widehat{\mathcal F}_U:=\sigma^*\mathcal F_U/\Ann_{\sigma^*\mathcal F_U}(\mathcal I_R).
\]
Here we divide out only the subsheaf killed by $e_R$ itself. Locally along $\{x\}\times U$ we may split off an invertible block in the presentation of $\mathcal F_U$. Since the corank is $\ell$ and $U$ is reduced, the remaining $\ell\times\ell$ matrix $\varphi_0$ vanishes along $\{x\}\times U$. Write $\sigma^*\varphi_0=e_R\varphi'$. As $(e_R\im\varphi':e_R)=\im\varphi'$ in the free target, the subsheaf killed by $e_R$ is $\im\varphi'/e_R\im\varphi'$. Thus
\[
 \widehat{\mathcal F}_U=\coker\bigl(\varphi'\colon\mathcal O(R)^\ell\to\mathcal O^\ell\bigr),\qquad
 \det \varphi'=\sigma^*\det(\varphi_0)/e_R^\ell .
\]
These cokernels glue by the definition of $\widehat{\mathcal F}_U$. On each fiber over $U$ the determinant is not identically zero, so $\varphi'$ is injective. By \cite[Tag~00ME]{Stacks} the cokernel is flat over $U$, and its fibers are pure by Auslander--Buchsbaum. For each $[F]\in U$ we have
\[
 0\longrightarrow\mathcal O_R(-1)^\ell\longrightarrow\sigma^*F
 \longrightarrow\widehat F\longrightarrow0,\qquad \mathsf R \sigma_*\widehat F\simeq F ,
\]
where the first term in the exact sequence comes from $\mathcal O_R(R)=\mathcal O_R(-1)$. Indeed, $\sigma^*\varphi_0$ is injective, so $\mathsf L \sigma^*F=\sigma^*F$. The second assertion then follows from $\mathsf R \sigma_*\mathcal O_{\widehat S}=\mathcal O_S$ and $\mathsf R \Gamma(R,\mathcal O_R(-1))=0$. In particular $\chi(\widehat F)=\chi(F)$. Denoting the strict transform of $T_i$ by $\widehat T_i$, we have
\begin{align*}
  \widehat C:=c_1(\widehat F)&=\sigma^* C-\ell R=\sum_i n_i\widehat T_i+n_R R,\qquad n_R=\sum_i n_i m_i-\ell,\\
  \mathbb C\subseteq\End(\widehat F)&\hookrightarrow\Hom(\sigma^*F,\widehat F)=\End(F)=\mathbb C .
\end{align*}
In particular $\widehat F$ is simple, and taking the direct image recovers $F$. Pulling back a smooth atlas of $\Coh(\widehat S)$ of relative dimension $a$, we obtain a space of dimension $\dim U+a$. Each nonempty geometric fiber over the atlas has dimension one, since $F$ is determined by $\widehat F$ and $\operatorname{Aut}(\widehat F)=\mathbb G_m$. Hence the image in the stack has dimension at least $\dim U-1$.

After shrinking $U$ we may assume that the partition along $R$ is also constant. We take $\delta_R=0$ if $n_R=0$. Since $K_{\widehat S}\cdot\widehat T_i=m_i-r_i$, $K_{\widehat S}\cdot R=-1$ and $\widehat C\cdot(\widehat C+K_{\widehat S})=2g-2-\ell(\ell-1)$, by applying \eqref{eq:yuan-stack} on $\widehat S$ we obtain
\begin{equation}\label{eq:bound-Shat}
  2(g - \dim U) \ge \ell(\ell - 1) + \sum_i (r_i - m_i) \delta_i + \delta_R.
\end{equation}
The coefficient $r_i-m_i$ may be negative. This is why we also need the estimate on $S$. Indeed, by adjunction on $\widehat T_i$ and the Hodge index theorem for $T_i$ and $L$, we have
\[
  m_i(m_i - 1) \le T_i^2 - r_i + 2 \le \frac{r_i^2}{q} - r_i + 2
  \;\Longrightarrow\; m_i \le r_i \text{ or } (q, r_i, m_i) = (1, 1, 2)
  \;\Longrightarrow\; 2r_i - m_i \ge 0.
\]
Thus by adding \eqref{eq:bound-S} and \eqref{eq:bound-Shat} we obtain
\[
  4(g-\dim U)\ge \ell(\ell-1)+\sum_i(2r_i-m_i)\delta_i+\delta_R\ge\ell(\ell-1),
\]
which proves the first assertion since $g-\dim U$ is an integer and $\lceil\ell(\ell-1)/4\rceil\ge\ell-1$.

Since $h$ is surjective, by Nakayama's lemma the fiber $f^{-1}(x,C)$ is nonempty. At any closed point $y$ of this fiber, by the smoothness of $W$, Lemma~\ref{lem:Y-smooth} and the above dimension estimate we have
\[
 g=\dim Y-\dim W\le\dim_y f^{-1}(x,C)
 \le \max_{\ell\ge1}\bigl(\dim M_{C,x,\ell}+\ell-1\bigr)\le g ,
\]
where the upper bound comes from the choice of a quotient at $x$. Thus the pullbacks of $b+1$ local parameters at $(x,C)\in W$ cut out a complete intersection of pure dimension $g$ in $Y$.
\end{proof}

Given $N_0\in J_C$, we tensor the quotient $F\twoheadrightarrow k_x$ by $N_0$ and obtain $F\otimes N_0\twoheadrightarrow k_x\otimes N_0|_x$. In a family, a twist from the base tensors both sides by the same line bundle and hence gives the same point of the relative projectivization. Thus we have an action of $J_W$ on $Y$. The stabilizer of a quotient is a closed subgroup of $\Stab_{J_C}(F)$ and hence is affine. Thus for $g\ge1$ and $r>1$, by Lemma~\ref{lem:Y-smooth} and Propositions~\ref{prop:mult} and~\ref{prop:pure-fibers} we have
\[
  P^f_i H^*(Y) \cup P^f_j H^*(Y) \subseteq P^f_{i+j} H^*(Y).
\]

\subsection{The tautological line bundle and the Gysin map}
Recall that the formula in \S\ref{subsec:overview} for $\ch^\alpha(\mathcal F)$ involves the powers of $\xi=c_1(\mathcal O_Y(1))+j^*\alpha$ pushed forward by $j$. By the K\"unneth formula we have $P^{h_S}_k=H^*(S)\otimes P^h_k$ for $h_S=\id_S\times h$ in \eqref{eq:quot1-diag}. Thus we would like to show that $j_*\xi^k\in P^{h_S}_k$. For $g\ge1$ and $r>1$ we have just proved multiplicativity for $f$. Thus it suffices to prove the following lemma.

\begin{lem}\label{lem:gysin-perv}
For $r > 1$ one has $\xi \in P^f_1 H^2(Y)$ and
\[
  j_* P^f_k H^m(Y) \subseteq P^{h_S}_k H^{m+2}(S \times M).
\]
\end{lem}

\begin{proof}
Let $u\colon X\to T$ be a projective morphism between smooth varieties with $T$ irreducible of dimension $t$. We first describe $P^u_1H^2(X)$ by restriction to the smooth fibers. Let $U\subset T$ be a dense open subset over which $u$ is smooth and $\iota_Z\colon Z=T\setminus U\hookrightarrow T$ the inclusion. We write $\mathcal L_i={}^{p}\mathcal H^{t+i}(\mathsf R u_*\mathbb Q_X)$. For $i>2$ we have $\mathbb H^{2-t-i}(T,\mathcal L_i)=0$. For $i=2$ the summands supported on proper subsets have zero hypercohomology in degree $-t$. For each simple summand $\mathcal L$ with support $T$ we have $\iota_Z^!\mathcal L\in{}^pD^{\ge1}(Z)\subseteq D^{\ge1-\dim Z}(Z)$. Thus by the decomposition theorem we have
\[
  \Gr^{P^u}_{>2} H^2(X) = 0, \qquad
  \Gr^{P^u}_2 H^2(X) = \mathbb{H}^{-t}(T, \mathcal{L}_2) \hookrightarrow H^0(U, \mathsf R ^2 u_*\mathbb{Q}_X),
\]
where the map to $H^0(U, \mathsf R^2u_*\mathbb Q_X)$ is induced by restriction to the fibers.

We apply this to $f$. Over $B^{\mathrm{sm}}$ we have $Y=W\times_B M$ and $f$ is smooth. We fix a smooth curve $C\in B$ and write $a=\chi+g-1$ and $J^a=\Pic^a(C)$. Let $\mathcal P_C$ be the Poincar\'e line bundle on $C\times J^a$ induced by $\mathcal F$. Then $w=c_1(\mathcal P_C|_{\{x\}\times J^a})$ is independent of the choice of $x\in C$. For any divisor class $D\in H^2(S)$, by \eqref{eq:chern-gen} and Riemann--Roch for $C\hookrightarrow S$ we have
\[
 c_1(D)|_{J^a}=(D\cdot\beta)(w+\alpha_M|_{J^a}).
\]
In particular for $D=\beta$ we have $w+\alpha_M|_{J^a}=0$ since $c_1(\beta)=0$ and $\beta^2>0$. On the other hand, the restriction of $\mathcal O_Y(1)$ to $C\times J^a$ is precisely $\mathcal P_C$. Thus
\[
  \xi|_{f^{-1}(x,C)} = w + \alpha_M|_{J^a} = 0 \;\Longrightarrow\; \xi \in P^f_1 H^2(Y).
\]

We next consider the Gysin map. We write $K_f=\mathsf R f_*\mathbb Q_Y$ and $K'=\mathsf R (h_S)_*\mathbb Q_{S\times M}$. Since $\dim Y=\dim(S\times M)-1$, by taking the Verdier dual of the pullback by $j$ we obtain a morphism $\iota_*K_f\to K'[2]$.

Let $n=b+1+k$. Since $\dim W=b+1$ and $\dim(S\times B)=b+2$, the two bounds in Definition~\ref{defn:filtrations} for $P_k$ are $n$ and $n+1$ respectively. The shift by two in $K'[2]$ gives a bound of $n+2$ for $K'$. Thus we only need to consider the term of perverse degree $n+2$. Since $\iota_*$ is perverse exact, $\iota_*{}^p\tau_{\le n}K_f$ belongs to $ {}^p D^{\le n}$. The perverse cohomology sheaves of $K'$ are semisimple, and by taking the external product with $\mathbb Q_S[2]$ we see that the support of each simple summand is of the form $S\times T$. None of these supports is contained in the universal curve $W$. Hence
\begin{align*}
  \Hom\bigl(\iota_* {}^{p}\tau_{\le n} K_f,\; {}^{p}\mathcal{H}^{n+2}(K')[-n]\bigr)
  &= \Hom_{\Perv}\bigl(\iota_* {}^{p}\mathcal{H}^n(K_f),\; {}^{p}\mathcal{H}^{n+2}(K')\bigr) = 0,
\end{align*}
and the morphism from $\iota_*{}^p\tau_{\le n}K_f$ to $K'[2]$ factors through $ {}^p\tau_{\le n-1}(K'[2])=({}^p\tau_{\le b+2+k}K')[2]$. By the definition of the perverse filtration this gives $j_*P_k^f\subseteq P_k^{h_S}$.
\end{proof}

For $r>1$ let us look at the first two terms in \eqref{eq:segre} below. We have
\[
 j_*1=\ch_1(\mathcal F),\qquad
 j_*\xi=\ch_2^\alpha(\mathcal F)+\frac12\ch_1(\mathcal F)^2.
\]
Thus $\ch_2^\alpha(\mathcal F)=j_*\xi-\frac12(j_*1)^2\in P^{h_S}_1$ for $g\ge1$. We do the same calculation for all the Chern characters by taking the logarithm of the Segre series.

\begin{prop}\label{prop:C-in-P}
For all the data of Theorem~\ref{thm:main}, $C_k H^m(M) \subseteq P_k H^m(M)$.
\end{prop}

\begin{proof}
For $g=0$ this follows from $M\simeq B$. We first assume $g\ge1$ and $r>1$. Let $p\colon\mathbb P(V)\to S\times M$ be the projection and $n=\rk V$. We write $z=c_1(\mathcal O_{\mathbb P(V)}(1))+p^*\alpha$ and denote by $a_i,v_i$ the Chern roots of $A,V$ respectively. Since $z|_Y=\xi$, by the description of $Y$ as the zero locus of a regular section in Lemma~\ref{lem:Y-smooth} and the projective bundle formula we have
\[
 j_*\xi^k=p_*\Bigl(z^k\prod_i(z-a_i-\alpha)\Bigr),\qquad
 \sum\nolimits_{m\ge0}(p_*z^{n-1+m})\,t^m=\prod_i(1-(v_i+\alpha)t)^{-1},
\]
and $p_*z^i=0$ for $0\le i<n-1$. Summing over $k\ge0$ gives the Segre series
\begin{equation}\label{eq:segre}
  1 + \sum_{k \ge 0} (j_* \xi^k)\, t^{k+1}
  = \frac{c(A\langle\alpha\rangle;-t)}{c(V\langle\alpha\rangle;-t)}
  = \exp\left( \sum_{s \ge 1} (s - 1)!\, \ch^\alpha_s(\mathcal{F})\, t^s \right).
\end{equation}
By Proposition~\ref{prop:mult} and Lemma~\ref{lem:gysin-perv} we have $j_*\xi^k\in P^{h_S}_k$. We compare the coefficients of $t^s$ after taking the logarithm in \eqref{eq:segre}. For a product of $a\ge1$ terms $j_*\xi^{k_i}$ occurring in this coefficient, we have $\sum_i(k_i+1)=s$. Hence the perverse degree of this product is at most $\sum_i k_i=s-a\le s-1$. Thus by the K\"unneth formula and multiplicativity we have
\[
  \ch^\alpha_s(\mathcal{F}) \in P^{h_S}_{s-1} H^*(S \times M) \quad (s \ge 1)
  \;\Longrightarrow\; c_{s-1}(\gamma) \in P^h_{s-1} H^*(M)
  \;\Longrightarrow\; C_k H^*(M) \subseteq P_k H^*(M).
\]

It remains to consider $r=1$. Here $b=g=1$ and $P_2=H^*(M)$, so by multiplicativity we only need to consider $c_0$ and $c_1$. All $c_0$ classes are pullbacks from $B$ and $c_1(1_S)=0$. The calculation on $J^a$ in the proof of Lemma~\ref{lem:gysin-perv} holds for any $r$, so $c_1(D)|_{J^a}=(D\cdot\beta)(w+\alpha_M|_{J^a})=0$ for every divisor $D$. Applying the restriction criterion in the same proof to $h$ gives $c_1(D)\in P_1$.

Finally we consider $c_1(\pt)$. We choose a point $x$ on a smooth $C\in|L|$ away from the base point of the pencil. Then evaluation at $x$ cuts out the reduced point $[C]\in B$. Since $h$ is smooth over this point, the inclusion $\iota_x\colon M\hookrightarrow S\times M$ is transverse to the universal curve along $\kappa\colon J^a\hookrightarrow M$ and the normal bundle $N_\kappa$ is trivial. By base change and Riemann--Roch we obtain
\[
 \mathsf L \iota_x^*\mathcal F\simeq\kappa_*(\mathcal P_C|_{\{x\}\times J^a}),
 \qquad c_1(\pt)=\kappa_*(w+\kappa^*\alpha_M)=0 .\qedhere
\]
\end{proof}

\section{Hecke modifications along an anticanonical curve}\label{sec:anticanonical}

In the last section we proved $C_\bullet\subseteq P_\bullet$. Thus by the calculation in the introduction it remains to show that $[\Delta_M]\in C_{2g}$. Recall that in \S\ref{subsec:quot-diag} we obtained $[\Delta_M]$ and $(-1)^N[\Delta_M]$ by using $F_2$ and $F_2(-E)$ respectively in the second argument of $\mathsf R\Hom_S(F_1,-)$. In this section we would like to do the same calculation for the modifications of $F_2$ corresponding to quotients of intermediate rank.

\subsection{The Fourier--Mukai transform of the derived restriction}

We assume $r>1$ except in Lemma~\ref{lem:tp}, which holds also for $r=1$. We fix a smooth $E\in|L|$ with origin $0$, denote the inclusion by $i\colon E\hookrightarrow S$ and write $\widehat E=\Pic^0(E)$. Let $\mathcal P$ be the Poincar\'e bundle on $E\times\widehat E$ trivial along $\{0\}\times\widehat E$ and $E\times\{0\}$. The point classes are denoted by $\pt_E$ and $\pt_{\widehat E}$ respectively.

If the Fitting divisor of $F$ meets $E$ in $r$ distinct points, then $F|_E$ is a direct sum of skyscraper sheaves and its Fourier--Mukai transform is a direct sum of line bundles on $\widehat E$. Now let us consider an example where $F$ is supported on $E$ itself. Take $\beta=L$, $q=E^2>1$ and $F=i_*A$ for a line bundle $A$ of degree $\chi$ on $E$. Tensoring $0\to\mathcal O_S(-E)\to\mathcal O_S\to i_*\mathcal O_E\to0$ by $F$ we get
\[
 \mathcal H^{-1}(\mathsf L i^*F)=A(-E),\qquad
 \mathcal H^0(\mathsf L i^*F)=A .
\]
Now if we tensor both line bundles by a line bundle of degree $-\lambda$, their degrees become $\chi-q-\lambda$ and $\chi-\lambda$ respectively. Thus for $\chi-q<\lambda<\chi$ the first one has no $H^0$ and the second one has no $H^1$, even after tensoring by any line bundle of degree zero. Thus $H^1$ of the first term and $H^0$ of the second one both contribute to degree zero of the transform.

In general we write $e=H\cdot E$ and $\rho=e\chi/d$. Notice that $\rho=\chi$ in the above example. We take $L_\lambda\in\Pic^\lambda(E)$ with
\begin{equation}\label{eq:lambda-window}
  \lambda=\lceil\rho\rceil-1,\qquad \rho-q<\lambda<\rho .
\end{equation}
Indeed, by definition we have $0<\rho-\lambda\le1$. Thus we only need to check that $\rho$ is not an integer when $q=1$. In this case the effective cone of $S$ is generated by the $(-1)$-curves \cite[Proposition~3.9]{DJT}. Since $\beta$ is ample and integral, we have
\[
  (\beta-L)\cdot D=\beta\cdot D-1\ge0\quad(D^2=-1,\ D\text{ integral})
  \quad\Longrightarrow\quad \beta-L\text{ is nef}.
\]
Since $L\cdot(\beta-L)=r-1>0$, the nef class $\beta-L$ is numerically nonzero. Hence $H\cdot(\beta-L)>0$ and $0<e<d$. As $\gcd(d,\chi)=1$, we have $\rho\notin\mathbb Z$.

Let $p_E,p_{\widehat E}$ be the projections of $E\times\widehat E$. By Mukai's inversion theorem \cite[Theorem~2.2]{Muk} the following transforms are mutually inverse. In the second column we give their actions on the rank and degree.
\begin{align*}
  \Phi(\mathcal{A}) &:= \mathsf R p_{\widehat{E}*}\bigl(p_E^*(\mathcal{A} \otimes L_\lambda^{-1}) \otimes \mathcal{P}\bigr), &
  \Phi_*(a', n) &= (n - \lambda a',\, -a'), \\
  \Psi(\mathcal{Q}) &:= L_\lambda \otimes \mathsf R p_{E*}\bigl(p_{\widehat{E}}^*\mathcal{Q} \otimes \mathcal{P}^\vee\bigr)[1], &
  \Psi_*(a', n) &= (-n,\, a' - \lambda n).
\end{align*}
By pulling back the identities for the convolutions of the two kernels, we get mutually inverse $T$-linear equivalences $\Phi_T$ and $\Psi_T$ on perfect complexes for any base scheme $T$. We will omit the subscript $T$ when there is no confusion. We recall also that if $Y$ is smooth and projective and $\mathcal A,\mathcal B$ are perfect complexes on $Y\times T$, then $\RHom_Y(\mathcal A,\mathcal B)$ is perfect and commutes with derived base change. This follows from the flatness and properness of the projection $\pi_T$ \cite[Tag~0B91]{Stacks}.

By Riemann--Roch $\mathsf L i^*F$ has rank zero and degree $E\cdot\beta=r$. Thus $\Phi_*(0,r)=(r,0)$. We still need to show that the transform is a vector bundle. On the other hand, in order to make the modification we have to go back to $E$ by applying $\Psi$ to a quotient of this bundle. This explains the second part of the following lemma.

\begin{lem}\label{lem:FM-bundle}
For $\lambda$ as in \eqref{eq:lambda-window}, the transforms $\Phi$ and $\Psi$ satisfy the following.
\begin{enumerate}[(1)]
  \item The transform $\mathcal{V}_M := \Phi_M(\mathsf L i^*\mathcal{F})$ is a vector bundle of rank $r$ and fiber degree zero on $\widehat{E} \times M$. Its Chern character satisfies
  \begin{equation}\label{eq:ch-V}
    \ch(\mathcal{V}_M) e^{\alpha_M}
    = 1 \otimes r + \sum_{m \ge 1} 1 \otimes \Bigl(c_m(L) - (L \cdot \alpha_S + \lambda) c_{m-1}(\pt)\Bigr)
      - \sum_{m \ge 1} \pt_{\widehat{E}} \otimes c_{m-1}(\pt).
  \end{equation}
  \item For every coherent sheaf $\mathcal{Q}$ on $\widehat{E}$, $\Psi(\mathcal{Q})$ is concentrated in degrees $-1, 0$. The sheaf $\mathcal{H}^{-1}\Psi(\mathcal{Q})$ is torsion-free with all nonzero subbundles of slope $\le \lambda$. Every nonzero torsion-free quotient of $\mathcal{H}^0\Psi(\mathcal{Q})$ has slope $\ge \lambda$.
\end{enumerate}
\end{lem}

\begin{proof}
We first prove (1). For $[F]\in M$, by tensoring the exact sequence $0\to\mathcal O_S(-E)\to\mathcal O_S\to i_*\mathcal O_E\to0$ with $F$, we get
\[
  0\to i_*T_F\to F(-E)\to F\to i_*P_F\to 0,\qquad
  T_F=\Tor^S_1(F,\mathcal O_E),\quad P_F=F|_E ,
\]
where $T_F$ is torsion-free by the purity of $F(-E)$. For a nonzero vector bundle $A$ on $E$, we have $\mu_H(i_*A)=\mu_E(A)/e$, where $\mu_E(A)=\deg(A)/\rk(A)$. Thus by the stability of $F$ we have
\[
  \begin{aligned}
    P_F \twoheadrightarrow A &\;\Longrightarrow\; \mu_E(A) \ge \rho > \lambda, \\
    A \hookrightarrow T_F &\;\Longrightarrow\; i_*\bigl(A \otimes \mathcal{O}_E(E)\bigr) \hookrightarrow F \;\Longrightarrow\; \mu_E(A) \le \rho - q < \lambda.
  \end{aligned}
\]
For $y\in\widehat E$ we denote the restriction of $\mathcal P$ to $E\times\{y\}$ by $\mathcal P_y$ and put $\mathcal N_y=L_\lambda^{-1}\otimes\mathcal P_y$. Since $\deg(\mathcal N_y^{-1})=\lambda$, it follows from the above inequalities and Serre duality on $E$ that
\[
 H^1(E,P_F\otimes \mathcal N_y)=H^0(E,T_F\otimes \mathcal N_y)=0
 \qquad (y\in\widehat E),
\]
so that $\mathsf R\Gamma(E,\mathsf L i^*F\otimes\mathcal N_y)$ is concentrated in degree zero even if $E$ occurs with multiplicity in $\Supp F$. By perfection and derived base change \cite[Tags~0B91 and~0BCD]{Stacks}, $\mathcal V_M$ is locally free. Its rank and fiber degree are given by $\Phi_*(0,r)=(r,0)$.

Now we compute the Chern character of $\mathcal V_M$. Since $H^1(S)=0$, the K\"unneth decomposition in \S\ref{subsec:univ} gives
\[
  i^*\ch^\alpha(\mathcal{F}) = 1 \otimes \sum_{m \ge 1} c_{m-1}(\pt) + \pt_E \otimes \sum_{m \ge 0} c_m(L),
\]
where $c_0(L)=r$. Applying the Grothendieck--Riemann--Roch theorem to $p_{\widehat E}$, we obtain \eqref{eq:ch-V} since $\td(E)=1$ and $p_{\widehat E*}(c_1(\mathcal P)^2/2)=-\pt_{\widehat E}$.

For (2), by definition $\Psi(\mathcal Q)$ has cohomology only in degrees $-1$ and $0$. We denote the two cohomology sheaves by $A=\mathcal H^{-1}\Psi(\mathcal Q)$ and $B'=\mathcal H^0\Psi(\mathcal Q)$. Since $\Ext^2_E=0$, we have $\Psi(\mathcal Q)\simeq A[1]\oplus B'$. Now $\mathcal Q$ is locally free at any $y\in\widehat E\setminus\Supp(\mathcal Q_{\mathrm{tors}})$. By taking the derived fiber at such a point we get
\[
 \Phi(A)[1]\oplus\Phi(B')\simeq\mathcal Q
 \quad\Longrightarrow\quad H^0(E,A\otimes \mathcal N_y)=H^1(E,B'\otimes \mathcal N_y)=0 .
\]
If $A$ has a nonzero torsion subsheaf, then $H^0(E,A\otimes\mathcal N_y)\ne0$. The same holds if $A$ has a subbundle of slope $>\lambda$, by Riemann--Roch. This proves the assertion for $A$. On the other hand, since $H^1$ is right exact on $E$, the second vanishing holds with $B'$ replaced by any of its quotients. By Riemann--Roch again, a nonzero torsion-free quotient of $B'$ cannot have slope $<\lambda$.
\end{proof}

\subsection{Hecke modifications and stability}
Now we are ready to define the Hecke modification for an arbitrary $[F_2]\in M$. We denote its Fitting divisor by $C$ and write $\mathcal V_{F_2}=\Phi(\mathsf L i^*F_2)$. Consider an exact sequence on $\widehat E$ of the form
\begin{equation}\label{eq:quot-seq}
  0 \longrightarrow \mathcal{S} \longrightarrow \mathcal{V}_{F_2} \longrightarrow \mathcal{Q} \longrightarrow 0, \qquad
  \rk \mathcal{S} = k, \quad \deg \mathcal{Q} = 0,
\end{equation}
where we allow $\mathcal Q$ to have torsion. We denote $\Psi(\mathcal S)$ and $\Psi(\mathcal Q)$ by $\mathcal R$ and $\mathcal U$ respectively. Applying $\Psi$ to \eqref{eq:quot-seq}, we have a distinguished triangle $\mathcal R\to\mathsf L i^*F_2\to\mathcal U$. We define $K:=\operatorname{Cone}(F_2\to i_*\mathcal U)[-1]$, where the morphism is given by adjunction. Comparing with the restriction triangle $F_2(-E)\to F_2\to i_*\mathsf L i^*F_2$, we get by the octahedral axiom
\begin{equation}\label{eq:octa-tri}
  F_2(-E) \longrightarrow K \longrightarrow i_*\mathcal{R} \longrightarrow F_2(-E)[1].
\end{equation}
For example, let $F_2$ be a line bundle on a smooth curve $C$ with $C\cap E$ consisting of $r$ distinct points $p_1,\ldots,p_r$. Then $\mathcal V_{F_2}$ is a sum of $r$ pairwise nonisomorphic line bundles of degree zero. Since $\deg\mathcal S=0$ and $\mathcal V_{F_2}$ is semistable, $\mathcal S$ is saturated. The summands are stable of the same slope, so $\mathcal S$ is the sum of the line bundles corresponding to a subset $J\subseteq\{1,\ldots,r\}$ of cardinality $k$. Thus $K\simeq F_2(-\sum_{j\notin J}p_j)$ on $C$, as in the introduction.

In this example $K$ is a line bundle on $C$ and $\chi(K)<\chi(F_1)<\chi(K(E))$ for $0<k<r$. Thus by stability and Serre duality we get the two vanishings in the following proposition. For an arbitrary $F_2$ we do not even know a priori that $K$ is a sheaf. We will use the two triangles above and the stability of $F_1$ and $F_2$.

\begin{prop}\label{prop:mod-vanish}
For $0 < k < r$, $K$ is a pure one-dimensional sheaf with $c_1(K) = \beta$, $\chi(K) = \chi - r + k$, and
\[
  \Hom_S(F_1, K) = \Ext^2_S(F_1, K) = 0 \qquad (\forall\, [F_1] \in M).
\]
\end{prop}

\begin{proof}
By Lemma~\ref{lem:FM-bundle}(2) we have $\mathcal H^1(\mathcal R)=0$. Thus $P_{F_2}\to\mathcal H^0\mathcal U$ is surjective. Taking cohomology sheaves in the defining triangle of $K$, we see that $K$ is a sheaf and we have the following exact sequence
\[
  0 \longrightarrow i_*\mathcal{H}^{-1}\mathcal{U} \longrightarrow K \longrightarrow F_2 \longrightarrow i_*\mathcal{H}^0\mathcal{U} \longrightarrow 0.
\]
Since $\mathcal H^{-1}\mathcal U$ is torsion-free by Lemma~\ref{lem:FM-bundle}(2) and $F_2$ is pure, $K$ is also pure of dimension one. By $\Psi_*(r-k,0)=(0,r-k)$ we have
\[
 c_1(K)=\beta,\qquad \chi(F_2(-E))=\chi-r<\chi(K)=\chi-r+k<\chi(F_2).
\]
For any morphisms $F_1\to K$ and $K\to F_1(-E)$ we claim that the compositions
\[
 F_1\longrightarrow K\longrightarrow F_2,\qquad
 F_2(-E)\longrightarrow K\longrightarrow F_1(-E)
\]
are both zero. Indeed, if either composition is nonzero, it is an isomorphism by stability. For the second composition we first tensor by $\mathcal O_S(E)$. Thus $K$ has a direct summand of class $\beta$. As $c_1(K)=\beta$, the complementary summand has at most zero-dimensional support and hence is zero by purity. This contradicts the above inequalities for $\chi(K)$.

It follows that any morphism $F_1\to K$ factors through $i_*\mathcal H^{-1}\mathcal U$. If its image is $i_*A\ne0$, we denote the saturation of $A$ in $\mathcal H^{-1}\mathcal U$ by $\overline A$. By Lemma~\ref{lem:FM-bundle}(2) we have $\mu_E(A)\le\mu_E(\overline A)\le\lambda$.

On the other hand, by \eqref{eq:octa-tri} any morphism $K\to F_1(-E)$ factors through $\coker(F_2(-E)\to K)=i_*\mathcal H^0\mathcal R$. If its image is $i_*A\ne0$, then $A$ is a torsion-free quotient of $\mathcal H^0\mathcal R$ by the purity of $F_1(-E)$. Hence $\mu_E(A)\ge\lambda$ by the same lemma.

In the first case $i_*A$ is a quotient of $F_1$ and in the second case $i_*(A\otimes\mathcal O_E(E))$ is a subsheaf of $F_1$. Thus by the stability of $F_1$ and \eqref{eq:lambda-window} we obtain respectively
\[
  \mu\le\frac{\mu_E(A)}e\le\frac\lambda e<\mu,\qquad
  \mu\ge\frac{\mu_E(A)+q}e\ge\frac{\lambda+q}e>\mu ,
\]
both of which are impossible. We have proved $\Hom_S(F_1,K)=\Hom_S(K,F_1(-E))=0$. Since $\mathcal O_S(-E)\simeq\omega_S$, the vanishing of $\Ext^2_S(F_1,K)$ follows from Serre duality.
\end{proof}

\subsection{The diagonal before and after Hecke modification}
By Proposition~\ref{prop:mod-vanish}, for $0<k<r$ we have
\[
 \dim\Ext^1_S(F_1,K)=-\chi(F_1,K)=\beta^2=N-1 .
\]
Thus if we let $F_1,F_2$ and the quotient vary, we expect to get a vector bundle of rank $N-1$. In particular its $N$th Chern class should be zero. Let us start with $k=r$. In this case $K=F_2$ and $\Hom_S(F_1,F_2)$ is nonzero precisely along the diagonal.

We first check that the twist in $\mathcal E_{12}$ does not change its $N$th Chern class. For a virtual class $\mathcal W_0$ of rank $n$, we have by the splitting principle
\begin{equation}\label{eq:cu-shift}
  c\bigl(\mathcal W_0\langle v\rangle;u\bigr)=(1+uv)^n\,c\bigl(\mathcal W_0;u/(1+uv)\bigr),
\end{equation}
where the notation is as in \S\ref{subsec:univ}. In particular, if $n\ge0$, the coefficient of $u^{n+1}$ on the right-hand side is $c_{n+1}(\mathcal W_0)$, independent of $v$. We recall that $\mathcal E_{12}=(-\RHom_S(\mathcal F_1,\mathcal F_2))\langle\alpha_2-\alpha_1\rangle$.

\begin{lem}\label{lem:tp}
On $M \times M$, $\mathcal{E}_{12}$ has rank $N - 1$ and satisfies
\[
  c_N(\mathcal{E}_{12}) = [\Delta_M], \qquad c_m(\mathcal{E}_{12}) \in C_m H^{2m}(M \times M) \quad (\forall\, m \ge 0).
\]
\end{lem}

\begin{proof}
Following Beauville \cite{Bea}, we represent $\RHom_S(\mathcal F_1,\mathcal F_2)$ by a bounded complex of vector bundles on $M^2$. By \S\ref{subsec:univ} we have cohomology only in degrees $0,1$ on each derived fiber. Thus taking locally free cokernels on the left and kernels on the right successively, we get
\[
 \mathcal A^0\xrightarrow{\delta}\mathcal A^1,\qquad
 \rk\mathcal A^1-\rk\mathcal A^0=-\chi(F_1,F_2)=\beta^2=N-1.
\]
At $(F_1,F_2)$ the kernel of $\delta$ is $\Hom_S(F_1,F_2)$. By stability this is zero off the diagonal and at $(F,F)$ it is $\mathbb C\id_F$. Thus the degeneracy locus of $\delta$ is set-theoretically the diagonal.

We check the multiplicity at $(F,F)$. Splitting off an invertible block of $\delta$, we obtain a column of $N$ functions. Its differential is the derivative of $\delta$ evaluated on $\id_F$ modulo $\im\delta_{(F,F)}$. For two first-order deformations of $F$ with classes $\xi,\zeta$, it gives the obstruction to lifting $\id_F$ to a morphism between the extensions. This is the difference of the extension classes. Hence up to sign the differential is
\[
  \Ext^1_S(F,F)^{\oplus 2}\longrightarrow\coker\delta_{(F,F)}=\Ext^1_S(F,F),
  \qquad(\xi,\zeta)\longmapsto\zeta-\xi .
\]
Since this map is surjective, the degeneracy locus is the reduced diagonal with multiplicity one. By the Thom--Porteous formula \cite[Theorem~14.4]{Ful} and \eqref{eq:cu-shift} we get $c_N(\mathcal E_{12})=[\Delta_M]$.

For the second assertion, by the Grothendieck--Riemann--Roch theorem and the cancellation of the two factors $e^{-\alpha_S}$ and $e^{\alpha_S}$ we have
\[
  \ch(\mathcal{E}_{12}) = -\int_S \ch^\alpha(\mathcal{F}_1)^\vee \ch^\alpha(\mathcal{F}_2) \td(S),
\]
where $(-)^\vee$ is multiplication by $(-1)^j$ in codimension $j$. A term of $\ch_m(\mathcal E_{12})$ coming from $\ch_l^\alpha(\mathcal F_1)$, $\ch_{l'}^\alpha(\mathcal F_2)$ and $\td_t(S)$ satisfies $l+l'+t=m+2$ and $l,l'\ge1$. By the K\"unneth decomposition in \S\ref{subsec:univ} it belongs to $C_{l-1}\otimes C_{l'-1}\subseteq C_{m-t}\subseteq C_m$. It follows from Newton's identities that $c_m(\mathcal E_{12})\in C_m$.
\end{proof}

If $r=1$, the preceding lemma already gives $[\Delta_M]\in C_{2g}$ since $N=2g$. Now assume $r>1$. We would like to use the vanishing for $0<k<r$ to lower the bound $N$ by $r-1$. For this purpose we carry out the modification in families. Recall that $\mathcal V_i=(\id_{\widehat E}\times p_i)^*\mathcal V_M$ for $i=1,2$. For $0\le k\le r$ we consider the relative Quot scheme
\[
 \pi_k\colon T=Q_k(\mathcal V_2):=\Quot_{\widehat E\times M^2/M^2}(\mathcal V_2,r-k,0)
 \longrightarrow M^2
\]
with universal exact sequence $0\to\mathcal S_k\to\mathcal V_2\to\mathcal Q_k\to0$ on $\widehat E\times T$. Since $\mathcal S_k$ is flat over $T$ and locally free on each fiber, it is locally free \cite[Tag~00MH]{Stacks}. Thus $\mathcal Q_k$ is perfect. As in the construction of $K$, we use the adjoint morphism to define the following complexes, omitting derived pullbacks from the notation.
\[
  \mathcal{F}'_k := \operatorname{Cone}\bigl(\mathcal{F}_2 \longrightarrow i_*\Psi_T(\mathcal{Q}_k)\bigr)[-1], \qquad
  \mathcal{C}_k := \RHom_S(\mathcal{F}_1, \mathcal{F}'_k).
\]
Here $T$ may be singular. Since $E\times T$ is a Cartier divisor with the same property after any base change on $T$, its inclusion preserves perfect complexes under direct image and the base change squares are Tor independent. For the proper flat projections we use \cite[Tag~0B91]{Stacks}. Thus $\mathcal F'_k,\mathcal C_k$ are perfect and their formation commutes with derived base change. At a geometric point $x\in T$ we get
\[
 \mathsf L x^*\mathcal C_k\simeq \mathsf R \Hom_S(F_1,K_x)
\]
where $K_x$ is the Hecke modification of \eqref{eq:octa-tri}. On the other hand, by adjunction and the $T$-linear equivalence between perfect complexes on $E\times T$ and $\widehat E\times T$, we have
\[
 \RHom_S(\mathcal F_1,i_*\Psi_T(\mathcal Q_k))
 \simeq\RHom_E(\mathsf L i^*\mathcal F_1,\Psi_T(\mathcal Q_k))
 \simeq\RHom_{\widehat E}(\mathcal V_1,\mathcal Q_k),
\]
as can be seen by testing against any perfect complex on $T$. Thus in $K^0(T)$ the defining triangle of $\mathcal F'_k$ gives
\begin{equation}\label{eq:K0-quot}
  -[\mathcal{C}_k] = -\pi_k^*\bigl[\RHom_S(\mathcal{F}_1, \mathcal{F}_2)\bigr] + \bigl[\RHom_{\widehat{E}}(\mathcal{V}_1, \mathcal{Q}_k)\bigr].
\end{equation}
By Riemann--Roch the last term has rank zero. We put $\mathcal{T}_k := \RHom_{\widehat{E}}(\mathcal{V}_1, \mathcal{Q}_k)\langle \pi_k^*(\alpha_2 - \alpha_1) \rangle$. Thus the modification does not change the rank of the virtual class. We have the following formula for its $N$th Chern class.

\begin{prop}\label{prop:quot-cN}
Identifying $Q_0(\mathcal{V}_2)$ and $Q_r(\mathcal{V}_2)$ with $M \times M$, one has on $Q_k(\mathcal{V}_2)$
\[
  c_N\bigl(\pi_k^* \mathcal{E}_{12} + \mathcal{T}_k\bigr) =
  \begin{cases}
    (-1)^N [\Delta_M], & k = 0, \\
    0, & 0 < k < r, \\
    [\Delta_M], & k = r.
  \end{cases}
\]
\end{prop}

\begin{proof}
By \eqref{eq:K0-quot} and \eqref{eq:cu-shift} the left-hand side is $c_N(-\mathcal C_k)$, independent of the twist. Suppose first that $0<k<r$. By Proposition~\ref{prop:mod-vanish} the derived fiber of $\mathcal C_k$ at every geometric point is concentrated in degree one. Thus $\mathcal C_k[1]$ is a vector bundle of rank $N-1$ even when $T$ is nonreduced \cite[Tag~0BCD]{Stacks}. In particular $c_N(-\mathcal C_k)=0$.

It remains to consider $k=0$ and $k=r$. On each fiber $\mathcal Q_r$ has rank and degree zero, and $\mathcal S_0$ is torsion-free of rank zero. Thus both vanish on every fiber and hence in families by Nakayama's lemma. It follows that $Q_0(\mathcal V_2)$ and $Q_r(\mathcal V_2)$ are both isomorphic to $M\times M$. For $k=r$ we get the assertion of Lemma~\ref{lem:tp}. For $k=0$ we have $\mathcal Q_0=\mathcal V_2$. By the restriction triangle along $E$ and relative Serre duality we have
\[
  \mathcal{C}_0 \simeq \RHom_S\bigl(\mathcal{F}_1, \mathcal{F}_2(-E)\bigr) \simeq \RHom_S(\mathcal{F}_2, \mathcal{F}_1)^\vee[-2].
\]
We denote by $\mathcal E_{21}$ the pullback of $\mathcal E_{12}$ under the interchange of the two factors of $M\times M$. Since the shift is even and taking the dual changes the sign of the twist, we get $c_N(\mathcal E_{21}^\vee)=(-1)^N[\Delta_M]$ by Lemma~\ref{lem:tp}.
\end{proof}

\section{A formula for Quot schemes on an elliptic curve}\label{sec:elliptic-quot}

The equalities in Proposition~\ref{prop:quot-cN} are on different spaces $Q_k(\mathcal V_2)$. In order to add these equalities we would like to push them down to $M^2$ without changing the cohomological degree. For example, if $\mathcal V_{F_2}$ is a direct sum of pairwise nonisomorphic line bundles of degree zero, we just sum over the $\binom rk$ choices of the kernel. On the other hand, if two summands are isomorphic to the same line bundle $\mathcal L$, already for $k=1$ we have a $\mathbb P^1$ of kernels given by the inclusions $\mathcal L\hookrightarrow\mathcal L^{\oplus 2}$.

\subsection{Pushforward over the stack of bundles}
In this section we fix the elliptic curve $\widehat E$ and let the two bundles in \eqref{eq:K0-quot} vary independently. We allow any rank $r\ge1$. We put $\mathfrak B=\Bun_{r,0}(\widehat E)^2$ and take the rational cohomology of the associated analytic stacks. Let $T$ be a smooth variety of finite type and let $f\colon T\to\mathfrak B$ be given by two bundles $\mathcal V,\mathcal W$ of rank $r$ and fiber degree zero on $\widehat E\times T$. We use the same notation for the universal bundles. For $0\le k\le r$ we have a Cartesian diagram
\begin{equation}\label{eq:univ-quot-sq}
  \begin{CD}
    Q_k(\mathcal{V}) @>{g}>> \mathfrak{Q}_k \\
    @V{\pi_k}VV @VV{q_k}V \\
    T @>{f}>> \mathfrak{B},
  \end{CD}
  \qquad Q_k(\mathcal{V}) := \Quot_{\widehat{E} \times T / T}(\mathcal{V}, r - k, 0),
\end{equation}
where $\mathfrak Q_k$ is the relative Quot scheme of the first universal bundle. In the universal sequence $0\to\mathcal S_k\to\mathcal V\to\mathcal Q_k\to0$ on $\widehat E\times\mathfrak Q_k$, $\mathcal S_k$ is locally free since it is flat over $\mathfrak Q_k$ and torsion-free on each fiber. But $\mathcal Q_k$ may have torsion as in Example~\ref{ex:torsion}.

For example, take $\mathcal V=\mathcal O_{\widehat E}^r$. Given a quotient $p$ with kernel $S_p$ and target $Q_p$, choose $r-k$ generically independent columns. Then $\mathcal O_{\widehat E}^{r-k}\hookrightarrow Q_p$ is an isomorphism since the cokernel has length $\deg Q_p=0$. In a family the same columns give a basis near $p$ by flatness, Nakayama's lemma and properness of $\widehat E$. Thus the entries of the matrix come from the base. Denoting by $\Gr(k,r)$ the Grassmannian of $k$-dimensional subspaces of $\mathbb C^r$, we get
\[
 Q_k(\mathcal O_{\widehat E}^r)\simeq\Gr(k,r),\qquad
 \dim\Hom(S_p,Q_p)=\dim\Ext^1(S_p,Q_p)=k(r-k),
\]
where the $k$-plane corresponding to $p$ is the kernel of the matrix. Thus the tangent space to the fiber at $p$ has dimension $k(r-k)$. On the other hand, the relative tangent complex of $q_k$ has virtual rank zero.

Using the trace of Lemma~\ref{lem:framed-trace}, we define
\begin{equation}\label{eq:Bk-def}
  \mathcal{B}_k := (q_k)_* c\bigl(\RHom_{\widehat{E}}(\mathcal{W}, \mathcal{Q}_k)\bigr), \qquad
  \mathcal{B} := \sum_{k=0}^r (-1)^k (r - k) \mathcal{B}_k,
\end{equation}
and we write $\mathcal{B}_k(\mathcal{V},\mathcal{W}):=f^*\mathcal B_k$. Since $q_0$ and $q_r$ are isomorphisms, we have
\[
 \mathcal B_0=c(\RHom_{\widehat E}(\mathcal W,\mathcal V)),\qquad \mathcal B_r=1.
\]

For $0<k<r$ we have seen in the example of $\mathcal O_{\widehat E}^r$ that a fiber of $q_k$ may have positive dimension. To get a map preserving the cohomological degree we take the trace for $q_k$ over $\mathfrak B$ and then pull it back to $T$. This is the content of the following lemma.

\begin{lem}\label{lem:framed-trace}
\textup{(1)} For $0\le k\le r$, the restriction of $q_k$ over each open substack of finite type in $\mathfrak B$ is representable and projective between smooth stacks of equal dimension. Its relative tangent complex on a framed presentation is equivariantly isomorphic to $\RHom_{\widehat E}(\mathcal S_k,\mathcal Q_k)$.
  \par\smallskip\textup{(2)} Let $a_s\in H^{2(m-s)}(T)$, $0\le s\le m$. For the classes in \eqref{eq:Bk-def} we have
  \begin{equation}\label{eq:trace-transfer}
  \begin{split}
    \sum_{s=0}^m \pi_k^* a_s\, c_s\bigl(\RHom_{\widehat{E}}(\mathcal{W}, \mathcal{Q}_k)\bigr) &= 0 \quad \text{in } H^{2m}\bigl(Q_k(\mathcal{V})\bigr) \\
    \Longrightarrow\qquad \sum_{s=0}^m a_s\, \bigl\{\mathcal{B}_k(\mathcal{V}, \mathcal{W})\bigr\}_s &= 0 \quad \text{in } H^{2m}(T).
  \end{split}
  \end{equation}

\end{lem}

\begin{proof}
We first prove (1). Fix $p_0\in\widehat E$. Over an atlas of finite type for our open substack we have a projective relative Quot scheme. Thus by boundedness we can take $n\gg0$ such that $\mathcal V,\mathcal W,\mathcal S_k,\mathcal Q_k$ twisted by $np_0$ are generated by global sections with vanishing $H^1$ on each fiber.

Let $p$ be the projection from the product with $\widehat E$. Notice that from $p_*(\mathcal S_k(np_0))\subset p_*(\mathcal V(np_0))$ we can recover $\mathcal S_k\subset\mathcal V$ by evaluation. This works after any base change. Hence the map to the relative Grassmannian is a monomorphism and by properness a closed embedding \cite[Tag~04XV]{Stacks}. Descending the embedding gives the representability and projectivity.

By Riemann--Roch $h^0(\mathcal V(np_0))=h^0(\mathcal W(np_0))=rn$ on each fiber. Choosing bases we can write the open substack as $[Y/\Gamma]$ with
\[
 \mathcal P_0=\mathcal O_{\widehat E}(-np_0)^{\oplus rn},\qquad
 \Gamma=\GL_{rn}^2,\qquad
 Y\subset\Quot_{\widehat E}(\mathcal P_0,r,0)^2,
\]
where $Y$ is the open subset of pairs of quotients defining a point of our open substack and inducing isomorphisms on sections after twisting by $np_0$.

Now a quotient of $\mathcal V$ gives a quotient of $\mathcal P_0$. On $\Quot_{\widehat E}(\mathcal P_0,r-k,0)$ let $\mathcal Q'$ be the universal quotient with kernel $\mathcal R'$. We only need the open set $U'$ where $H^1(\mathcal Q'(np_0))=0$. Let $\mathcal K'=\ker(\mathcal P_0\to\mathcal V)$. By the exact sequences for $\mathcal K',\mathcal R'$ and the vanishing of $\Ext^2$ on $\widehat E$ we have on each fiber
\[
 \Ext^1_{\widehat E}(\mathcal K',\mathcal V)
 =\Ext^1_{\widehat E}(\mathcal R',\mathcal Q')
 =\Ext^1_{\widehat E}(\mathcal K',\mathcal Q')=0 ,
\]
and similarly for $\mathcal W$. By base change the relative Hom sheaves are locally free. In particular $Y$ and $U'$ are smooth by \cite[Propositions~2.2.7--2.2.8]{HL}.

Conversely $\mathcal P_0\to\mathcal Q'$ comes from a quotient of $\mathcal V$ if and only if $\mathcal K'\to\mathcal P_0\to\mathcal Q'$ is zero. Thus $Z=Y\times_{\mathfrak B}\mathfrak Q_k$ is the zero scheme of this section of the vector bundle $\RHom_{\widehat E}(\mathcal K',\mathcal Q')$ on $Y\times U'$. At a point of $Z$ we have the commutative diagram
\[
  \begin{CD}
    0 @>>> \mathcal{K}' @>>> \mathcal{P}_0 @>>> \mathcal{V} @>>> 0 \\
    @. @VVV @| @VV{p}V @. \\
    0 @>>> \mathcal{R} @>>> \mathcal{P}_0 @>>> \mathcal{Q} @>>> 0,
  \end{CD}
  \qquad \mathcal{R}/\mathcal{K}' = \mathcal{S}_k,
\]
where we omit the primes in the second row. Varying $\mathcal P_0\to\mathcal V$ and $\mathcal P_0\to\mathcal Q$ we get, up to sign, the differential
\[
 \Hom(\mathcal K',\mathcal V)\oplus\Hom(\mathcal R,\mathcal Q)
 \longrightarrow\Hom(\mathcal K',\mathcal Q),\qquad
 (\xi,\zeta)\longmapsto p\xi-\zeta|_{\mathcal K'} .
\]
The summand for $\mathcal W$ maps to zero. In fact we only need to vary $\mathcal P_0\to\mathcal V$. Since $\Ext^1(\mathcal P_0,\mathcal S_k)=\Ext^2(\mathcal V,\mathcal S_k)=0$, from the first row we get $\Ext^1(\mathcal K',\mathcal S_k)=0$. Thus any map $\mathcal K'\to\mathcal Q$ lifts to $\mathcal V$ and $Z$ is smooth.

For the projection $q\colon Z\to Y$ we fix the first row. By the normal triangle the vertical part of the differential gives $\mathbf T_{Z/Y}=\operatorname{fib}(T_Z\to q^*T_Y)$ in degrees $0,1$. Applying $\RHom_{\widehat E}(-,\mathcal Q)$ to $0\to\mathcal K'\to\mathcal R\to\mathcal S_k\to0$ we get the $\Gamma$-equivariant isomorphisms
\begin{equation}\label{eq:rel-tan}
 \mathbf T_{Z/Y}\simeq\bigl[\RHom_{\widehat E}(\mathcal R,\mathcal Q)\to\RHom_{\widehat E}(\mathcal K',\mathcal Q)\bigr]\simeq\RHom_{\widehat E}(\mathcal S_k,\mathcal Q),
\end{equation}
where the two vector bundles in the bracket have the same rank $rn^2(r-k)$ by Riemann--Roch. Thus $\dim Z=\dim Y$, proving (1).

To prove (2) let us first consider a proper morphism $q\colon Z\to Y$ between two smooth varieties of the same pure dimension $a_0$. Dualizing the unit morphism and shifting by $-2a_0$ we get $\operatorname{tr}_q\colon\mathsf R q_*\mathbb Q_Z\to\mathbb Q_Y$. For any $f'\colon T'\to Y$ let $\pi'\colon Z'\to T'$ and $g'\colon Z'\to Z$ be the two projections from $Z'=T'\times_Y Z$. By proper base change \cite[Tag~09V6]{Stacks} we have
\[
 \mathsf R \pi'_*\mathbb Q_{Z'}\xrightarrow{\sim}(f')^*\mathsf R q_*\mathbb Q_Z
 \xrightarrow{(f')^*\operatorname{tr}_q}\mathbb Q_{T'} ,
\]
which gives us $\tau\colon H^*(Z')\to H^*(T')$ even when $Z'$ is singular. For $z\in H^m(Z)$ the corresponding morphism $\mathbb Q_Y\to\mathsf R q_*\mathbb Q_Z[m]$ pulls back to $(g')^*z$ under the above identification. Precomposing with $a\in H^*(T')$ and taking the trace we get
\begin{equation}\label{eq:trace-proj}
  \tau\bigl((\pi')^* a \cup (g')^* z\bigr) = a \cup (f')^*(q_* z).
\end{equation}
Suppose furthermore that $f'$ is smooth of pure relative dimension. Then $Z'$ and $T'$ are smooth of the same dimension. By adjunction and the complex orientations we have
\[
 \Hom_{D(T')}(\mathsf R \pi'_*\mathbb Q_{Z'},\mathbb Q_{T'})
 \simeq H^0(Z',\pi'^!\mathbb Q_{T'})\simeq H^0(Z',\mathbb Q).
\]
Hence to see that $(f')^*\operatorname{tr}_q=\operatorname{tr}_{\pi'}$ we just need to check it locally on $T'$. In local analytic coordinates $f'$ is a projection and both sides are $\operatorname{tr}_q\boxtimes\id$. By Poincar\'e duality the trace gives the pushforward in Borel--Moore homology and is compatible with the cycle class map \cite[\S2.8]{EG}.

Now we come back to \eqref{eq:univ-quot-sq}. Since $T$ is of finite type, by boundedness $f$ factors through some $[Y/\Gamma]$ as in (1). Let $\widetilde T=T\times_{[Y/\Gamma]}Y$. For $c>m$ let $\mathbb E^\circ$ be the product of two spaces of full rank $(rn+c-1)\times rn$ matrices. The action of $\Gamma$ on $\mathbb E^\circ$ is free and $\mathbb E^\circ$ is $(2c-2)$-connected since the complement has complex codimension $c$. Taking the mixed quotients as in \cite{EG} we have
\[
  \begin{CD}
    Z' := Q_k(\mathcal{V}) \times_T T' @>{g'}>> Z_\Gamma := (Z \times \mathbb{E}^\circ)/\Gamma \\
    @V{\pi'}VV @VV{q_\Gamma}V \\
    T' := (\widetilde{T} \times \mathbb{E}^\circ)/\Gamma @>{f'}>> Y_\Gamma := (Y \times \mathbb{E}^\circ)/\Gamma,
  \end{CD}
\qquad H^{2m}(T) \xrightarrow{\;\sim\;} H^{2m}(T').
\]
In fact $T',Y_\Gamma,Z_\Gamma$ are bundles over $T,[Y/\Gamma],[Z/\Gamma]$ respectively with fiber $\mathbb E^\circ$. Since $2c-2\ge2m$, by the Leray spectral sequence all three pullbacks are isomorphisms up to degree $2m$. In these degrees we can define $(q_k)_*$ by $(q_\Gamma)_*$.

If we have two choices, we take the fiber product of the mixed quotients over the common open substack. Both projections are smooth with fiber the space $\mathbb E^\circ$ for the other choice. Again we have isomorphisms up to degree $2m$, also after pulling back the Quot scheme. By smooth base change the two traces agree on this fiber product. This proves the independence of the choices and the compatibility with restriction.

Since $\mathcal Q_k$ is flat over the Quot space, $[\mathcal S_k\to\mathcal V]$ remains a resolution after pullback. By derived base change \cite[Tag~0B91]{Stacks} the Chern classes of $\RHom_{\widehat E}(\mathcal W,\mathcal Q_k)$ on $Z'$ come from $Z_\Gamma$. Thus pulling back the first equality of \eqref{eq:trace-transfer} to $Z'$ and applying \eqref{eq:trace-proj} we get the second equality on $T'$. By the above isomorphism we get the same equality on $T$.

Finally let $\mathfrak B_l$ be the open substack where both bundles twisted by $lp_0$ are generated by global sections with vanishing $H^1$. Choosing bases as above we see that each $\mathfrak B_l$ is of finite type. By the divisor sequence at $p_0$ these form an increasing open cover of $\mathfrak B$. Each singular simplex of a simplicial atlas lies over some $\mathfrak B_l$ by compactness. Thus the chain complex is the filtered union of those for $\mathfrak B_l$. Taking homology and then the rational dual we have $H^a(\mathfrak B)=\varprojlim_l H^a(\mathfrak B_l)$ for each $a$. Thus we obtain the classes in \eqref{eq:Bk-def} degree by degree.
\end{proof}

\subsection{Torus localization on symmetric products}
Now we would like to calculate the sum $\mathcal B$ in \eqref{eq:Bk-def}. Recall from \S\ref{subsec:quot-diag} that in order to get the bound $2g$ we need at least $r-1$ factors of the form $B_j$ in each monomial of this sum modulo $\mathcal J_{\mathrm{odd}}$. Let us see how to count these factors.

For $\mathcal U=\mathcal V$ or $\mathcal W$ and $\widehat e\in\widehat E$ we write $A_j(\mathcal U)=\ch_j(\mathcal U|_{\{\widehat e\}\times\mathfrak B})$ and $B_j(\mathcal U)=\pi_*\ch_{j+1}(\mathcal U)$ for the projection $\pi\colon\widehat E\times\mathfrak B\to\mathfrak B$. Here $j$ is the codimension of $B_j$, whereas $k$ in $\mathcal B_k$ is the rank of the kernel in \eqref{eq:Bk-def}. As in \S\ref{subsec:quot-diag} we let $\mathcal I$ be the ideal generated by the $B_j(\mathcal V),B_j(\mathcal W)$, $1\le j<r$, in $H^*(\mathfrak B)/\mathcal J_{\mathrm{odd}}$.

For example, let $r=2$ and take $\mathcal V=\mathcal L_1\oplus\mathcal L_2$ with $\deg\mathcal L_1=m$ and $\deg\mathcal L_2=-m$. Let $x_1,x_2$ be the equivariant first Chern classes of the two characters by which the torus acts on the summands. Then $A_1(\mathcal V)=x_1+x_2$ and $B_1(\mathcal V)=m(x_1-x_2)$. Thus each factor $B_1(\mathcal V)$ contributes one to the degree in $m$. In general we have the following lemma.

\begin{lem}\label{lem:split-criterion}
Let $\mathbb T=(\mathbb G_m)^{2r}$ and denote the coordinate characters by $\chi_i,\psi_j$. Let $x_i=c_1(\chi_i)$ and $y_j=c_1(\psi_j)$. We write $\mathbf x=(x_1,\ldots,x_r)$ and similarly for $\mathbf y$. We consider the following two bundles with $\mathbb T$-action
\begin{equation}\label{eq:split-bundles}
  \mathcal{V} = \bigoplus_{i=1}^r \mathcal{L}_i \otimes \chi_i, \qquad
  \mathcal{W} = \bigoplus_{j=1}^r \mathcal{M}_j \otimes \psi_j, \qquad
\sum_i m_i=\sum_j n_j=0,
\end{equation}
where $m_i=\deg\mathcal L_i$ and $n_j=\deg\mathcal M_j$. We put $\mathbf m=(m_1,\ldots,m_r)$ and $\mathbf n=(n_1,\ldots,n_r)$. A homogeneous class modulo $\mathcal J_{\mathrm{odd}}$ is in $\mathcal I^p$ if and only if its restriction to \eqref{eq:split-bundles}, considered as a polynomial on $\sum_i m_i=\sum_j n_j=0$, has no terms of total degree less than $p$ in $\mathbf m,\mathbf n$.
\end{lem}

\begin{proof}
First of all the space of Dolbeault operators is contractible. Thus each stack of bundles has the homotopy type of the classifying space of the corresponding gauge group \cite[Appendix~A.6]{TW}. By Atiyah--Bott \cite[Proposition~2.20]{AB} and Newton's identities the rational cohomology is generated by $\int_{\widehat E}\delta\,\ch_j(\mathcal U)$ for $\delta\in H^*(\widehat E)$ and $1\le j\le r$. Modulo $\mathcal J_{\mathrm{odd}}$ we only need $A_1,\ldots,A_r,B_1,\ldots,B_{r-1}$ for each bundle. Now for the bundles in \eqref{eq:split-bundles} we have
\begin{align*}
 j!\,A_j(\mathcal V)&=\sum_i x_i^j,& j!\,B_j(\mathcal V)&=\sum_i m_i x_i^j,\\
 j!\,A_j(\mathcal W)&=\sum_i y_i^j,& j!\,B_j(\mathcal W)&=\sum_i n_i y_i^j .
\end{align*}
Notice that if we add $\sum_i m_i=0$ to the $r-1$ equalities for $j!\,B_j(\mathcal V)$, the coefficient matrix is exactly the Vandermonde matrix $(x_i^j)_{0\le j<r}$. Thus over $K=\mathbb Q(\mathbf x,\mathbf y)$ we can use $B_1(\mathcal V),\ldots,B_{r-1}(\mathcal V)$ as linear coordinates on $\sum_i m_i=0$. The same holds for $\mathcal W$. Since the $2r$ power sums of orders $1,\ldots,r$ are algebraically independent we get an injection
\[
 \mathbb Q[A_1,\ldots,A_r,B_1,\ldots,B_{r-1}]^{\otimes2}
 \hookrightarrow K[\mathbf m,\mathbf n]/\Bigl(\sum_i m_i,\sum_i n_i\Bigr),
\]
under which the total degree in the $B_j$'s is exactly the total degree in $\mathbf m,\mathbf n$. Since the integral points are Zariski dense in the product of the two hyperplanes, the lemma follows.
\end{proof}

Let us first do the calculation when all the line bundles in \eqref{eq:split-bundles} have degree zero and the $\mathcal L_i$ are pairwise nonisomorphic. As in \S\ref{sec:anticanonical} we just choose $k$ summands of $\mathcal V$ for the kernel. Since $\mathsf R\Hom_{\widehat E}(\mathcal S_k,\mathcal Q_k)=0$, $q_k$ is \'etale at these points by \eqref{eq:rel-tan}. Notice that $H^0$ and $H^1$ of $\mathcal M_j^\vee\otimes\mathcal L_i$ have the same dimension and $\mathbb T$ acts on both by $\chi_i\psi_j^{-1}$. Thus $c(\RHom_{\widehat E}(\mathcal W,\mathcal Q_k))=1$. Summing over the choices of the kernel we get
\[
 \mathcal B_k|_{\mathbb T}=\binom rk,\qquad
 \mathcal D(T)|_{\mathbb T}=\sum_{k=0}^r(-1)^k\binom rk(1+T)^{r-k}=T^r .
\]
When $r>1$ the coefficient of $T$ is zero. Since all the $B_j$'s vanish, this only gives us $\mathcal B\in\mathcal I$ modulo $\mathcal J_{\mathrm{odd}}$. For $r\ge3$ we need $\mathcal B\in\mathcal I^{r-1}$. This is why we have to vary the degrees of the line bundles even though both $\mathcal V$ and $\mathcal W$ have degree zero.

Now suppose that the $m_i$ are arbitrary with $\sum_i m_i=0$. For $k=1$ a kernel fixed by the torus is of the form $\mathcal K_i=\mathcal L_i(-Z_i)\otimes\chi_i$ for an effective divisor $Z_i$ on $\widehat E$. As $\deg\mathcal K_i=0$, we have $\deg Z_i=m_i$. For $k>1$, if the kernel is $\bigoplus_{i\in J}\mathcal K_i$, we only have $\sum_{i\in J}(\deg Z_i-m_i)=0$. Thus if we associate $w^{\deg Z_i-m_i}$ to each summand, we just need to take the constant term in $w$ after multiplying, i.e.\ the residue with respect to $dw/w$.

Over $K=\mathbb Q(\mathbf x,\mathbf y)$ we use the following notation
\begin{align*}
  P(z) &:= \prod_{j=1}^r (x_j - z), &
  Q(z) &:= \prod_{j=1}^r (1 + z - y_j), \\
  \Lambda(z) &:= \prod_{j=1}^r (x_j - z)^{-m_j} (1 + z - y_j)^{n_j}, &
  C_* &:= c\bigl(\RHom_{\widehat{E}}(\mathcal{W}, \mathcal{V})\bigr) = \prod_{i,j=1}^r (1 + x_i - y_j)^{m_i - n_j},
\end{align*}
where the last equality follows from Riemann--Roch on $\widehat E$. Since $x_1,\ldots,x_r$ are simple roots of $P$, for each $i$ we have a unique power series $z_i(w)\in K[[w]]$ satisfying
\begin{equation}\label{eq:root-lift}
  P(z) = w\, Q(z), \qquad z_i(0) = x_i \quad (1 \le i \le r).
\end{equation}
Denote by $e_k$ the $k$th elementary symmetric polynomial. We will see that the contribution from the $i$th summand is given by the Laurent series $\Lambda(z_i(w))$. Summing over the choices of $k$ summands gives the following formula.

\begin{prop}\label{prop:Bk-loc}
For the two bundles in \eqref{eq:split-bundles} and $0\le k\le r$ we have
\begin{equation}\label{eq:Bk-sym}
  \mathcal{B}_k(\mathcal{V}, \mathcal{W}) = C_* \Res\nolimits_{w=0}\, e_k\bigl(\Lambda(z_1(w)), \dots, \Lambda(z_r(w))\bigr)\,dw/w.
\end{equation}
Here we take the residue over $K$ first. Then to get the part of codimension $s$ we substitute $(v\mathbf x,v\mathbf y)$ for $(\mathbf x,\mathbf y)$ and take the coefficient of $v^s$.
\end{prop}

\begin{proof}
We fix the degrees $(\mathbf m,\mathbf n)$ and take $q\colon Z\to Y$ as in Lemma~\ref{lem:framed-trace} over a bounded open containing the pair in \eqref{eq:split-bundles}. For $n\gg0$ we have $h^0(\mathcal L_i(np_0))=n+m_i>0$ and $h^0(\mathcal M_j(np_0))=n+n_j>0$. Letting $\mathbb T$ act on these spaces by $\chi_i$ and $\psi_j$ respectively we get an inclusion $\mathbb T\subset\Gamma$. Since $g\cdot p=p\circ g^{-1}$, the two evaluation maps give a fixed point $y\in Y^{\mathbb T}$ with the induced actions on $\mathcal P_0/\ker p$, hence with weights $\chi_i,\psi_j$.

Notice that if we take the same $\mathbb E^\circ$ for both groups then $(Y\times\mathbb E^\circ)/\mathbb T\to Y_\Gamma$ is smooth with fiber $\Gamma/\mathbb T$. By smooth base change the restriction commutes with the pushforward. We pass to equivariant cohomology in each degree before inverting the nonzero characters.

Let $Y_0$ be the connected component of $Y^{\mathbb T}$ containing $y$. Since the multiplicity of each weight is locally constant we have eigenline bundles $\widetilde{\mathcal L}_i,\widetilde{\mathcal M}_j$ on $\widehat E\times Y_0$ restricting to $\mathcal L_i\otimes\chi_i,\mathcal M_j\otimes\psi_j$ at $y$.

Now let us describe the fixed quotients over $Y_0$. In a fixed family over a connected base the kernel and quotient decompose into flat weight summands compatibly with base change. If the summand $\mathcal K_i\subset\widetilde{\mathcal L}_i$ of the kernel is nonzero, it is a line bundle with finite flat quotient. Thus $\mathcal K_i=\widetilde{\mathcal L}_i(-Z_i)$ for a relative effective divisor $Z_i$. Conversely the choices of the summands and the divisors determine the kernel.

Let $J=\{i\mid\mathcal K_i\ne0\}$ and $d_i=\deg Z_i$. The effective divisors of degree $d$ on $\widehat E$ are parametrized by the symmetric product $\widehat E^{(d)}=\operatorname{Sym}^d\widehat E$, where $\widehat E^{(0)}$ is a point. For each $\gamma=(J,(d_i)_{i\in J})$ we get a fixed component $Z_\gamma$ with $q_\gamma\colon Z_\gamma\to Y_0$ the first projection, where
\[
  Z_\gamma = Y_0 \times F_\gamma, \qquad
  F_\gamma := \prod_{i \in J} \widehat{E}^{(d_i)}, \qquad
  |J| = k,\quad d_i \ge 0,\quad \sum_{i \in J} (d_i - m_i) = 0.
\]
Since $\deg\mathcal K_i=m_i-d_i$, the last equality is just $\deg\mathcal S_k=0$. Let $a=c(\RHom_{\widehat E}(\mathcal W,\mathcal Q_k))$. We apply the localization theorem \cite[Theorem~2]{EGL} on $Z$ and push forward to $Y$. By the self-intersection formula on $Y_0$ we get in each degree
\[
 (q_*a)|_{Y_0}=\sum_\gamma(q_\gamma)_*
 \left(a|_{Z_\gamma}\frac{q_\gamma^*e_{\mathbb T}(N_{Y_0/Y})}{e_{\mathbb T}(N_{Z_\gamma/Z})}\right),
\]
where we take the cycle class map on the mixed quotients before inverting the characters. Now we restrict to $y$. Since $Z_\gamma=Y_0\times F_\gamma$, we just need to integrate over $F_\gamma$. By \eqref{eq:rel-tan} the moving part $N^{\mathrm{mov}}=N_{Z_\gamma/Z}-q_\gamma^*N_{Y_0/Y}$ on this fiber is
\begin{equation}\label{eq:moving-normal}
  \sum_{\substack{i \in J,\, 1 \le j \le r \\ j \neq i}} \RHom_{\widehat{E}}(\mathcal{K}_i, \widetilde{\mathcal L}_j)
  \;-\; \sum_{\substack{i, j \in J \\ i \neq j}} \RHom_{\widehat{E}}(\mathcal{K}_i, \mathcal{K}_j),
\end{equation}
and the fixed part of \eqref{eq:rel-tan} and the restriction of $a$ are respectively
\[
 \bigoplus_{i\in J}\RHom_{\widehat E}(\mathcal K_i,\widetilde{\mathcal L}_i/\mathcal K_i)\simeq TF_\gamma,\qquad
 a|_{\{y\}\times F_\gamma}=C_*\prod_{i\in J,\,j}c\bigl(\RHom_{\widehat E}(\widetilde{\mathcal M}_j,\mathcal K_i)\bigr)^{-1}.
\]
In the second sum of \eqref{eq:moving-normal} we put the terms for $(i,j)$ and $(j,i)$ together. Let $U_{ij}=\RHom_{\widehat E}(\mathcal K_i,\mathcal K_j)$. By relative Serre duality $U_{ji}=-U_{ij}^\vee$ in $K$-theory. Thus the product of the two Euler classes is $(-1)^{\rk U_{ij}}$ and by Riemann--Roch the total contribution is
\[
 \prod_{\{i,j\}\subset J}(-1)^{\deg\mathcal K_j-\deg\mathcal K_i}
 =(-1)^{(k-1)\sum_{i\in J}\deg\mathcal K_i}=1 .
\]

Thus all the terms involving two different divisors $Z_i$ and $Z_j$ cancel. After taking out $C_*$ the integral over $F_\gamma$ is a product of integrals over the $\widehat E^{(d_i)}$. Let us calculate one of them. Denote the class of the universal divisor on $\widehat E\times\widehat E^{(d_i)}$ by $d_i\pt_{\widehat E}+\gamma_i+t_i$ with $\gamma_i\in H^1(\widehat E)\otimes H^1(\widehat E^{(d_i)})$ \cite[(29)--(30)]{MO}. For $d_i\ge1$ the class $t_i$ corresponds to divisors containing a fixed point of $\widehat E$. By the formula for the Poincar\'e bundle $\theta_i=-\frac12\int_{\widehat E}\gamma_i^2$ is the pullback of the point class under the Abel map. If we fix $d_i$ distinct points we get exactly one divisor. On the other hand if we fix $d_i-1$ of them, the remaining point varies in a copy of $\widehat E$ mapping isomorphically to $\Pic^{d_i}(\widehat E)$. Thus we have
\[
 \theta_i^2=0,\qquad
 \int_{\widehat E^{(d_i)}}t_i^{d_i}
 =\int_{\widehat E^{(d_i)}}\theta_i t_i^{d_i-1}=1\quad(d_i\ge1),
\]
and when $d_i=0$ all three classes $\gamma_i,t_i,\theta_i$ are zero.

Let $\pi$ be the projection to $\widehat E^{(d_i)}$. For a line bundle $\mathcal L$ with $c_1(\mathcal L)=\zeta+\nu\pt_{\widehat E}\pm\gamma_i$, where $\zeta$ is pulled back from the base, by Riemann--Roch and $\theta_i^2=0$ we have
\[
 \ch(\mathsf R \pi_*\mathcal L)=e^\zeta(\nu-\theta_i),\qquad
 c(\mathsf R \pi_*\mathcal L;v)=(1+v\zeta)^\nu\left(1-\frac{v\theta_i}{1+v\zeta}\right),
\]
and if the torus weight of $\mathcal L$ is nonzero we get $e_{\mathbb T}(\mathsf R\pi_*\mathcal L)=\lim_{v\to\infty}v^{-\nu}c(\mathsf R\pi_*\mathcal L;v)=\zeta^\nu(1-\theta_i/\zeta)$. Let $z=x_i-t_i$ and $h_i=d_i-m_i$. Since $\deg\mathcal K_i=-h_i$, the degrees of $\mathcal K_i^\vee\otimes\widetilde{\mathcal L}_j$ and $\widetilde{\mathcal M}_j^\vee\otimes\mathcal K_i$ are $h_i+m_j$ and $-h_i-n_j$ respectively. Hence
\begin{align*}
 e_{\mathbb T}\bigl(\RHom_{\widehat E}(\mathcal K_i,\widetilde{\mathcal L}_j)\bigr)^{-1}
   &=(x_j-z)^{-h_i-m_j}\left(1+\frac{\theta_i}{x_j-z}\right) &&(j\ne i),\\
 c\bigl(\RHom_{\widehat E}(\widetilde{\mathcal M}_j,\mathcal K_i)\bigr)^{-1}
   &=(1+z-y_j)^{h_i+n_j}\left(1+\frac{\theta_i}{1+z-y_j}\right) &&(1\le j\le r).
\end{align*}
Let $f_i(t)=Q(x_i-t)/\prod_{j\ne i}(x_j-x_i+t)$. Notice that $j=i$ does not occur in the first line. Thus in $t^{m_i}\Lambda(x_i-t)$ we first cancel $t^{m_i}$ with $t^{-m_i}$ and then put $t=t_i$. Since $\theta_i^2=0$, we only need to add the coefficients of $\theta_i$ in the parentheses. By logarithmic differentiation their sum is $-f_i'(t)/f_i(t)$. Thus the product is
\[
 t^{m_i}\Lambda(x_i-t)f_i(t)^{h_i}\left(1-\theta_i\frac{f_i'(t)}{f_i(t)}\right)
 \quad\text{at }t=t_i.
\]
By the intersection numbers computed above, we may replace $\theta_i$ by $t$ and take the coefficient of $t^{d_i}$ to integrate over $\widehat E^{(d_i)}$. Notice that the factor $1-tf_i'(t)/f_i(t)$ comes from the logarithmic derivative of $t/f_i(t)$. Since $f_i(0)\ne0$, we can take $w=t/f_i(t)$ as a formal parameter. Then $dw/w=(1-tf_i'/f_i)\,dt/t$ and $w=P(x_i-t)/Q(x_i-t)$. Thus $x_i-t=z_i(w)$ by \eqref{eq:root-lift}. We write $\Lambda(z_i(w))=\sum_{h\ge-m_i} b_{i,h}w^h$ since $\ord_w\Lambda(z_i(w))=-m_i$. As $h_i=d_i-m_i$, the integral is equal to
\[
 \Res_{t=0}\Lambda(x_i-t)
       \left(\frac{t}{f_i(t)}\right)^{-h_i}
       \left(1-t\frac{f_i'(t)}{f_i(t)}\right)\frac{dt}{t}
 =\Res_{w=0}\Lambda(z_i(w))\,w^{-h_i}\frac{dw}{w}
 =b_{i,h_i}.
\]
For each $J$ the condition $\sum_{i\in J}h_i=0$ makes the sum finite. Hence
\[
\sum_{\substack{d_i \ge 0 \\ \sum_{i \in J} (d_i - m_i) = 0}} \prod_{i \in J} b_{i,d_i-m_i}
  = \Res_{w=0}\left(\prod_{i \in J} \Lambda\bigl(z_i(w)\bigr)\right)\frac{dw}{w}.
\]
Summing over $|J|=k$ and multiplying by $C_*$ gives \eqref{eq:Bk-sym}.

By \eqref{eq:rel-tan} the virtual rank of $N^{\mathrm{mov}}$ is $-\dim F_\gamma$. When we multiply $(\mathbf x,\mathbf y,t_i,\theta_i)$ by $v$, the factor $v^{\dim F_\gamma}$ from $e_{\mathbb T}(N^{\mathrm{mov}})^{-1}$ cancels the factor $v^{-\dim F_\gamma}$ from integration. This gives the rule for taking the part of codimension $s$ in \eqref{eq:Bk-sym}.
\end{proof}

\subsection{A determinant formula and the order of vanishing}
In Proposition~\ref{prop:Bk-loc} we have calculated $\mathcal B_k$ in terms of the $k$th elementary symmetric polynomial. Now we would like to calculate $\mathcal B$. Notice that the coefficient of $T$ in $(1+T)^{r-k}$ is exactly $r-k$. This is why we introduced in \S\ref{subsec:quot-diag} the polynomial
\begin{equation}\label{eq:DT-def}
  \mathcal{D}(T) := \sum_{k=0}^r (-1)^k (1 + T)^{r-k} \mathcal{B}_k=\sum_{j=0}^r\mathcal D_jT^j, \qquad \mathcal D_1=\mathcal B,
\end{equation}
where by expanding the product and applying Proposition~\ref{prop:Bk-loc} we have
\[
 \mathcal D(T)|_{\mathbb T}=C_*\Res_{w=0}
 \prod_{i=1}^r\bigl(1+T-\Lambda(z_i(w))\bigr)\,\frac{dw}{w}.
\]
In order to calculate the part of a given codimension we need to expand in $\mathbf x$ and $\mathbf y$. When $\mathbf x=0$ all the roots of $P$ coincide. We can avoid dividing by $x_i-x_j$ by writing the product as a determinant.

Let us explain the change of variable $u=(x_r-z)^{-1}$ in the following lemma. The leading coefficient of $P(z)-wQ(z)$ is $(-1)^r-w$. On the other hand, the coefficient of $u^r$ after making the substitution and multiplying by $u^r$ is $P(x_r)-wQ(x_r)=-wQ(x_r)$. Its inverse is a Laurent polynomial in $w$ with coefficients regular at $\mathbf x=\mathbf y=0$.

\begin{lem}\label{lem:det-alg}
Over $R_{\mathrm{loc}}:=\mathbb Q[\mathbf x,\mathbf y,w,w^{-1},\Delta^{-1}]$ with $\Delta:=\prod_{i,j}(1+x_i-y_j)$, we set
\[
  u_j := 1 + (x_j - x_r)u, \qquad
  v_j := (1 + x_r - y_j)u - 1, \qquad
  \mathcal{A} := R_{\mathrm{loc}}[u] \Big/ \Bigl( \prod_{j=1}^r u_j - w \prod_{j=1}^r v_j \Bigr).
\]
Then $\mathcal{A}$ is free of rank $r$ over $R_{\mathrm{loc}}$ with $u_j, v_j \in \mathcal{A}^\times$, and for integral zero-sum $(\mathbf{m}, \mathbf{n})$ the multiplication matrix $M_{\widetilde{\Lambda}}$ of $\widetilde{\Lambda} := \prod_{j=1}^r u_j^{-m_j} v_j^{n_j} \in \mathcal{A}$ satisfies
\begin{equation}\label{eq:DT-det}
  \mathcal{D}(T)|_{\mathbb{T}} = C_* \Res\nolimits_{w=0} \det\bigl((1 + T)I_r - M_{\widetilde{\Lambda}}\bigr)\,dw/w.
\end{equation}
\end{lem}

\begin{proof}
Since $u_r=1$, the coefficient of $u^r$ in the defining polynomial of $\mathcal A$ is $-w\prod_j(1+x_r-y_j)$, which is a unit in $R_{\mathrm{loc}}$. Hence $1,u,\ldots,u^{r-1}$ form an $R_{\mathrm{loc}}$-basis of $\mathcal A$. If one of the factors vanished at a geometric point of $\operatorname{Spec}\mathcal A$, then by the defining equation we would have $u_i=v_j=0$ at this point for some $i,j$. Since $(1+x_i-y_j)u=u_i+v_j=0$, we would have $u=0$. This contradicts $u_i(0)=1$.

We now extend the scalars to $K((w))$. By \eqref{eq:root-lift} the $r$ Laurent series $(x_r-z_i(w))^{-1}$ are well-defined and pairwise distinct. They give all the roots of the defining polynomial of $\mathcal A$ since
\[
 u=(x_r-z)^{-1}\quad\Longrightarrow\quad
 u_j/u=x_j-z,\qquad v_j/u=1+z-y_j .
\]
Since $\sum_i m_i=\sum_i n_i=0$, the powers of $u$ cancel in $\widetilde\Lambda$. Hence the eigenvalues of $M_{\widetilde\Lambda}$ are $\Lambda(z_i(w))$, proving \eqref{eq:DT-det}. In particular the determinant belongs to $R_{\mathrm{loc}}[T]$ and has no pole at $\mathbf x=\mathbf y=0$.
\end{proof}

For example, if $r=3$, the coefficient of $T$ in the determinant is the sum of the three principal minors of size two of $I_3-M_{\widetilde\Lambda}$. Since $M_{\widetilde\Lambda}=I_3$ at $\mathbf m=\mathbf n=0$, each minor is the difference of two products, both of whose factors vanish there. In general the minors for $T^j$ have size $r-j$. Since the $m_i,n_j$ occur as exponents in $\widetilde\Lambda$, we first have to check the polynomial dependence on these integers in each codimension. By Lemma~\ref{lem:split-criterion} this will give us the following theorem.

\begin{thm}\label{thm:elliptic-quot}
In $H^*(\mathfrak{B})/\mathcal{J}_{\mathrm{odd}}$, for every codimension $s \ge 0$ and $0 \le j \le r$,
\[
  \{\mathcal D_j\}_s \in \mathcal{I}^{r-j}, \qquad\text{and in particular}\qquad \{\mathcal{B}\}_s \in \mathcal{I}^{r-1}.
\]
\end{thm}

\begin{proof}
We write $m_r = -\sum_{i < r} m_i$ and $n_r = -\sum_{i < r} n_i$ and regard the remaining degrees as variables. We use the following notation
\begin{align*}
  R_0 &:= \mathbb{Q}[m_1,\dots,m_{r-1}, n_1,\dots,n_{r-1}], &
  \mathfrak{m} &:= (m_i, n_i \mid i < r), \\
  \widehat{R} &:= R_0[w, w^{-1}][[\mathbf{x}, \mathbf{y}]], &
  \mathfrak{a} &:= (\mathbf{x}, \mathbf{y}), \qquad \widehat{\mathcal{A}} := \mathcal{A} \otimes_{R_{\mathrm{loc}}} \widehat{R}.
\end{align*}
Since $\widehat{\mathcal A}$ is finite free over $\widehat R$, it is complete in the $\mathfrak a$-adic topology. Both $u_i/u_r=1+(x_i-x_r)u$ and $v_i/v_r=1+(y_r-y_i)u/v_r$ are congruent to $1$ modulo $\mathfrak a$. Hence we may use the binomial expansion for their powers. For $l\ge1$ the polynomial $\binom pl$ is divisible by $p$. Thus for $\zeta\in\mathfrak a\widehat{\mathcal A}$ and $p\in\{\pm m_i,\pm n_i\}$ we have
\[
 (1+\zeta)^p-1=\sum_{l\ge1}\binom pl\zeta^l\in p\mathfrak a\widehat{\mathcal A},
 \qquad
 \widetilde\Lambda=\prod_{i<r}(u_i/u_r)^{-m_i}(v_i/v_r)^{n_i}
 \in 1+\mathfrak a\mathfrak m\widehat{\mathcal A}.
\]
Hence each entry of $\Xi=I_r-M_{\widetilde\Lambda}$ belongs to $\mathfrak a\mathfrak m\widehat R$. The coefficient of $T^j$ in $\det(T I_r+\Xi)$ is
\[
  \sum_{|J| = r - j} \det \Xi_{J,J} \in \mathfrak{a}^{r-j} \mathfrak{m}^{r-j} \widehat{R},
\]
and the inclusion still holds after multiplication by the binomial expansion of $C_*$ and taking the constant term in $w$ in each codimension.

For integral degrees we recover the integral powers. Since $\Delta$ is independent of $w$, expansion in $(\mathbf x,\mathbf y)$ on $R_{\mathrm{loc}}$ gives Laurent polynomials in $w$ in each degree and commutes with taking the constant term in $w$. Thus by \eqref{eq:DT-det} our polynomial agrees with the restriction of the universal class at all integral points of $\sum m_i=\sum n_i=0$. By polynomiality of the restriction and Zariski density they agree everywhere on these hyperplanes. Lemma~\ref{lem:split-criterion} now gives the desired inclusion in $\mathcal I^{r-j}$ modulo $\mathcal J_{\mathrm{odd}}$.
\end{proof}

\goodbreak
Since every $B_j$ occurring among the generators of $\mathcal I$ has codimension $j\ge1$, the first possible nonzero term of $\mathcal B$ modulo $\mathcal J_{\mathrm{odd}}$ is in codimension $r-1$. In this case we can only have products of $r-1$ factors $B_1$. Let us calculate their coefficients.

\begin{cor}\label{cor:sharp}
Modulo $\mathcal{J}_{\mathrm{odd}}$, one has $\{\mathcal{B}\}_s = 0$ for $s < r - 1$ and
\[
  \bigl\{\mathcal{B}(\mathcal{V}, \mathcal{W})\bigr\}_{r-1}
  = r \sum_{i=0}^{r-1} B_1(\mathcal{V})^i B_1(\mathcal{W})^{r-1-i}.
\]
\end{cor}

\begin{proof}
The first assertion follows from Theorem~\ref{thm:elliptic-quot}. For $r=1$ the second assertion is immediate from \eqref{eq:Bk-def}. We assume $r\ge2$ and restrict to the bundles in \eqref{eq:split-bundles}. We put $b_1 := B_1(\mathcal{V}) = \sum_i m_i x_i$, $b_2 := B_1(\mathcal{W}) = \sum_i n_i y_i$ and $\bar{u} := u - 1$. Taking the terms of degree one in $(\mathbf x,\mathbf y)$ we have
\[
  1 - \widetilde{\Lambda} \equiv b_1 u + b_2 \frac{u}{u - 1} = (b_1 + b_2) + b_1 \bar{u} + b_2 \bar{u}^{-1} \pmod{\mathfrak{a}^2}.
\]
Modulo $\mathfrak a$ we have $\bar u^r=w^{-1}$, so $\bar u$ is invertible in $\widehat{\mathcal A}$. Thus in the basis $1,\bar u,\dots,\bar u^{r-1}$ multiplication by $\bar u$ modulo $\mathfrak a$ is given by the cyclic shift $\Pi$ with $\Pi^r=w^{-1}I_r$. It follows that $I_r - M_{\widetilde{\Lambda}} \equiv (b_1 + b_2)I_r + b_1 \Pi + b_2 \Pi^{-1} \pmod{\mathfrak{a}^2}$.

Since conjugation by $\Pi$ permutes the principal minors of order $r-1$ of the linear part transitively, it suffices to compute one of them. By deleting the last row and column we obtain a tridiagonal determinant $\tau_{r-1}$. Expanding along the last row, we have
\[
  \tau_0 = 1, \qquad \tau_1 = b_1 + b_2, \qquad \tau_j = (b_1 + b_2) \tau_{j-1} - b_1 b_2 \tau_{j-2}
  \;\Longrightarrow\; \tau_{r-1} = \sum_{i=0}^{r-1} b_1^i b_2^{r-1-i}.
\]
As $C_*\equiv1\bmod\mathfrak a$ and $\tau_{r-1}$ is independent of $w$, we obtain $\{\mathcal B\}_{r-1}=r\tau_{r-1}$ modulo $\mathcal J_{\mathrm{odd}}$ by Lemma~\ref{lem:split-criterion}. This class is nonzero since $b_1,b_2$ are algebraically independent. On the other hand, $\mathcal I^r$ vanishes in codimension $r-1$.
\end{proof}

In the calculation of $\mathcal B_k$ we have allowed the quotients to have torsion. Let us see what we would miss if we only considered locally free quotients.

\begin{example}\label{ex:torsion}
We take $r=2$, $\mathbf m=(1,-1)$ and $\mathbf n=0$ in \eqref{eq:split-bundles}. For $k=1$ the only possibility is $J=\{1\}$ and $d_1=1$. Thus the fixed locus in the fiber over $y$ is $\widehat E$, whereas over $Y_0$ we get $Y_0\times\widehat E$. The kernel corresponding to $p\in\widehat E$ is $\widetilde{\mathcal L}_1(-p)$ and the quotient is $\widetilde{\mathcal L}_1|_p\oplus\widetilde{\mathcal L}_2$. In this case we have $t_1=\theta_1=\pt_{\widehat E}$ and $e_{\mathbb T}(N^{\mathrm{mov}})^{-1}=x_2-x_1+2\pt_{\widehat E}$. Thus we obtain
\[
  \mathcal{B} = 2C_* - \mathcal{B}_1 = (x_1 - x_2) C_* \sum_{j=1}^2 \frac{1}{1 + x_1 - y_j} \equiv 2(x_1 - x_2) = 2 B_1(\mathcal{V}) \pmod{\mathfrak{a}^2},
\]
where the cancellation of the constant term $2$ comes precisely from this component.

More generally we take $\mathbf m=(1,-1,0,\dots,0)$ and $\mathbf n=0$ for any $r\ge2$. In this case we have $C_*=Q(x_1)/Q(x_2)$ and
\[
  1+T-\Lambda(z)=1+T-\frac{x_2-z}{x_1-z}
  =T\,\frac{s-z}{x_1-z},\qquad s=x_1+\frac{x_1-x_2}{T},
\]
so by taking the product over the roots of $P-wQ$ in \eqref{eq:root-lift} we have
\[
 \mathcal D(T)|_{\mathbb T}
 = C_*\Res\nolimits_{w=0}\left(T^r\frac{P(s)-wQ(s)}{-wQ(x_1)}\right)\,dw/w
 =\frac{\prod_{j=1}^r\bigl(x_1-x_2+T(1+x_1-y_j)\bigr)}{Q(x_2)} .
\]
In particular $\{\mathcal D_j|_{\mathbb T}\}_{r-j}=\binom rj(x_1-x_2)^{r-j}\ne0$. Since every generator of $\mathcal I$ has positive codimension, we see that the exponent $r-j$ in Theorem~\ref{thm:elliptic-quot} is sharp for every $j$.
\end{example}

\section{The diagonal and the two filtrations}\label{sec:diagonal}

We now go back to the moduli space $M$. In \S\ref{sec:anticanonical} we calculated the $N$th Chern class on each of the relative Quot schemes. By Lemma~\ref{lem:framed-trace} we can put all these equalities on $M^2$. We would like to see how the $r-1$ factors of $B_j$ in Theorem~\ref{thm:elliptic-quot} enter the calculation of the Chern degree of $[\Delta_M]$.

\subsection{The Chern degree of the diagonal}
Assume first that $r>1$. Recall from \eqref{eq:K0-quot} that we take quotients of $\mathcal V_2$ and apply $\RHom_{\widehat E}(\mathcal V_1,-)$. Thus we take $(\mathcal V,\mathcal W)=(\mathcal V_2,\mathcal V_1)$ in \S\ref{sec:elliptic-quot}. By \eqref{eq:ch-V} the $H^1(\widehat E)$ component of $\ch(\mathcal V_i)e^{\alpha_i}$ is zero. Since $e^{\alpha_i}$ is invertible, $\int_{\widehat E}\delta\,\ch(\mathcal V_i)=0$ for any $\delta\in H^1(\widehat E)$. Thus $\mathcal J_{\mathrm{odd}}$ pulls back to zero even after twisting from the base.

It remains to explain how to evaluate $\mathcal B_k$ after twisting. The classes $\alpha_i=p_i^*\alpha_M$ used in the definition of $\mathcal E_{12}$ are rational divisor classes and may not be the first Chern classes of line bundles. For $\mathcal U=\mathcal V_1$ or $\mathcal V_2$ and $v\in H^2(M^2,\mathbb Q)$, by the definition of the twist in \S\ref{subsec:univ} we have
\[
  A_j\bigl(\mathcal U\langle v \rangle\bigr) = \sum_{l=0}^j A_l(\mathcal U) \frac{v^{j-l}}{(j-l)!}, \qquad
  B_j\bigl(\mathcal U\langle v \rangle\bigr) = \sum_{l=1}^j B_l(\mathcal U) \frac{v^{j-l}}{(j-l)!} \qquad (A_0 = r).
\]
By Lemma~\ref{lem:split-criterion} each $\{\mathcal B_k\}_s$ modulo $\mathcal J_{\mathrm{odd}}$ is a unique polynomial in the classes $A_1,\ldots,A_r$ and $B_1,\ldots,B_{r-1}$ of the two bundles. By substituting the above expressions in this polynomial we can evaluate $\{\mathcal B_k\}_s$ for rational twists. When $v=c_1(\mathcal N)$ for a line bundle $\mathcal N$ on $M^2$, this gives the same answer as tensoring by $\mathcal N$. We use the notation
\[
 \mathcal B_k^\alpha:=\mathcal B_k(\mathcal V_2\langle\alpha_2\rangle,\mathcal V_1\langle\alpha_1\rangle),\qquad
 \mathcal B^\alpha:=\sum_{k=0}^r(-1)^k(r-k)\mathcal B_k^\alpha .
\]

Notice that the two nonzero terms in Proposition~\ref{prop:quot-cN} occur for $k=0,r$. After applying the trace, their contributions to the alternating sum cancel since $N-r=2g-1$ is odd. This explains why we take the coefficient of $T$ in \eqref{eq:DT-def}. For $k=r$ the coefficient is zero and for $k=0$ it is $r$.

\begin{thm}\label{thm:diagonal}
In $H^{2N}(M \times M)$ one has $[\Delta_M] \in C_{2g} H^{2N}(M \times M)$. More precisely, for $r > 1$,
\begin{equation}\label{eq:diag-quot}
  r(-1)^N [\Delta_M] = \bigl\{ c(\mathcal{E}_{12})\, \mathcal{B}^\alpha \bigr\}_N.
\end{equation}
\end{thm}

\begin{proof}
If $r=1$, we have $N=2g$ and the assertion follows from Lemma~\ref{lem:tp}. In the following we assume $r>1$.

To prove \eqref{eq:diag-quot} we first consider multiples of $\alpha_i$ coming from line bundles and then use polynomial interpolation. For $t\in\mathbb Q$ we replace $\alpha_i$ by $t\alpha_i$ in $\mathcal B_k^\alpha$ to get $\mathcal B_k^{t\alpha}$ and let
\[
 \mathcal E(t):=(-\RHom_S(\mathcal F_1,\mathcal F_2))\langle t(\alpha_2-\alpha_1)\rangle .
\]
By \eqref{eq:alpha-norm}, $\alpha_i=p_i^*\alpha_M$ are rational divisor classes. Thus there is a positive integer $n_0$ such that for any $t\in n_0\mathbb Z$ we have $t\alpha_i=c_1(\mathcal N_i)$ for some line bundles $\mathcal N_i$ on $M^2$. For such a $t$, tensoring the universal quotient by $\mathcal N_2$ gives an isomorphism between $Q_k(\mathcal V_2)$ and $Q_k(\mathcal V_2\otimes\mathcal N_2)$. We denote by $\mathcal T_k(t)$ the corresponding twist of the last term in \eqref{eq:K0-quot}. Then we have
\[
 \mathcal T_k(t)=\RHom_{\widehat E}(\mathcal V_1\otimes\mathcal N_1,\mathcal Q_k\otimes\mathcal N_2)
 \simeq\RHom_{\widehat E}(\mathcal V_1,\mathcal Q_k)\otimes \pi_k^*(\mathcal N_2\otimes\mathcal N_1^\vee),
\]
and by \eqref{eq:K0-quot} and \eqref{eq:cu-shift} we get
\[
 c_N\bigl(\pi_k^*\mathcal E(t)+\mathcal T_k(t)\bigr)
 =c_N\bigl((-\mathcal C_k)\langle t\pi_k^*(\alpha_2-\alpha_1)\rangle\bigr)=c_N(-\mathcal C_k).
\]
For $0<k<r$ this class is zero by Proposition~\ref{prop:quot-cN}. Expanding the left-hand side and taking $a_s=c_{N-s}(\mathcal E(t))$ in Lemma~\ref{lem:framed-trace}(2), we get the corresponding vanishing on $M^2$. For $k=0,r$ the map $\pi_k$ is an isomorphism. Thus for all $t\in n_0\mathbb Z$ we have
\[
 \bigl\{ c(\mathcal E(t))\,\mathcal B_k^{t\alpha}\bigr\}_N =
 \begin{cases}
 (-1)^N[\Delta_M],&k=0,\\
 0,&0<k<r,\\
 [\Delta_M],&k=r .
 \end{cases}
\]
By the formulas for the twists of $A_j,B_j$ and \eqref{eq:cu-shift}, each factor of codimension $j$ has degree at most $j$ in $t$. Hence the left-hand side is a polynomial of degree at most $N$ in $t$. Since the equality holds for infinitely many $t$, it holds in particular for $t=1$.

We multiply the equalities at $t=1$ by $(-1)^k(1+T)^{r-k}$ and sum over $k$. Since $N=2g+r-1$, we get
\[
  \left\{ c(\mathcal{E}_{12}) \sum_{k=0}^r (-1)^k (1 + T)^{r-k} \mathcal{B}^\alpha_k \right\}_N
  = (-1)^N \bigl((1 + T)^r - 1\bigr) [\Delta_M],
\]
where the two constant terms for $k=0,r$ cancel each other. Comparing the coefficients of $T$ on both sides gives \eqref{eq:diag-quot}.

It remains to bound the Chern degree of the right-hand side of \eqref{eq:diag-quot}. Recall that $\alpha_i=p_i^*\alpha_M$ for $i=1,2$. By the definition in \S\ref{subsec:univ} we have
\[
 \ch(\mathcal V_i\langle\alpha_i\rangle)
 =e^{\alpha_i}\ch(\mathcal V_i)
 =(\id_{\widehat E}\times p_i)^*\bigl(e^{\alpha_M}\ch(\mathcal V_M)\bigr).
\]
Thus by \eqref{eq:ch-V} we get for $a\ge1$
\[
 \begin{aligned}
  A_a\bigl(\mathcal{V}_i\langle\alpha_i\rangle\bigr)
  &= p_i^*\bigl(c_a(L)-(L\cdot\alpha_S+\lambda)c_{a-1}(\pt)\bigr) \in C_a, \\
  B_a\bigl(\mathcal{V}_i\langle\alpha_i\rangle\bigr)
  &= -p_i^*c_{a-1}(\pt) \in C_{a-1}.
 \end{aligned}
\]
A monomial of codimension $s$ with $p$ factors of the form $B_a$ therefore has Chern degree at most $s-p$. By Theorem~\ref{thm:elliptic-quot} with $j=1$ we can write $\{\mathcal B^\alpha\}_s$ as a sum of such monomials with $p\ge r-1$. Thus by Lemma~\ref{lem:tp}
\[
  c_{N-s}(\mathcal{E}_{12}) \{\mathcal{B}^\alpha\}_s \in C_{N-s} \cdot C_{s-r+1} \subseteq C_{N-r+1} = C_{2g}. \qedhere
\]
\end{proof}

\subsection{Proofs of Theorem~\ref{thm:main} and Corollary~\ref{cor:lefschetz}}

We have proved $C_k\subseteq P_k$ in Proposition~\ref{prop:C-in-P} and $[\Delta_M]\in C_{2g}$ in Theorem~\ref{thm:diagonal}. In order to apply the calculation in the introduction it remains to describe the orthogonal complement of $P_k$.

\begin{proof}[Proof of Theorem~\ref{thm:main}]
Let $K=\mathsf R h_*\mathbb Q_M[N]$. In Definition~\ref{defn:filtrations} we take the perverse truncation of $\mathsf R h_*\mathbb Q_M$ in degrees at most $b+k$. After shifting by $N$ we have $b+k-N=k-g$. Thus
\[
 P_kH^m(M)=\ker\bigl\{\mathbb H^{m-N}(B,K)\to
 \mathbb H^{m-N}(B,{}^p\tau_{\ge k-g+1}K)\bigr\}.
\]
Since $K$ is Verdier self-dual, the dual of the map in the above expression is the map on hypercohomology in degree $N-m$ induced by $ {}^p\tau_{\le g-k-1}K\to K$. Its image is precisely $P_{2g-k-1}H^{2N-m}(M)$. Hence under the Poincar\'e pairing we have
\begin{equation}\label{eq:perv-orth}
  P_k H^m(M) = \bigl(P_{2g-k-1} H^{2N-m}(M)\bigr)^\perp.
\end{equation}
Now by Theorem~\ref{thm:diagonal} we may write $[\Delta_M]=\sum_\nu u_\nu\otimes v_\nu$, where $u_\nu\in C_{a_\nu}$ and $v_\nu\in C_{2g-a_\nu}$ are homogeneous. For $\gamma\in P_kH^m(M)$ we consider the action of the diagonal on $\gamma$. If $a_\nu<2g-k$, then $u_\nu\in C_{2g-k-1}\subseteq P_{2g-k-1}$. Thus $\int_M\gamma\cup u_\nu=0$ by \eqref{eq:perv-orth} when the degrees are complementary, and by degree otherwise. For the remaining terms we have $2g-a_\nu\le k$. It follows that
\[
  \gamma = (p_2)_*\bigl(p_1^*\gamma \cup [\Delta_M]\bigr)
  = \sum_{a_\nu \ge 2g - k} \left(\int_M \gamma \cup u_\nu\right) v_\nu \in C_k H^m(M).
\]
This proves $P_k=C_k$. Comparing \eqref{eq:perv-orth} for $k$ and $k-1$, we get the perfect pairing on the associated graded of the Chern filtration. In particular, since $M$ is irreducible, we have $C_0H^0(M)=H^0(M)=\mathbb Q\cdot1$. Taking its orthogonal complement we obtain $C_{2g-1}H^{2N}(M)=0$.
\end{proof}

\begin{proof}[Proof of Corollary~\ref{cor:lefschetz}]
Now we can calculate the two Lefschetz actions on $\Gr^C$ by considering the two indices $i$ and $j$ separately. By Theorem~\ref{thm:main} and the degeneration of the perverse Leray spectral sequence we have
\[
 \Gr_i^C H^{i+j}(M)=\Gr_i^P H^{i+j}(M)
 \simeq \mathbb H^{j-b}(B,\mathcal K_i),
 \qquad \mathcal K_i={}^p\mathcal H^{b+i}(\mathsf R h_*\mathbb Q_M),
\]
where $\mathcal K_i=0$ unless $0\le i\le2g$. As $\eta$ comes from $B$, it acts on each truncation, preserving $i$. Cup product with $\theta$ raises the filtration index by at most two and induces $\theta\colon\mathcal K_i\to\mathcal K_{i+2}$ on perverse cohomology. By the hard Lefschetz theorem on $B$ and the relative hard Lefschetz theorem for $h$ \cite{BBD} we have, up to Tate twists,
\begin{align*}
 \eta^{b-j}&\colon \mathbb H^{j-b}(B,\mathcal K_i)\xrightarrow{\;\sim\;}\mathbb H^{b-j}(B,\mathcal K_i) &&(j\le b),\\
 \theta^{g-i}&\colon \mathcal K_i\xrightarrow{\;\sim\;}\mathcal K_{2g-i} &&(i\le g),
\end{align*}
which gives the two assertions after taking $\mathbb H^{j-b}(B,-)$ in the second line.
\end{proof}

\appendix
\section{Perverse truncation along the diagonal}\label{app:diagonal}

In \S\ref{sec:mult} we used the multiplicativity of the perverse filtration twice, first for the Hilbert--Chow morphism and then for the space of length-one quotients. In Proposition~\ref{prop:mult} the difference between the dimensions of the base and the fiber is $b-g=r-1$ for $h$ and $b+1-g=r$ for $u$. Wang, Wang and Yu assume that the two dimensions are equal \cite[Assumption~3.2(2)]{WWY}. We give an independent proof in our case following their argument along the diagonal \cite[Theorem~3.5, Proposition~3.14, and Lemma~3.15]{WWY}.

Let us first see why the diagonal of the base occurs in this question. For a morphism $f\colon X\to T$, in order to take the cup product of two classes on $X$ we take the external product on $X^2$ and pull it back by the diagonal of $X$. We can write the diagonal as the composition
\[
 X\longrightarrow X\times_T X\longrightarrow X^2.
\]
The second morphism is the pullback of the diagonal of $T$ by $f\times f$. Thus we are led to consider the following factorization.

\begin{prop}\label{prop:app-diag}
Let $f\colon X\to T$ be projective with $X,T$ smooth of pure dimensions $t+g,t$ and fibers pure of dimension $g$. Suppose a smooth separated commutative group scheme $\pi\colon G\to T$ of finite type with connected $g$-dimensional fibers acts on $X$ over $T$ with affine stabilizers. Assume that on each stratum $\Sigma$ of a finite smooth stratification of $T$,
\begin{equation}\label{eq:app-rank}
 a_y:=\dim(G_y/G_y^{\mathrm{aff}})\ge g+\dim\Sigma-t\qquad(y\in\Sigma),
\end{equation}
where $G_y^{\mathrm{aff}}$ is the connected affine part. Denote by $\delta\colon T\to T^2$ the diagonal and let $K=\mathsf R f_*\mathbb Q_X$. Then for any $n$ we have the following factorization of the cup product
\[
 \delta^*{}^p\tau_{\le n}(K\boxtimes K)
 \longrightarrow {}^p\tau_{\le n-t}K\longrightarrow K .
\]
In particular $P^f_\bullet$ is multiplicative.
\end{prop}

\begin{proof}
First of all let $K_2=\mathsf R(f\times f)_*\mathbb Q_{X^2}\simeq K\boxtimes K$. By proper base change the diagonal $X\to X\times_T X$ gives us a morphism $\mu\colon\delta^*K_2\to K$. We denote the ordinary and perverse truncations by $F_n=\tau_{\le n}$ and $\mathsf P_n={}^p\tau_{\le n}$ respectively. Let
\[
 \mathsf U_n=\delta^*\mathsf P_n K_2,\quad
 \mathsf V_n=\mathsf P_n K,\qquad
 U_i=\delta^*{}^p\mathcal H^i K_2,\quad
 V_j={}^p\mathcal H^j K.
\]
Since $\delta$ is a closed embedding and $\delta^*$ is exact on sheaves, by the support condition \cite[\S2.2]{BBD} we have
\[
 \dim\Supp\mathcal H^a(\mathsf U_n)
 \le \dim\Supp\mathcal H^a(\mathsf P_n K_2)\le n-a \qquad(a\in\mathbb Z).
\]
Thus $\mathsf U_n\in{}^pD^{\le n}$ and $\mathsf U_n\to K$ factors through $\mathsf V_n$. For two classes in $P_i^f$ and $P_j^f$ we can take $n=(t+i)+(t+j)$ for their external product. On the other hand, to be in $P_{i+j}^f$ we need $t+i+j=n-t$. We will use the action of $G$ to lower the bound by one each time.

\medskip
\noindent
On a fiber $X_y$, a class in $H_1(G_y,\mathbb Q)$ acts on $H^*(X_y)$ by lowering the degree by one. We need this action on the perverse truncations of $K$. We first construct the action on cochains (cf.~\cite[\S7.4]{Ngo} and \cite[Proposition~1.4]{MS}). For a connected analytic open subset $O$ of $T$ we take holomorphic sections and let
\[
 \Lambda_O=\ker\bigl(\exp\colon\Gamma(O,\operatorname{Lie}G)\to G(O)\bigr),
 \qquad H_O=\Lambda_O\otimes_{\mathbb Z}(\mathbb R/\mathbb Z).
\]
Let $y\in O$. A period $\lambda\in\Lambda_O$ is determined by its value at $y$ since the exponential map is locally invertible along its kernel. Here $\exp$ is holomorphic by local flows and $\exp(v)=[m]\exp(v/m)$ for $m\gg0$. Conversely we can extend a basis of $\ker\exp_y$ to periods near $y$. Thus after shrinking $O$ we have $\Lambda_{O'}\simeq\ker\exp_y$ for any connected neighborhood $O'\subseteq O$ of $y$.

In this case $H_O$ is the real span of $\ker\exp_y$ modulo the lattice, a deformation retract of $G_y$. For any $O$ we let $\lambda\otimes s$ act on $X_O=f^{-1}(O)$ by $\exp(s\lambda)$. This commutes with restriction.

For a space $Z$ we denote by $C_*(Z)$ the normalized singular chains with rational coefficients and by $C^*(Z)$ the dual cochains. We write $C_{-*}(Z)$ for the complex with $C_k(Z)$ in degree $-k$. We use the shuffle map followed by multiplication on $H_O$ or the action on $X_O$. Let $\nu$ be inversion on $H_O$. For $a\in C_k(H_O)$ and $\phi\in C^*(X_O)$ we define
\[
 (a\cdot\phi)(c)=\sigma_k\,\phi((\nu_*a)\cdot c),\qquad
 \sigma_k=(-1)^{k(k-1)/2}
\]
where the differentials are $\partial$ and $d\phi=\phi\partial$. To check that we have a left dg-action of $C_{-*}(H_O)$, notice that interchanging two chains of dimensions $k,l$ gives exactly the sign in $\sigma_{k+l}=(-1)^{kl}\sigma_k\sigma_l$. Also $\sigma_{k-1}+(-1)^k\sigma_k=0$ gives the Leibniz rule.

Denote by $\mathcal A$ the sheafification of $O\mapsto C_{-*}(H_O)$. By local contractibility and descent, $O\mapsto C^*(X_O)$ represents $K$ \cite[Proposition~3.1, Theorem~3.3 and \S4]{Pet}. Since sheafification is exact and commutes with tensor product we get an action of $\mathcal A$ on $K$.

We now calculate $\mathcal T=\mathcal H^{-1}\mathcal A$. Each period gives a proper map $j\colon S^1\times O\to G_O$ with $j^!\mathbb Q[2g]\simeq\mathbb Q[1]$ by the orientations. Pushing forward the adjunction morphism we get $\mathsf R(\pi j)_!\mathbb Q[1]\to(\mathsf R\pi_!\mathbb Q[2g])|_O$. Since the graph of $j$ is transverse to the fibers, on each fiber $1$ in degree $-1$ is mapped to the Poincar\'e dual of the loop. This is additive in the period and commutes with restriction. Hence by the above description of $H_O$ and the Pontryagin product for a torus we have
\[
 \mathcal H^{-k}\mathcal A=\bigwedge^k\mathcal T,\qquad
 \mathcal T_y=H_1(G_y,\mathbb Q),\qquad \mathcal T\simeq \mathsf R ^{2g-1}\pi_!\mathbb Q.
\]
Applying the same construction to the action of $G\times G$ on $X^2$ over $T^2$, we get a sheaf of dg algebras $\mathcal A_2$ on $T^2$ acting on $K_2$. Since the $O^2$ form a basis of neighborhoods of $(y,y)$, sending $\lambda$ to $(\pr_1^*\lambda,\pr_2^*\lambda)$ gives us a morphism $\mathcal A\to\delta^*\mathcal A_2$. The equivariance of $X_O\to X_O^2$ gives the $\mathcal A$-linearity of $\mu$ already on cochains $C^*(X_O^2)\to C^*(X_O)$. By proper base change and the K\"unneth formula on each fiber the Alexander--Whitney product $K\boxtimes K\to K_2$ is an equivalence. Its pullback by $\delta$ followed by $\mu$ is exactly the cup product.

\medskip
\noindent
Now we have the action on $K$ and the compatibility with $\mu$. For the truncations we would like to have maps $F_i\mathcal A\otimes\mathsf P_jK\to\mathsf P_{i+j}K$ compatible with multiplication and the transition maps. This is the reason for considering the following product of filtrations. For two increasing sequences $C,W$ in the unbounded derived $\infty$-category of rational sheaves we consider the convolution
\[
 (C\star W)_n=\operatorname*{colim}_{i+j\le n} C_i\otimes W_j,\qquad
 (C\star W)_\infty\simeq C_\infty\otimes W_\infty,\qquad
 W_\infty=\operatorname*{colim}_n W_n .
\]
The truncation filtrations have bounded constructible terms and are zero for $n\ll0$ and constant for $n\gg0$. Notice that if $C_i=0$ for $i<i_0$ and $W_j=0$ for $j<j_0$, then for fixed $n$ we only need to consider $i_0\le i\le n-j_0$ and $j_0\le j\le n-i_0$ with $i+j\le n$. Thus the colimit in degree $n$ is finite.

Let $s_iL$ be zero below $i$ and $L$ from $i$ on. Then $s_iL\star s_jL'=s_{i+j}(L\otimes L')$. As we increase $i$, the successive quotients of $n\mapsto W_{\min(i,n)}$ are $s_i\Gr_iW$, where $\Gr_iW=\operatorname{cofib}(W_{i-1}\to W_i)$.

For two such sequences with $C_i\in D^{\le i}$ and $W_j\in{}^pD^{\le j}$ we have
\[
 \dim\Supp\mathcal H^a(C_i\otimes W_j)
 \le\max_{b\le i}\dim\Supp\mathcal H^{a-b}(W_j)\le i+j-a,
\]
which gives $(C\star W)_n\in{}^pD^{\le n}$ by taking a finite colimit. Similarly if $W_j\in D^{\le j}$ we get $(C\star W)_n\in D^{\le n}$. On the other hand for $W_i\in{}^pD^{\le i}$ we have
\[
 \operatorname{Map}(W_i,\mathsf P_jL)\simeq\operatorname{Map}(W_i,L)\quad(i\le j),
 \qquad
 \operatorname{Map}_{\mathrm{seq}}(W,\mathsf P_\bullet L)
 \simeq\operatorname{Map}(W_\infty,L).
\]
Here $\operatorname{Map}$ denotes the mapping space. The first equivalence follows from adjunction. For the second we take the homotopy equalizer of the two maps from the product for $j=i$ to that for $j=i+1$, since the consecutive arrows freely generate the indexing category. Similarly for $W_i\in D^{\le i}$ we can use $F_\bullet$.

Let $A_\bullet=F_\bullet\mathcal A$. For $q\ge0$ we apply this to the spaces of operations
\[
 A_\bullet^{\star q}\longrightarrow A_\bullet,\qquad
 A_\bullet^{\star q}\star\mathsf V\longrightarrow\mathsf V .
\]
Taking colimits gives an equivalence on each of these spaces compatible with composition and units. These operations and their permutations are precisely the ones needed for an algebra and a left module. Hence the product and the action lift with all coherences. Using different ordinarily truncated inputs we get the same result for algebra maps. Applying this to $f\times f$ we also get an action on $\mathsf U$ via $A_\bullet\to\delta^*F_\bullet\mathcal A_2$ since $\delta^*$ commutes with ordinary truncation and convolution.

We still need to see that the morphisms $\mathsf U_n\to\mathsf V_n$ give a morphism of $A_\bullet$-modules. Consider the augmented bar resolution of $\mathsf U$ with $q$th term $A_\bullet\star A_\bullet^{\star q}\star\mathsf U$. It splits by the unit after forgetting the action. Since convolution preserves colimits in each variable, realization on the underlying sequences gives back $\mathsf U$. Mapping to $\mathsf V$ and using the free module adjunction we get in degree $q$
\[
 \operatorname{Map}_{\mathrm{seq}}(A_\bullet^{\star q}\star\mathsf U,\mathsf V)
 \simeq\operatorname{Map}(\mathcal A^{\otimes q}\otimes\delta^*K_2,K).
\]
Here we use the perverse bound for $A_\bullet^{\star q}\star\mathsf U$ and the equality $\mathsf U_\infty=\delta^*K_2$. Since taking colimits commutes with the product, the two actions and the unit, the equivalences commute with the faces and degeneracies. Taking the totalization we have
\[
 \operatorname{Map}_{A_\bullet}(\mathsf U,\mathsf V)
 \simeq\operatorname{Map}_{\mathcal A}(\delta^*K_2,K).
\]
In particular $\mu$ gives us a morphism $\Phi_0\colon\mathsf U\to\mathsf V$ of filtered modules.

\medskip
\noindent
Let us first consider the factorization of $\mathsf U_n\to\mathsf V_n$ through $\mathsf V_{n-1}$. For a fixed $n$ the composition $\mathsf U_n\to\mathsf V_n\to V_n[-n]$ has to be zero. We need the factorizations for all $n$ to be compatible with each other and with the action of $A_\bullet$. For a filtered or graded object $W$ we write $(W\langle s\rangle)_n=W_{n+s}$. Here $\langle s\rangle$ denotes a shift of indices, which should not be confused with the formal twist in \S\ref{subsec:univ}. To lift $\Phi_s\colon\mathsf U\to\mathsf V\langle s\rangle$ to $\mathsf V\langle s-1\rangle$ we consider the induced morphism on the associated graded. Let $\bar W=\Gr W$ and $\bar A=\Gr A_\bullet$. Recall that $\Gr$ is monoidal \cite[Proposition~2.26]{GP}. Indeed taking cofibers in both variables gives
\[
 \bigoplus_{i+j=n}\bar C_i\otimes\bar W_j\longrightarrow\overline{C\star W}_n ,
\]
since decreasing either index gives a map through $(C\star W)_{n-1}$. The iterated cofibers are compatible with composition. For $s_iL,s_jL'$ this is an isomorphism, hence also for finite filtrations by successive extensions.

For a graded object $B$ let $ZB$ be the sequence with terms $B_i$ and zero transition maps. We claim that $Z$ is right adjoint to $\Gr$ also for modules. Denote by $r_iL$ the sequence equal to $L$ up to $i$ and zero afterwards. Then
\[
 \operatorname{Map}_{\rm seq}(W,r_iL)\simeq\operatorname{Map}(W_i,L),\qquad
 ZB=\prod_i\operatorname{fib}(r_iB_i\to r_{i-1}B_i).
\]
Hence $\operatorname{Map}_{\mathrm{seq}}(W,ZB)\simeq\prod_i\operatorname{Map}(\Gr_iW,B_i)$. Let $\epsilon\colon\Gr ZB\to B$ be the counit. For a finite filtration $C$ the morphism
\[
 C\star ZB\longrightarrow Z(\bar C\otimes B)
 \quad\text{adjoint to}\quad
 \bar C\otimes\Gr ZB\xrightarrow{1\otimes\epsilon}\bar C\otimes B
\]
is an isomorphism. In fact both sides are exact in $C$ and for $C=s_iL$ the morphism in degree $n$ is the identity on $L\otimes B_{n-i}$. For $C_1,\ldots,C_q$ all iterations are adjoint to $\id_{\bar C_1\otimes\cdots\otimes\bar C_q}\otimes\epsilon$, giving the compatibility with composition and units. Thus if $B$ is an $\bar A$-module then $ZB$ is an $A_\bullet$-module.

Now we use the bar resolution of $W$. In degree $q$ by adjunction we pass from $A_\bullet^{\star q}\star W$ to $\bar A^{\otimes q}\otimes\bar W$. For the two faces given by the actions we use the above isomorphism. The other faces and degeneracies agree by monoidality of $\Gr$. Thus taking the totalization we get
\[
 \operatorname{RHom}_{A_\bullet}(W,ZB)
 \simeq\operatorname{RHom}^{\rm gr}_{\bar A}(\bar W,B),
\]
where $\operatorname{RHom}$ is the derived mapping complex. On the right we take maps of internal degree zero.

Let $\mathbf1$ be the graded unit in degree zero. Notice that $Z\mathbf1=\operatorname{cofib}(s_1\mathbb Q\to s_0\mathbb Q)$ and $s_1\mathbb Q\star W=W\langle-1\rangle$. Taking the convolution with $\mathsf V\langle s\rangle$ we get a distinguished triangle of $A_\bullet$-modules
\[
 \mathsf V\langle s-1\rangle\xrightarrow{z}\mathsf V\langle s\rangle
 \longrightarrow Z(\overline{\mathsf V}\langle s\rangle).
\]
Here $z$ is the transition morphism. The second morphism is the unit of the adjunction since applying $\Gr$ to $s_0\mathbb Q\to Z\mathbf1$ and composing with $\epsilon$ gives the identity. Thus by applying $\Hom_{A_\bullet}(\mathsf U,-)$ we see that $\Phi_s$ lifts to $\Phi_{s-1}$ with $z\Phi_{s-1}\simeq\Phi_s$ if and only if
\[
 [\Gr\Phi_s]=0\quad\text{in}\quad
 \Hom_{\bar A}^{\rm gr}(\overline{\mathsf U},\overline{\mathsf V}\langle s\rangle).
\]

In degree $i$ we have a morphism $U_i[-i]\to V_{i+s}[-i-s]$, or equivalently $U_i\to V_{i+s}[-s]$. We put $U=\bigoplus_i U_i$ and $V=\bigoplus_j V_j$, where the subscripts denote the internal degrees. To make the same calculation for modules we let $\mathsf S(W)_i=W_i[i]$. For $x\in C_i$ of degree $|x|$ and $y\in W_j$, moving $[j]$ past $x$ in $C_i[i]$ gives the sign $(-1)^{j(|x|-i)}$ in $\mathsf S(C)\otimes\mathsf S(W)\to\mathsf S(C\otimes W)$. This comparison is associative and commutes with the differentials. Thus we can apply the monoidal functor $\mathsf S$ to an associative algebra and its left modules. We have
\[
 \begin{aligned}
 \bar A_{-k}&=(\bigwedge^k\mathcal T)[k],& \overline{\mathsf U}_i&=U_i[-i],& \overline{\mathsf V}_j&=V_j[-j],\\
 \mathsf S\bar A&=\mathcal E:=\bigwedge\mathcal T,& \mathsf S\overline{\mathsf U}&=U,& \mathsf S\overline{\mathsf V}&=V,
 \end{aligned}
\]
where $\mathcal T$ has internal degree $-1$. For $\bar A$ we have $|x|=i$ so there is no sign. Since $\mathsf S\bar A$ and its tensor powers are ordinary sheaves, the spaces of operations are discrete and the product is determined by cohomology.

Notice that $\mathsf S(\overline{\mathsf V}\langle s\rangle)_i=V_{i+s}[-i-s][i]=V_{i+s}[-s]$. Since $\langle s\rangle$ is given by tensoring on the right with $\mathbb Q$ in internal degree $-s$, we get $\mathsf S(\overline{\mathsf V}\langle s\rangle)\simeq V\langle s\rangle[-s]$ as left modules. Thus the obstruction is in $\Ext^{-s}_{\mathcal E,s}(U,V)$. For $t=0$ we already have the required factorization. For $t>0$ we need this group to vanish for $s=0,-1,\ldots,1-t$. Since $-s<2t+s$ for $s>-t$, it suffices to prove the following vanishing
\begin{equation}\label{eq:app-ext}
 \Ext^e_{\mathcal E,s}(U,V):=\Hom_{\mathcal E}^{\mathrm{gr}}(U,V\langle s\rangle[e])=0
 \qquad(e<2t+s).
\end{equation}

\medskip
\noindent
We first calculate on each stratum $\iota\colon\Sigma\hookrightarrow T$. After refining the stratification we may assume $\iota^*\mathcal T$, $U_i^u=\mathcal H^u\iota^*U_i$ and $V_j^v=\mathcal H^v\iota^!V_j$ are local systems. Let $d_\Sigma=\dim\Sigma$, $U^u=\bigoplus_i U_i^u$ and $V^v=\bigoplus_j V_j^v$. By relative hard Lefschetz and duality we have $U_i\simeq U_{4(t+g)-i}$ and $\mathbb D V_j\simeq V_{2(t+g)-j}\simeq V_j$. Hence $(V_j^v)_y^\vee\simeq\mathcal H^{-2d_\Sigma-v}(\iota^*V_j)_y$ by duality on $\Sigma$. For $y\in\Sigma$ the decomposition theorem \cite{BBD} and proper base change give the following inclusions as direct summands
\[
 \begin{aligned}
 (U_i^u)_y &\hookrightarrow H^{4(t+g)-i+u}(X_y^2)
   &&\Longrightarrow\quad i\ge4t+u,\\
 (V_j^v)_y^\vee &\hookrightarrow H^{j-2d_\Sigma-v}(X_y)
   &&\Longrightarrow\quad j\le2g+2d_\Sigma+v
 \end{aligned}
\]
where the inequalities follow from $\dim X_y=g$ for nonzero summands. By \eqref{eq:app-rank} the last bound gives $j\le 2t+v+2a_y$. We would like to lower this bound by $2a_y$. Notice that the abelian quotient of $G_y$ has $2a_y$ independent classes in its first homology. Each of these classes, after lifting to $H_1(G_y,\mathbb Q)$, acts in degree $-1$.

If we had a section of $G_y\to G_y/G_y^{\mathrm{aff}}$ as algebraic groups, we would get an action of the abelian variety on $X_y$. The problem is that there may not be such a section. However in our case we only need a section of
\[
 H_1(G_y,\mathbb Q)\longrightarrow H_1(G_y/G_y^{\mathrm{aff}},\mathbb Q).
\]
This map is surjective since $G_y^{\mathrm{aff}}$ is connected. Let $L_y$ be the image of such a section. We claim that $W=(V^v)_y$ is a free graded module over $\bigwedge L_y$. We may assume $a_y>0$.

By clearing the denominators we can take a basis $\xi_1,\ldots,\xi_{2a_y}$ of $L_y$ represented by period loops near $y$. Each of them gives a $1$-simplex in $H_O$ with both ends at the identity. Let $D_i$ be the action of $\xi_i$ on the cochains of $X_O$. We first observe that
\[
 D_i(\phi\smile\psi)=D_i\phi\smile\psi+(-1)^{|\phi|}\phi\smile D_i\psi.
\]
Indeed let $p=|\phi|$ and cut the Alexander--Whitney product at $p$. If the loop occurs at position $h+1$ the shuffle sign is $(-1)^h$. For $h<p$ the loop is constant on the back face, giving the first term. For $h\ge p$ it is constant on the front face. Since the shuffle sign on the back face is $(-1)^{h-p}$ we get the extra $(-1)^p$ in the second term.

Now the loop gives a morphism $\mathbb Q_O[1]\to F_{-1}\mathcal A$. The induced morphisms on the perverse truncations and the successive quotients are respectively
\[
 \mathsf V_j[1]\longrightarrow\mathsf V_{j-1},\qquad
 V_j[1-j]\longrightarrow V_{j-1}[1-j].
\]
By adjunction the first morphism is $\mathsf P_{j-1}(D_i\colon K[1]\to K)$. Hence after shifting the second one is $ {}^p\mathcal H^{j-1}(D_i)$ with sign $+1$ since the bidegree of $\xi_i$ is $(-1,-1)$. By the natural morphism $\iota^*\mathcal E\otimes\iota^!V\to\iota^!(\mathcal E\otimes V)$ we get the action of $\xi_i$ on $\iota^!V$ by applying $\iota^!$ to its action on $V$.

To get operators of degree one we take a cocycle $\theta$ representing a relatively ample class on $X_O$. Since $C_{ij}=D_iD_j\theta\in H^0(X_O)$, to calculate $C_{ij}$ on $X_y$ we just need one point in each connected component. Take a point $x$ with orbit of smallest dimension in the component. The connected group $G_y$ preserves the component, so this orbit is closed. We have
\[
 G_y\longrightarrow G_y/G_y^{\mathrm{aff}}
 \xrightarrow{\ \mathrm{isogeny}\ } G_y/\Stab(x)\hookrightarrow X_y .
\]
Indeed the closed orbit is a complete connected commutative group, hence an abelian variety. Thus $G_y^{\mathrm{aff}}\subseteq\Stab(x)$ with finite quotient since $\Stab(x)$ is affine. Denote the orbit map by $o_x$. In calculating $D_iD_j\theta$ the loop for $D_j$ comes first and the two signs from inversion cancel. Hence
\[
 C_{ij}(x)=-\langle o_x^*[\theta],\xi_i\wedge\xi_j\rangle .
\]
Pulling back the ample class on the closed orbit by the isogeny we get a nondegenerate pairing on $L_y$. Thus $C=(C_{ij})$ is invertible on $X_y$ and by properness on $X_O$ after shrinking $O$.

Let $B_j$ be left cup product with $\sum_k(C^{-1})_{kj}D_k\theta$. Since $C^{-1}$ is locally constant, applying $D_i$ to this sum we get $\sum_k(C^{-1})_{kj}C_{ik}=\delta_{ij}$. Hence by the above formula for the cup product and the graded commutativity of the shuffle product on $H_O$ we have
\[
 D_iB_j+B_jD_i=\delta_{ij}\id,\qquad
 D_iD_j+D_jD_i=0 ,
\]
where $D_i$ and $B_j$ anticommute with $d$ and give morphisms $K[1]\to K$ and $K[-1]\to K$ on $O$ respectively. Taking perverse cohomology and applying $\mathcal H^v\iota^!$ at $y$ we get the same identities on $W$.

Now if $D_1w=0$ then $w=D_1B_1w$. As $D_1^2=0$ we get $\ker D_1=\im D_1$ and $\dim W=2\dim(W/\im D_1)$. For $i>1$ both $D_i$ and $B_i$ act on $W/\im D_1$. Repeating the same calculation we get $\dim W=2^{2a_y}\dim(W/L_yW)$. Homogeneous lifts of a basis of $W/L_yW$ generate $W$ over $\bigwedge L_y$ by nilpotence of the augmentation ideal. Comparing dimensions we see that they form a free basis.

\medskip
\noindent
Let us see how the freeness of $W$ enters the calculation of Ext. Let $E=\mathcal E_y$ and $E'=E/(L_y)$. For a free generator of degree $d$ we have $d\le 2g+2d_\Sigma+v$. In the corresponding summand the part annihilated by $L_y$ is exactly the top exterior power in degree $d-2a_y$. Hence by \eqref{eq:app-rank} we have
\[
  W^{L_y}=\{w\in W\mid L_yw=0\},\qquad
  (W^{L_y})_j\ne0\ \Longrightarrow\ 
 j\le2g+2d_\Sigma+v-2a_y\le2t+v.
\]
On the other hand by filtering $(U^u)_y=\bigoplus_i(U_i^u)_y$ by degree we only need to calculate Ext from the trivial modules $\mathbb Q_i$ in degrees $i\ge4t+u$.

Take an injective resolution of $W$ over $E$. It remains injective over $\bigwedge L_y$ since $E$ is free over it, and splits there since $W$ is free over this Frobenius algebra. Taking the part annihilated by $L_y$ gives an injective resolution of $W^{L_y}$ over $E'$ by adjunction to exact inflation. In the Koszul resolution of $\mathbb Q_i$ over $E'=\bigwedge(\mathcal T_y/L_y)$ the $n$th term is generated by $\operatorname{Sym}^n(\mathcal T_y/L_y)$ in degree $i-n$. Hence
\[
  \Ext^n_{E,s}(\mathbb Q_i,W)\simeq\Ext^n_{E',s}(\mathbb Q_i,W^{L_y})\ne0
  \quad\Longrightarrow\quad i-n+s\le2t+v
  \quad\Longrightarrow\quad n\ge2t+s+u-v .
\]

Notice that we chose a section on the first homology only at the point $y$. To pass from a point $y$ to the stratum $\Sigma$ let $E_\Sigma=\iota^*\mathcal E$ and $I=\ker(E_\Sigma\to\mathbb Q)$. The $n$th term of the normalized bar resolution of $U^u$ is $E_\Sigma\otimes I^{\otimes n}\otimes U^u$, which is locally free of finite rank. Since the internal degrees of $I$ are strictly negative we have
\[
 \cHom^{\rm gr}(I^{\otimes n}\otimes U^u,V^v\langle s\rangle)=0
 \quad\text{for}\quad n>\max\{i\mid U_i^u\ne0\}-\min\{j\mid V_j^v\ne0\}+s
\]
if both modules are nonzero. Thus for fixed $s$ the sheaf Ext is calculated by a finite complex of local systems. Taking the stalk at $y$ we get the complex calculating graded Ext over $E$. Hence each nonzero term in the local-to-global spectral sequence
\[
 H^p\bigl(\Sigma,\mathcal{E}\!\mathit{xt}^n_{\iota^*\mathcal E,s}(U^u,V^v)\bigr)
 \quad\Longrightarrow\quad
 \Ext^{p+n-u+v}_{\iota^*\mathcal E,s}(U^u[-u],V^v[-v])
\]
satisfies $p+n-u+v\ge2t+s$. Since $E_\Sigma$ is in cohomological degree zero we can truncate in the category of modules. Applying the inequality to the successive quotients gives the same vanishing for $\iota^*U$ and $\iota^!V$.

Finally let $\iota\colon\Sigma\hookrightarrow T$ be the inclusion of a closed stratum and $j$ the inclusion of its complement. By the projection formulas for $\iota_*$ and $j_!$ we have a distinguished triangle $j_!j^*U\to U\to\iota_*\iota^*U$ of $\mathcal E$-modules. In degree $q$ of the bar resolution the isomorphism $\mathcal E^{\otimes q}\otimes\iota_*L\simeq\iota_*(E_\Sigma^{\otimes q}\otimes L)$ gives the adjunction compatibly with the multiplication and the actions. The same holds for $j_!$. Thus by applying graded module Hom we obtain the exact sequence
\[
 \Ext^e_{\iota^*\mathcal E,s}(\iota^*U,\iota^!V)
 \longrightarrow\Ext^e_{\mathcal E,s}(U,V)
 \longrightarrow\Ext^e_{j^*\mathcal E,s}(j^*U,j^*V),
\]
which proves \eqref{eq:app-ext} by induction on the number of strata.

For $s>-t$ we have $-s<2t+s$. Thus $[\Gr\Phi_s]=0$ by \eqref{eq:app-ext}. Starting with $\Phi_0$ and lifting $t$ times we obtain $z^t\Phi_{-t}\simeq\Phi_0$. In degree $n$ this gives the factorization through $\mathsf V_{n-t}$ and on the colimit it gives $\mu$. Since the external product is perverse exact we obtain $P_i^fP_j^f\subseteq P_{i+j}^f$ by taking hypercohomology of
\[
 \delta^*\bigl({}^p\tau_{\le t+i}K\boxtimes{}^p\tau_{\le t+j}K\bigr)
 \longrightarrow \mathsf U_{2t+i+j}\longrightarrow \mathsf V_{t+i+j}\longrightarrow K .\qedhere
\]

\end{proof}

\end{document}